\documentclass[11pt,reqno]{amsart}
\usepackage[T1]{fontenc}
\usepackage{lmodern}
\usepackage{microtype}
\usepackage{amsmath,amssymb,amsthm,mathtools}
\usepackage{hyperref}
\hypersetup{pdftitle={Gradient regularity and short-time profiles for the nonlocal Trudinger equation},
  pdfauthor={Bin Shang, Qi Xue and Chao Zhang}
}

\numberwithin{equation}{section}

\newtheorem{theorem}{Theorem}[section]
\newtheorem{proposition}[theorem]{Proposition}
\newtheorem{lemma}[theorem]{Lemma}
\newtheorem{corollary}[theorem]{Corollary}
\theoremstyle{remark}
\newtheorem{remark}[theorem]{Remark}

\newcommand{\R}{\mathbb R}
\newcommand{\loc}{\mathrm{loc}}
\newcommand{\pv}{\operatorname{P.V.}}
\newcommand{\Tail}{\operatorname{Tail}}
\newcommand{\osc}{\operatorname*{osc}}
\newcommand{\esssup}{\operatorname*{ess\,sup}}
\newcommand{\cI}{\mathcal I}
\newcommand{\cL}{\mathcal L}
\newcommand{\cE}{\mathcal E}
\newcommand{\ind}{\mathbf 1}

\makeatletter
\@namedef{subjclassname@2020}{\textup{2020} Mathematics Subject Classification}
\makeatother

\title[Gradient regularity for the nonlocal Trudinger equation]
{Gradient regularity and short-time profiles for the nonlocal Trudinger equation}

\author[B. Shang, Q. Xue and C. Zhang]{Bin Shang, Qi Xue and Chao Zhang$^*$}
\thanks{$^*$Corresponding author.}

\address{Bin Shang  \hfill\break School of Mathematics and Statistics,
Northeast Normal University, Changchun 130024, China}
\email{shangbin0521@163.com}

\address{Qi Xue  \hfill\break  School of Mathematics,
Harbin Institute of Technology, Harbin 150001, China}
\email{18332276756@163.com}

\address{Chao Zhang  \hfill\break  School of Mathematics and
Institute for Advanced Study in Mathematics,
Harbin Institute of Technology, Harbin 150001, China}
\email{czhangmath@hit.edu.cn}


\begin{document}

\begin{abstract}
We prove local spatial Lipschitz estimates in the positive phase of
continuous weak solutions to the nonlocal Trudinger equation when
$sp>p-1$. The kernel may be any symmetric translation-invariant
elliptic kernel. If $p>2$ and $K(z)=|z|^{-n-sp}$, we also obtain
spatial $C^{1,\alpha}$ estimates and H\"older continuity of the gradient
in time, including at critical points in the positive phase.
For this standard kernel and $p>2$, we study the problem with zero
initial data and smooth exterior data $g$ supported away from the
domain. For every $0<s<1$, $t^{-1}|u|^{p-2}u$ converges locally
uniformly to a signed exterior potential $S_g$. If $sp>p-1$, the
gradient extends H\"older continuously in time through $t=0$ where
$S_g\ne0$. If also $\alpha_*=(sp-p+2)/(p-1)<1$, a sign-changing
example with a simple zero of $S_g$ rules out uniform
$C^{1,\beta}$ estimates up to $t=0$ for $\alpha_*<\beta\le1$.
\end{abstract}

\maketitle

\section{Introduction and main results}

Let $1<p<\infty$, $0<s<1$ and $n\ge1$. In an open cylinder
$\Omega\times I\subset\R^n\times\R$ we consider
\begin{equation}\label{eq:trudinger}
 \partial_t J_p(u)+\cL_Ku=0,
 \qquad
 J_p(q):=|q|^{p-2}q,
\end{equation}
where
\begin{equation*}
 \cL_Ku(x,t):=\pv\int_{\R^n}
 J_p\bigl(u(x,t)-u(x+z,t)\bigr)K(z)\,dz.
\end{equation*}
The measurable kernel $K$ satisfies
\begin{equation}\label{eq:kernel}
 K(z)=K(-z),
 \qquad
 \lambda |z|^{-n-sp}\le K(z)\le\Lambda |z|^{-n-sp}
 \quad (z\ne0),
\end{equation}
with $0<\lambda\le\Lambda$. We study the dependence of spatial
gradient estimates on a positive lower bound for $u$. Outside the
cylinder, $u$ may change sign and vary in time. For solutions starting
from zero we determine how the exterior data enter the leading term
of the short-time expansion.

For \eqref{eq:trudinger}, Prasad \cite{Prasad2023} proved a weak
Harnack inequality for globally nonnegative supersolutions, Adimurthi
\cite{Adimurthi2025} established local H\"older continuity for bounded
signed solutions, and Ciani and Nakamura \cite{CianiNakamura2026}
obtained local bounds and Harnack estimates under tail assumptions.
For the local Trudinger equation, Lindqvist, Parviainen and Siltakoski
\cite{LindqvistParviainenSiltakoski2026} proved spatial Lipschitz
regularity for positive solutions. B\"ogelein, Duzaar, Gianazza,
Liao and Scheven \cite{BogeleinDuzaarGianazzaLiaoScheven2026}
obtained gradient H\"older estimates across the zero set for
nonnegative solutions.

For the fractional $p$-caloric equation
\begin{equation}\label{eq:pcaloric}
 w_t+\cL_Kw=0,
\end{equation}
local boundedness and H\"older continuity are studied in
\cite{DingZhangZhou2021,Liao2024}. Prasad \cite{Prasad2026} proved
spatial Lipschitz estimates for \eqref{eq:kernel} when $sp>p-1$.
For $K(z)=|z|^{-n-sp}$, $p>2$ and $sp>p-2$, see also
\cite{JesusSobralUrbano2026}. In the same range, Giovagnoli, Jesus and Silvestre
\cite[Theorem~1.1]{GiovagnoliJesusSilvestreParabolic2026} proved
space--time H\"older estimates for the gradient assuming continuity
in time in the weighted tail space. For the stationary equation we
refer to \cite{KorvenpaaKuusiLindgren2019} for the equivalence of
weak and viscosity solutions, \cite{BrascoLindgrenSchikorra2018,GarainLindgren2024}
for higher H\"older estimates and \cite{GiovagnoliJesusSilvestre2025,Zhang2026}
for gradient estimates.

For the doubly nonlinear time term $\partial_tJ_p(u)$, we prove
spatial Lipschitz regularity within the positive phase when $sp>p-1$,
including $1<p<2$ and merely measurable kernels satisfying
\eqref{eq:kernel}. For the standard kernel and $p>2$ in the same
range, the gradient is H\"older continuous in space and time, even
where $\nabla_xu=0$ inside that phase. Unlike in the $p$-caloric
gradient estimate cited above, we do not assume continuity in
time in the tail space.

In a doubling-of-variables argument for \eqref{eq:trudinger}, the
two time slopes carry different factors $(p-1)u^{p-2}$, so the
penalties need not cancel. Where $u\ge m>0$, set $v=\log(u/m)$.
Formally, for pairs in this region,
\begin{equation}\label{eq:log-identities}
 \partial_t(u^{p-1})=(p-1)u^{p-1}v_t,
 \qquad
 J_p(u(x)-u(y))=u(x)^{p-1}F(v(x)-v(y)),
\end{equation}
with
\begin{equation}\label{eq:F}
 F(q):=J_p(1-e^{-q}).
\end{equation}
Division by $u^{p-1}$ gives the same time coefficient $p-1$ at
both contacts. On symmetric annuli the affine contributions for
$J_p$ vanish. For $F-J_p$ we estimate their difference, which
also yields the Lipschitz bound in the singular range $1<p<2$.

For $p>2$, the equation for spatial differences of $v$ has a
nonsymmetric kernel. By \eqref{eq:exact-sector-ratio} the absolute
ratio of the derivatives of the even and odd parts of $F$ is
$|\tanh(pq/2)|$ for $q\ne0$. Once $v$ is Lipschitz, the antisymmetric
part of the kernel thus gains a factor $|x-y|$ relative to the
symmetric part. This allows us to use the level set estimates of
\cite{CaffarelliChanVasseur2011,GiovagnoliJesusSilvestreParabolic2026}.
For linear equations with nonsymmetric kernels see
\cite{ChangLaraDavila2016,KassmannWeidner2025}.

Only the interactions inside the positive cylinder are transformed.
The others give a source controlled by a tail essentially bounded
in time. Its scaling in the gradient iteration requires $sp>p-1$.
Write $Q_{R,S}(x_0,t_0)=B_R(x_0)\times(t_0-S,t_0]$ and set
\begin{equation}\label{eq:tail-def}
 \Tail_\infty(u;x_0,R,J)
 :=\esssup_{t\in J}
 \left(R^{sp}\int_{\R^n\setminus B_R(x_0)}
 \frac{|u(y,t)|^{p-1}}{|y-x_0|^{n+sp}}\,dy\right)^{1/(p-1)}.
\end{equation}

We require continuity only in the equation domain (Section~\ref{sec:weak}).

\begin{theorem}
\label{thm:main}
Let $sp>p-1$ and let $K$ satisfy \eqref{eq:kernel}.
Suppose $u$ is a continuous local weak solution of \eqref{eq:trudinger}
in an open set containing $Q_{4R,4R^{sp}}(x_0,t_0)$, with
$0<m\le u\le M$ in this cylinder. If
\[
 \mathfrak T:=\Tail_\infty(u;x_0,4R,(t_0-4R^{sp},t_0])<\infty,
\]
then for every $t\in(t_0-R^{sp},t_0]$
\begin{equation}\label{eq:main-estimate}
 [u(\cdot,t)]_{C^{0,1}(B_R(x_0))}
 \le \frac{M}{R}\,
 C\!\left(n,p,s,\lambda,\Lambda,
 \frac{M}{m},\frac{\mathfrak T}{m}\right).
\end{equation}
\end{theorem}

For the next two theorems let $p>2$, $sp>p-1$, $K(z)=|z|^{-n-sp}$
and $\sigma=sp-p+2\in(1,2)$. Suppose $u$ is a continuous local weak
solution of \eqref{eq:trudinger} in a neighbourhood of
\begin{equation}\label{eq:C1a-large-cylinder}
 \mathcal Q=\overline{Q_{16R,(16R)^{sp}}(x_0,t_0)}.
\end{equation}
Assume $u>0$ on $\mathcal Q$ and set
\begin{align}
 m&=\min_{\mathcal Q}u,\qquad M=\max_{\mathcal Q}u,\qquad v=\log(u/m),
 \label{eq:C1a-positive-phase}\\
 \mathfrak T&=\Tail_\infty(u;x_0,16R,(t_0-(16R)^{sp},t_0])<\infty.
 \label{eq:C1a-tail}
\end{align}
Write $B_R=B_R(x_0)$, $J_R=(t_0-R^{sp},t_0]$ and
$Q_{R,R^{sp}}=B_R\times J_R$.

\begin{theorem}
\label{thm:unconditional-nonlinear-energy}
Under the above assumptions, $\nabla_xv$ exists almost everywhere
and, suppressing the time variable in the integrand,
\[
 \int_{J_R}\!\iint_{B_R\times B_R}
 \frac{|v(x)-v(y)|^{p-2}|\nabla v(x)-\nabla v(y)|^2}
 {|x-y|^{n+sp}}\,dx\,dy\,dt\le C R^{n-2},
\]
where
\begin{equation}\label{eq:unconditional-energy-constant}
 C=C\left(n,p,s,\frac Mm,\frac{\mathfrak T}{m}\right).
\end{equation}
Equivalently, for $\mathbf V_p(q)=|q|^{(p-2)/2}q$ and
$\nabla_{\rm d}=\nabla_x+\nabla_y$, the same bound holds with the
numerator replaced by
$\tfrac4{p^2}|\nabla_{\rm d}\mathbf V_p(v(x)-v(y))|^2$.
\end{theorem}

The weight can vanish, so this estimate alone gives no unweighted
fractional Sobolev bound on $\nabla v$. For related elliptic estimates
see \cite{DieningKimLeeNowak2024}. When a directional derivative
stays positive, the linearized kernel has a lower bound on a double
cone. This permits the use of Appendix~\ref{sec:aligned-linearized}
for $n\ge2$. We treat $n=1$ by extending the solution constantly in
one more variable and rescaling time.

At each normalized scale of the gradient argument, if the gradient
stays away from every unit
direction on a set of sufficient measure in the earlier part of the
cylinder, the directional reduction lemma improves the gradient bound
in a later cylinder. Otherwise the gradient lies close to some unit
direction on most of the cylinder. The near-affine estimate then
makes this closeness uniform on a smaller cylinder, and the conical
kernel estimate in Appendix~\ref{sec:aligned-linearized} applies.
During each reduction step we propagate two bounds for the
transition-weighted tail: a bounded tail at unit radius and a small
tail at a fixed larger radius. Their precise form is given in
Proposition~\ref{prop:new-unconditional-modulus}.

\begin{theorem}
\label{thm:new-unconditional-C1a}
Under the assumptions of Theorem~\ref{thm:unconditional-nonlinear-energy},
there exist $0<\alpha=\alpha(n,p,s)<(sp-p+1)/(p-1)$ and $C$ as in
\eqref{eq:unconditional-energy-constant} such that every slice
$u(\cdot,t)$, $t\in J_R$, belongs to $C^{1,\alpha}(B_R)$ and
\begin{equation}\label{eq:new-unconditional-u-estimate}
 R\|\nabla_xu\|_{L^\infty(Q_{R,R^{sp}})}
 +R^{1+\alpha}\sup_{t\in J_R}
 [\nabla_xu(\cdot,t)]_{C^\alpha(B_R)}\le CM.
\end{equation}
For $(x,t),(y,\tau)\in Q_{R,R^{sp}}$,
\begin{equation}\label{eq:positive-u-gradient-joint}
 R|\nabla_xu(x,t)-\nabla_xu(y,\tau)|
 \le CM\left(\frac{|x-y|}{R}
       +\left(\frac{|t-\tau|}{R^{sp}}\right)^{1/\sigma}\right)^\alpha .
\end{equation}
The weak gradient of $v$ has a continuous representative satisfying
both estimates with $CM$ replaced by $C$.
\end{theorem}

In particular, \eqref{eq:positive-u-gradient-joint} holds at critical
points within the positive phase. By oddness it also holds for $-u$
in the negative phase.

To examine the ratios $M/m$ and $\mathfrak T/m$ as $m\downarrow0$,
we study the Dirichlet problem with zero initial data in a bounded
smooth domain $\Omega$. For zero exterior values, see
\cite{CollierHauer2023} for the $L^1$ semigroup approach and
\cite[Theorem~4 and Section~6]{HyndLindgren2021} for the large-time
behaviour of the fractional Trudinger flow.

In this problem the signed exterior potential below determines the
leading term of $J_p(u)$ as $t\downarrow0$. Where it is nonzero, it
provides the lower bound needed for the gradient estimate on
shrinking cylinders. At a simple cancellation zero, the cusp
created by $J_p^{-1}$ instead yields a quantitative obstruction
to gradient H\"older bounds uniform up to $t=0$.

Here $p>2$, $K(z)=|z|^{-n-sp}$ and $u=g$ on $\Omega^c$ for $t>0$,
where $g\in C_c^\infty(\R^n\setminus\overline\Omega)$. Extend $g$
by zero in $\Omega$ and set $u=0$ on $\R^n$ for $t\le0$. Put
$a=1/(p-1)$ and
\begin{equation}\label{eq:startup-potential}
 S_g(x)=\int_{\Omega^c}\frac{J_p(g(y))}{|x-y|^{n+sp}}\,dy,\qquad
 H_g(x)=J_p^{-1}(S_g(x)).
\end{equation}
The identity $\cL_Kg=-S_g$ in $\Omega$ suggests that $S_g$ is the
right derivative of $J_p(u)$ at $t=0$, even where the contributions
from the positive and negative parts of $g$ cancel.

\begin{theorem}\label{thm:startup-profile}
Let $0<s<1$ and $\eta=\min\{a,1/(sp)\}$. For the above data, the
backward Euler approximations in Section~\ref{sec:startup-euler}
converge in $L^p(\Omega)$, uniformly on finite time intervals, to the
same bounded energy solution $u$ for every sequence of time steps
tending to zero. The solution is locally H\"older continuous in
$\Omega\times(0,\infty)$. For each $D\Subset\Omega$ and all
sufficiently small $t>0$,
\begin{align}
 \left\|t^{-1}J_p(u(\cdot,t))-S_g\right\|_{L^\infty(D)}
   &\le C_D t^\eta,\label{eq:startup-trace-rate}\\
 \left\|t^{-a}u(\cdot,t)-H_g\right\|_{L^\infty(D)}
   &\le C_D t^{a\eta}.\label{eq:startup-height-rate}
\end{align}
If $D\Subset\{x\in\Omega:S_g(x)\ne0\}$, then
\begin{equation}\label{eq:startup-smooth-rate}
 \left\|t^{-a}u(\cdot,t)-H_g\right\|_{L^\infty(D)}
 \le C_D t^a .
\end{equation}
\end{theorem}

Where $S_g\ne0$, $|u|$ is locally comparable to $t^a$. On cylinders
of radius comparable to $t^{1/(sp)}$, the tail is also $O(t^a)$.
Thus both ratios in \eqref{eq:unconditional-energy-constant} remain
bounded as $t\downarrow0$.

\begin{corollary}\label{cor:startup-gradient}
In Theorem~\ref{thm:startup-profile}, suppose in addition that $sp>p-1$. Let $\alpha$ be the exponent in
Theorem~\ref{thm:new-unconditional-C1a} and put
\[
 b=a-\frac1{sp},\qquad b_1=b+\frac{a\alpha}{1+\alpha}.
\]
For $D\Subset\{x\in\Omega:S_g(x)\ne0\}$ and all sufficiently small $t>0$,
\begin{align}
 \|\nabla_x u(\cdot,t)\|_{L^\infty(D)}
     &\le C_D t^{b_1},\label{eq:startup-grad-decay}\\
 [\nabla_x u(\cdot,t)]_{C^\alpha(D)}
     &\le C_D t^{a-(1+\alpha)/(sp)}.\label{eq:startup-holder-decay}
\end{align}
Both exponents are positive. Put $\sigma=sp-p+2$ and
$\gamma=\min\{b,\alpha/\sigma\}$. With $u$ extended by zero
for $t\le0$, there exists $t_D>0$ such that
\begin{equation}\label{eq:startup-temporal-modulus}
 \sup_{x\in D}|\nabla_xu(x,t)-\nabla_xu(x,\tau)|
 \le C_D|t-\tau|^\gamma,\qquad -t_D\le\tau,t\le t_D .
\end{equation}
In particular $\nabla_xu(x,0)=0$ on $D$. If $g\ge0$ and
$g\not\equiv0$, the conclusions hold on every $D\Subset\Omega$.
\end{corollary}

At a simple zero of $S_g$, the profile $H_g$ has order $r^a$ in
a transverse direction. Estimate \eqref{eq:startup-height-rate}
transfers this behaviour to second differences of $u$ at scale
$r=A t^{1/(sp)}$ for large fixed $A$.

\begin{proposition}\label{prop:startup-obstruction}
Let $p>2$, $sp>p-1$ and $\alpha_*=(sp-p+2)/(p-1)<1$.
There is a sign-changing $g\in C_c^\infty(\R^n\setminus\overline B_1)$
such that for every $0<\rho<1$ and $\alpha_*<\beta\le1$ the solution
of Theorem~\ref{thm:startup-profile} in $B_1$ satisfies, for some
$c,t_*>0$,
\begin{equation}\label{eq:startup-obstruction-rate}
 \|u(\cdot,t)\|_{C^{1,\beta}(B_\rho)}
 \ge c\,t^{-(\beta-\alpha_*)/(sp)},\qquad 0<t<t_* .
\end{equation}
Here the norm is taken to be infinite if a slice fails to lie in
$C^{1,\beta}(B_\rho)$.
\end{proposition}

A jump in the exterior data can destroy $C^1$ regularity in time
for the fractional heat equation
\cite[Section~2.4.1]{ChangLaraDavila2014} and for the fractional
$p$-caloric equation \eqref{eq:pcaloric}
\cite[Remark~1.3]{BrascoLindgrenStromqvist2021}. In
Proposition~\ref{prop:startup-obstruction}, two exterior bumps of
opposite sign produce a simple zero of $S_g$. Their cancellation
forces a spatial gradient H\"older norm to diverge as $t\downarrow0$.
The upper bound $\alpha_*=(sp+1)/(p-1)-1$ also occurs for
the elliptic fractional $p$-Poisson equation with a Lipschitz source
\cite[Remark~1.3]{GiovagnoliJesus2026Poisson}. Here the evolution has
zero interior source. The critical points covered by
Theorem~\ref{thm:new-unconditional-C1a} are points where $u>0$
but $\nabla_xu=0$. The simple zero in
Proposition~\ref{prop:startup-obstruction} is instead a zero of the
initial profile $S_g$. Its obstruction concerns bounds uniform as
$t\downarrow0$ and leaves open the endpoint $\beta=\alpha_*$ and
regularity on an individual positive-time slice.

The paper is organized as follows. Section~\ref{sec:preliminaries} gives the weak formulation and the
flux estimates. Sections~\ref{sec:lipschitz}--\ref{sec:unconditional-reduction}
prove the positive-phase estimates, using the linear theory of
Appendix~\ref{sec:aligned-linearized}. Section~\ref{sec:startup}
treats the zero initial value problem. Section~\ref{sec:further-questions}
discusses regularity at zeros and the range of exponents.

\section{Weak formulation and logarithmic transformation}
\label{sec:preliminaries}

We write $C$ for a positive constant whose value may change from
line to line.

\subsection{Weak solutions and tail localization}
\label{sec:weak}

A measurable function $u:\R^n\times I\to\R$ is a local weak
solution of \eqref{eq:trudinger} in $\Omega\times I$ if, for every
$D\Subset\Omega$ and every bounded interval $J\Subset I$,
\begin{equation*}
 u\in L^p(J;W^{s,p}(D))\cap C(\overline J;L^p(D)),
 \qquad
 \esssup_{t\in J}\int_{\R^n}
 \frac{|u(y,t)|^{p-1}}{1+|y|^{n+sp}}\,dy<\infty,
\end{equation*}
and for every $\eta\in C_c^\infty(\Omega\times I)$, extended by
zero outside $\Omega$,
\begin{align*}
 0={}&-\int_I\!\int_\Omega J_p(u)\,\partial_t\eta\,dx\,dt\\
 &+\frac12\int_I\!\iint_{\R^{2n}}
 J_p(\delta_{xy}u)\,\delta_{xy}\eta\,K(x-y)\,dx\,dy\,dt,
\end{align*}
where $\delta_{xy}u=u(x,t)-u(y,t)$. For nonnegative tests the
right-hand side is nonpositive for subsolutions and nonnegative
for supersolutions. The time-integrated formulation follows by
Steklov averaging.

For $\rho>0$, split the operator into
\begin{align*}
 \cL_K^\rho u(x,t)&=\pv\int_{B_\rho}J_p(u(x,t)-u(x+z,t))K(z)\,dz,\\
 g_\rho[u](x,t)&=-\int_{\R^n\setminus B_\rho}
 J_p(u(x,t)-u(x+z,t))K(z)\,dz,
\end{align*}
so that $\cL_Ku=\cL_K^\rho u-g_\rho[u]$ whenever the principal
value exists.

\begin{lemma}
\label{lem:tail}
Assume that $B_{4R}(x_0)\subset\Omega$ and that
$|u|\le M$ in $B_{4R}(x_0)\times J$.  If $x\in B_{2R}(x_0)$ and
$0<\rho\le R$, then
\begin{equation*}
 |g_\rho[u](x,t)|
 \le C\bigl(\rho^{-sp}M^{p-1}+R^{-sp}\mathfrak T^{p-1}\bigr)
\end{equation*}
for almost every $t\in J$, where
$\mathfrak T=\Tail_\infty(u;x_0,4R,J)$ and
$C=C(n,p,s,\Lambda)$.
\end{lemma}

\begin{proof}
By $|J_p(a-b)|\le C_p(|a|^{p-1}+|b|^{p-1})$, the term involving
$u(x,t)$ and the integral over $x+z\in B_{4R}(x_0)$ are bounded
by $CM^{p-1}\rho^{-sp}$. On the complement,
$|z|\ge|x+z-x_0|/2$, so \eqref{eq:tail-def} bounds the remaining
term by $CR^{-sp}\mathfrak T^{p-1}$.
\end{proof}

If $0<m\le u\le M$ in $B_{4R}(x_0)\times J$, then $U=u/m$ solves
the same equation and $1\le U\le\kappa:=M/m$ there. Set
\begin{equation}\label{eq:truncated-energy}
 \cE_\rho(Z,\eta)=\frac12\int_I\!\iint_{|x-y|<\rho}
 J_p(\delta_{xy}Z)\,\delta_{xy}\eta\,K(x-y)\,dx\,dy\,dt.
\end{equation}
Symmetry of $K$ and oddness of $J_p$ give
\begin{equation}\label{eq:truncated-weak}
 -\int_I\!\int_\Omega J_p(U)\partial_t\eta\,dx\,dt
 +\cE_\rho(U,\eta)
 =\int_I\!\int_\Omega g_\rho[U]\eta\,dx\,dt
\end{equation}
for tests supported in the positive cylinder together with their
spatial $\rho$-neighbourhood. Let $f_\rho=U^{1-p}g_\rho[U]$.
For $0<\rho\le R$ and $x\in B_{2R}(x_0)$, Lemma~\ref{lem:tail} gives
\begin{equation}\label{eq:C0-bound}
 |f_\rho|\le|g_\rho[U]|\le C_0:=
 C\rho^{-sp}\left(\kappa^{p-1}+
 \left(\frac{\mathfrak T}{m}\right)^{p-1}\right)
\end{equation}
for almost every $t\in J$. Formally $v=\log U$ satisfies
\begin{equation}\label{eq:truncated-v}
 (p-1)v_t+\cI_F^\rho v=f_\rho,
 \qquad
 \cI_F^\rho v(x,t):=\pv\int_{B_\rho}
 F(v(x,t)-v(x+z,t))K(z)\,dz.
\end{equation}
Section~\ref{sec:touching} proves the contact inequalities with
bounds $\pm C_0$. The even part of $F$ prevents a symmetric weak
formulation as in \eqref{eq:truncated-energy}.

\subsection{Structure of the logarithmic flux}
\label{sec:flux}

Writing $1-e^{-q}=q h(q)$ gives
\begin{equation}\label{eq:h-rep}
 h(q)=\int_0^1 e^{-\theta q}\,d\theta,\qquad
 F(q)=J_p(q)h(q)^{p-1}.
\end{equation}

\begin{lemma}
\label{lem:F-structure}
Let $A>0$ and $E=F-J_p$. For $0<|q|\le A$,
\begin{align}
 F'(q)&=(p-1)e^{-q}|1-e^{-q}|^{p-2},\label{eq:F-prime}\\
 c_A|q|^{p-2}&\le F'(q)/(p-1)\le C_A|q|^{p-2},\label{eq:F-derivative-comparison}
\end{align}
with $c_A,C_A>0$ depending only on $p,A$. For $a\ne b$ in $[-A,A]$,
\begin{equation}\label{eq:theta-def}
 c_A\le \frac{F(a)-F(b)}{J_p(a)-J_p(b)}\le C_A.
\end{equation}
Moreover, for $|q|\le A$,
\begin{align}
 |E(q)|&\le C_A|q|^p,\label{eq:F-remainder}\\
 |E'(q)|&\le C_A|q|^{p-1}.\label{eq:E-prime}
\end{align}
For all $q\in\R$,
\begin{equation*}
 F(-q)=-e^{(p-1)q}F(q).
\end{equation*}
\end{lemma}

\begin{proof}
The derivative and reflection identities follow from \eqref{eq:F}.
Since $e^{-A}\le h\le e^A$, \eqref{eq:F-prime} gives
\eqref{eq:F-derivative-comparison}. Integrating along the interval
between $a$ and $b$ proves \eqref{eq:theta-def}. The bounds on $E$
follow from \eqref{eq:h-rep}, $h(0)=1$ and $|h'|\le C_A$.
\end{proof}

\begin{lemma}
\label{lem:pv}
Let $\phi\in C_x^2$ near $x_0$ and assume
$D\phi(x_0)\ne0$.  For every sufficiently small $r>0$,
\begin{equation*}
 \left|\pv\int_{B_r}
 F(\phi(x_0)-\phi(x_0+z))K(z)\,dz\right|
 \le C r^{p-sp},
\end{equation*}
where $C$ depends on the local $C^2$ norm of $\phi$,
$|D\phi(x_0)|^{-1}$, $n,p,s,\Lambda$, and a bound for the increments
of $\phi$.
\end{lemma}

\begin{proof}
Put $\ell=-D\phi(x_0)\cdot z$ and $q=\phi(x_0)-\phi(x_0+z)$.
The integral of $J_p(\ell)K(z)$ vanishes on symmetric annuli,
and $|q-\ell|\le C|z|^2$.
For $p\ge2$, $|J_p(q)-J_p(\ell)|\le C|z|^p$. For $1<p<2$ use
$|J_p(q)-J_p(\ell)|\le C|q-\ell|(|q|+|\ell|)^{p-2}$
and integrate $|\omega\cdot D\phi(x_0)|^{p-2}$ on the unit sphere.
In either case, polar integration and \eqref{eq:F-remainder} give
\[
 \int_{B_r}|F(q)-J_p(\ell)|K(z)\,dz
 \le C\int_0^r \rho^{p-sp-1}\,d\rho\le Cr^{p-sp}.
\]
\end{proof}

\section{Spatial Lipschitz regularity}
\label{sec:lipschitz}

\subsection{Touching inequalities}
\label{sec:touching}

We compare $U=e^v$ with exponentials of test functions touching $v$.

\begin{lemma}
\label{lem:classical-weak}
Let $D\Subset V\Subset\Omega$, $J=(t_1,t_2)$ and
$W\in C_t^1C_x^2(\overline V\times J)$ with $\inf_{V\times J}W>0$ and
\begin{equation}\label{eq:noncritical-buffer}
 \inf_{V\times J}|D_xW|>0.
\end{equation}
Assume the interactions with $V^c$ are integrable in the weak
formulation. If, pointwise in $D\times J$,
\begin{equation}\label{eq:classical-super}
 \partial_t\beta(W)+\cL_K^\rho W\ge c_*
 \qquad\bigl(\beta(r)=r^{p-1}\bigr),
\end{equation}
then the same inequality holds weakly in $D\times J$.
The assertion also holds with the inequality reversed.
\end{lemma}

\begin{proof}
On the support of any nonnegative test in $C_c^\infty(D\times J)$,
affine cancellation and \eqref{eq:noncritical-buffer} give uniformly
for $0<\epsilon<r$ small
\begin{equation*}
 \left|\int_{\epsilon<|z|<r}
 J_p(W(x,t)-W(x+z,t))K(z)\,dz\right|\le Cr^{p-sp}.
\end{equation*}
For $1<p<2$ use $\int_{\mathbb S^{n-1}}|e\cdot\omega|^{p-2}\,d\omega
<\infty$ as in Lemma~\ref{lem:pv}. Integrate \eqref{eq:classical-super}
against the test. With $|x-y|<\epsilon$ deleted, symmetry of $K$ and
oddness of $J_p$ give the truncated form \eqref{eq:truncated-energy}.
The uniform bound and integrability away from the diagonal allow
$\epsilon\downarrow0$.
\end{proof}

\begin{lemma}
\label{lem:perturbative-comparison}
In a bounded open set $D$ consider $\partial_t\beta(U)+\cL_K^\rho U=c_*$
on $(t_1,t_2)$, with $\beta(r)=r^{p-1}$ and $c_*$ constant. Assume
$U,W\in[m_0,M_0]\Subset(0,\infty)$ on the $\rho$-neighbourhood of
$D$, with the local energy and time continuity of Section~\ref{sec:weak}
in $D$ and local $L^p$ traces at $t_1$. Assume $W$ is of class
$C_t^1C_x^2$ near $\overline D$ with bounded $W_t$. In both cases below the indicated
positive part must vanish off a fixed $D'\Subset D$ at all times.

Suppose $U$ is a weak subsolution, $W$ is a weak supersolution with
right-hand side $c_*+\delta$, $\delta>0$, and
\begin{equation}\label{eq:upper-boundary-crossing}
 U(\cdot,t_1)\le W(\cdot,t_1),
 \qquad 0\le(U-W)_+\le\varepsilon.
\end{equation}
Then $U\le W$ provided
\begin{equation}\label{eq:epsilon-upper}
 C(p,m_0,M_0)\|W_t\|_\infty\varepsilon<\delta.
\end{equation}
If $U$ is a weak supersolution and $W$ a subsolution with right-hand
side $c_*-\delta$, interchanging $U,W$ in
\eqref{eq:upper-boundary-crossing} gives $W\le U$ under
\eqref{eq:epsilon-upper}.
\end{lemma}

\begin{proof}
Set $z=(U-W)_+$ and
$H(a,b)=\int_b^a\beta'(r)(r-b)\,dr$ for $a>b$, with $H=0$ otherwise.
On $[m_0,M_0]$ we have
\begin{equation}\label{eq:H-equivalence}
 c(a-b)_+^2\le H(a,b)\le C(a-b)_+^2.
\end{equation}
At $a>b$, direct differentiation gives
\begin{equation}\label{eq:relative-chain}
 \bigl(\partial_t\beta(a)-\partial_t\beta(b)\bigr)(a-b)
 =\partial_tH(a,b)+R(a,b)b_t,
\end{equation}
where $R(a,b)=\beta(a)-\beta(b)-\beta'(b)(a-b)$ satisfies
$|R(a,b)|\le C(a-b)^2$.

On compact time subintervals take Steklov averages $[\cdot]_h$ and set
\[
 U_h=\beta^{-1}([\beta(U)]_h),\qquad
 W_h=\beta^{-1}([\beta(W)]_h).
\]
Since $\beta$ and $\beta^{-1}$ are increasing,
$z_h=(U_h-W_h)_+$ vanishes off $D'$. Multiply by a smooth cutoff
supported in $D''$, $D'\Subset D''\Subset D$, equal to one on $D'$.
Thus $z_h$ extends by zero to $L^p_tW^{s,p}(\R^n)$ and admits
nonnegative spatial mollifications supported in $D''$. We may test
the averaged difference inequality by $z_h$ times a smooth time
cutoff and apply \eqref{eq:relative-chain} to $U_h,W_h$.

On the fixed positive range the compositions with $\beta$, its
inverse and the positive part are continuous in the local energy
space by their Lipschitz bounds and uniform integrability of the
$p$th powers of fractional difference quotients. Thus $z_h\to z$
strongly there. Differentiating the formula for $W_h$ gives
$\partial_t W_h\to W_t$ locally with
$|\partial_tW_h|\le C\|W_t\|_\infty$. The averaged flux converges in
the energy dual on $D''$. For interactions between $D'$ and
$(D'')^c$ convergence follows from separation and boundedness.
After passing to the limit the spatial term is nonnegative, since
\[
 \bigl[J_p(U(x)-U(y))-J_p(W(x)-W(y))\bigr](z(x)-z(y))\ge0.
\]
Letting the lower time endpoint tend to $t_1$ gives zero initial
energy by \eqref{eq:upper-boundary-crossing} and \eqref{eq:H-equivalence}.
Hence
\begin{equation}\label{eq:comparison-energy}
 \int_DH(U,W)(x,t)\,dx
 +\delta\int_{t_1}^t\!\int_Dz\,dx\,d\tau
 \le C\|W_t\|_\infty
 \int_{t_1}^t\!\int_Dz^2\,dx\,d\tau.
\end{equation}
Since $z^2\le\varepsilon z$, \eqref{eq:epsilon-upper} forces $z=0$.

For $z=(W-U)_+$ use $H^*(a,b)=\int_b^a\beta'(r)(a-r)\,dr$ on
$a>b$ and zero elsewhere. Again $H^*(a,b)\asymp(a-b)_+^2$ and,
for $a>b$,
\[
 \bigl(\partial_t\beta(a)-\partial_t\beta(b)\bigr)(a-b)
 =\partial_t H^*(a,b)+R(b,a)a_t .
\]
Taking $a=W$, $b=U$ leaves the same quadratic error multiplied
by $W_t$, so the argument gives $W\le U$.

The same proof allows any bounded nonnegative even cutoff of compact
support in place of $\ind_{B_\rho}$ if the bounds hold on all retained
pairs meeting $D$. A factor $\lambda_0>0$ on the time derivative
multiplies both the relative energy and the error in
\eqref{eq:comparison-energy} by $\lambda_0$.
\end{proof}

\begin{proposition}
\label{prop:touching}
Let $U$ be a continuous local weak solution of
\eqref{eq:trudinger} in $B_{4R}(x_0)\times J$, with $1\le U\le\kappa$
there. Fix $0<\rho\le R$, set $v=\log U$ and take $C_0$ as in
\eqref{eq:C0-bound}, with $\mathfrak T/m=\Tail_\infty(U;x_0,4R,J)<\infty$.
Suppose $(x_*,t_*)\in B_{2R}(x_0)\times J$ and $t_*>\inf J$. If
$\phi\in C_t^1C_x^2$ touches $v$ from above at $(x_*,t_*)$ in a
backward cylinder and $D_x\phi(x_*,t_*)\ne0$, then, replacing $\phi$
by $v$ outside the spatial touching ball,
\begin{equation}\label{eq:touch-above}
 (p-1)\phi_t(x_*,t_*)
 +\cI_F^\rho\phi(x_*,t_*)\le C_0.
\end{equation}
The closure of the touching ball is taken inside $B_{4R}(x_0)$
and the spatial domain of $\phi$. For a lower contact,
\begin{equation}\label{eq:touch-below}
 (p-1)\phi_t(x_*,t_*)
 +\cI_F^\rho\phi(x_*,t_*)\ge-C_0.
\end{equation}
\end{proposition}

\begin{proof}
For an upper contact in a ball $U_*$, choose
\begin{equation*}
 D\Subset V\Subset U_*,\qquad \overline D\subset B_{2R}(x_0),
\end{equation*}
with $x_*\in D$, and shorten $J$ to $(t_1,t_*]$ so that $\phi\ge v$
on $U_*\times J$ and $\inf_{V\times J}|D_x\phi|>0$. Set $W=e^\phi$
on $U_*\times J$, $W=U$ elsewhere, and $\Phi=\log W$ on the retained
positive region. If \eqref{eq:touch-above} failed, then by
\eqref{eq:log-identities} and $U(x_*,t_*)\ge1$,
\begin{align*}
 &\partial_t\beta(W)(x_*,t_*)+\cL_K^\rho W(x_*,t_*)
 \\
 &\quad=U(x_*,t_*)^{p-1}
 \bigl\{(p-1)\phi_t+\cI_F^\rho\Phi\bigr\}(x_*,t_*)
 >C_0.
\end{align*}
Here only the bound $C_0$ is used, so no pointwise value of the
source is needed. The left-hand side is continuous near the contact.
Indeed, Lemma~\ref{lem:pv} gives a uniform bound on the integral
near the singularity, tending to zero with the radius. Elsewhere
dominated convergence applies since $\partial U_*$ has measure zero.
After shrinking $D\times J$ the left-hand side is at least
$C_0+\delta$ for some $\delta>0$.

Fix $x_*\in D'\Subset D$ and take $0\le\eta\le1$ in
$C^1([t_1,t_*];C_c^2(D'))$, vanishing near $t_1$ and equal to one at
the contact. For small $\varepsilon>0$, $W_\varepsilon=W-\varepsilon\eta$
stays in a fixed compact subinterval of $(0,\infty)$ on the retained
region and has nonvanishing gradient near $\overline D$.
By the same continuity argument,
\begin{equation*}
 \partial_t\beta(W_\varepsilon)+\cL_K^\rho W_\varepsilon
 \ge C_0+\frac\delta2
 \quad\hbox{in }D\times J.
\end{equation*}
Lemma~\ref{lem:classical-weak} gives the weak inequality, while
\eqref{eq:truncated-weak} and $g_\rho[U]\le C_0$ make $U$ a weak
subsolution with source $C_0$. Since $(U-W_\varepsilon)_+\le
\varepsilon\eta$, Lemma~\ref{lem:perturbative-comparison} gives
$U\le W_\varepsilon$ for $\varepsilon$ sufficiently small,
contradicting the strict reverse inequality at the contact.

At a lower contact, failure of \eqref{eq:touch-below} gives
$\partial_t\beta(W)+\cL_K^\rho W<-C_0$ for the patch $W\le U$.
Shrinking the cylinder as above and taking $\varepsilon$ small,
$W_\varepsilon=W+\varepsilon\eta$ is a strict subsolution with
source $-C_0$. Now
$g_\rho[U]\ge-C_0$ and $(W_\varepsilon-U)_+\le\varepsilon\eta$.
The second part of Lemma~\ref{lem:perturbative-comparison} gives
$W_\varepsilon\le U$, again a contradiction.
\end{proof}

\begin{remark}
The positive lower bound permits division by $U^{p-1}$ and bounds
$\beta'$ and $\beta''$ in Lemma~\ref{lem:perturbative-comparison}.
For a comparison principle for nonnegative solutions with one
time-independent exterior datum, see \cite{Strunk2026}.
\end{remark}

\subsection{The Ishii--Lions estimate}
\label{sec:ishii}

\begin{proposition}
\label{prop:abstract-lipschitz}
Let $w$ be bounded and continuous in $B_3\times(-2,0]$.
Assume that at each noncritical backward contact in
$B_{3/2}\times(-1,0)$ the test $\phi$, patched with $w$ outside
the touching ball, satisfies
\[
 a_0\partial_t\phi+\cI_F^1\phi
 \begin{cases}
 \le C_0 &\text{at an upper contact},\\
 \ge-C_0 &\text{at a lower contact},
 \end{cases}
\]
where $a_0>0$ and $C_0\ge0$. If $sp>p-1$, then
\begin{equation}\label{eq:abstract-lip}
 \sup_{t\in(-1/2,0]}
 [w(\cdot,t)]_{C^{0,1}(B_{1/2})}\le C,
\end{equation}
where $C$ depends only on $n,p,s,\lambda,\Lambda,a_0,C_0$ and
$\osc_{B_3\times(-2,0]}w$.
\end{proposition}

\begin{proof}
Fix $1\le r_1<r_2\le3/2$ and $-1<T_-<T_+\le-1/2$.
Starting with a uniform spatial $C^{0,\kappa}$ bound on
$B_{r_2}\times[T_-,0]$ (the oscillation bound for $\kappa=0$),
we improve the modulus on $B_{r_1}\times[T_+,0]$.
Set $\zeta(x)=((|x|^2-r_1^2)_+)^m$, $m\ge3$, and choose $m_1$
so that $m_1\zeta>2\osc w$ for $|x|\ge(r_1+r_2)/2$.

For the H\"older steps take $\varphi(r)=r^\gamma$, $0<\gamma<1$.
For the final step take $\varphi(0)=0$ and
$\varphi(r)=r+r/\log r$ for $0<r\le r_0<e^{-4}$, extending it
constantly on $[r_0,4]$.

Suppose that for some large $L$ and some $t_L\in[T_+,0)$ we have
\begin{equation}\label{eq:same-time-gap}
 \sup_{x,y\in\overline B_2}\{w(x,t_L)-w(y,t_L)-L\varphi(|x-y|)
 -m_1\zeta(x)\}>2\alpha_L>0.
\end{equation}
Fix $\chi\in C^1([T_-,0])$ such that $\chi=0$ on $[T_+,0]$,
$\chi(T_-)>4\osc w$, and $\chi\ge0$, with
$\|\chi'\|_\infty\le C(1+\osc w)/(T_+-T_-)$.  For fixed $L$, consider
\begin{align*}
 \Psi_\nu(x,y,t,\tau)
 :=&\ w(x,t)-w(y,\tau)-L\varphi(|x-y|)
 \\
 &-m_1\zeta(x)-\frac{(t-\tau)^2}{2\nu}
 -\chi(t)-\chi(\tau)
\end{align*}
on $(\overline B_2)^2\times[T_-,t_L]^2$. By \eqref{eq:same-time-gap},
at a maximizer $(x_\nu,y_\nu,t_\nu,\tau_\nu)$ the value is at
least $2\alpha_L$. Put $a_\nu=x_\nu-y_\nu$, $r=|a_\nu|$.
The quadratic penalty and continuity imply, for fixed $L$,
\begin{equation}\label{eq:time-coalescence}
 |t_\nu-\tau_\nu|\longrightarrow0,\qquad
 \liminf_{\nu\downarrow0}|a_\nu|>0 .
\end{equation}
Indeed, coalescence of the spatial points as well would give a
nonpositive limiting maximum. Since $L\varphi(r)\le\osc w$, $r$
is small uniformly in $\nu$ for large $L$. Thus $r<r_0/2$ in the
final step. The choice of $m_1$ places $x_\nu$ in $B_{(r_1+r_2)/2}$
and hence $y_\nu$ in $B_{(r_1+3r_2)/4}$. Fix
$0<\widetilde r<(r_2-r_1)/16$ so translations by
$z\in B_{\widetilde r}$ stay in $B_{r_2}$.

The cutoff $\chi$ excludes the initial time $T_-$. Contacts at $t_L$
are admissible because the tests are one-sided in time. Freezing
$(y,\tau)$ and $(x,t)$ in turn gives upper and lower tests,
which we patch with $w$ outside balls of radius $\delta<r/2$.
Their gradients have lengths at least $L\varphi'(r)-m_1\|D\zeta\|_\infty>0$
for large $L$, with the norm taken on $B_2$. Write $A_i(z)$ for
their increments, value at the contact minus value at its translate
by $z$. Subtracting the inequalities cancels the time terms
$a_0(t_\nu-\tau_\nu)/\nu$, giving
\begin{equation*}
 \pv\int_{B_1}\bigl(F(A_1(z))-F(A_2(z))\bigr)K(z)\,dz
 \le C_{\mathrm{time}}
 :=2C_0+2a_0\|\chi'\|_\infty.
\end{equation*}
Write $I_E$ for the integral on a symmetric region $E$, deleting
the same $B_\eta$ from both terms and then letting $\eta\downarrow0$.
The model increments are
\begin{align*}
 \widehat A_1(z)&=L\{\varphi(r)-\varphi(|a_\nu+z|)\}
 +m_1\{\zeta(x_\nu)-\zeta(x_\nu+z)\},
 \\
 \widehat A_2(z)&=L\{\varphi(|a_\nu-z|)-\varphi(r)\}.
\end{align*}
On $B_\delta$ we have $A_i=\widehat A_i$ and elsewhere $A_i$ are
increments of $w$. For $|z|\le\theta r$ with $\theta<1/2$, the
mean value theorem and $L\varphi(r)\le\osc w$ give
\begin{equation*}
 |\widehat A_1(z)|+|\widehat A_2(z)|
 \le C\{L\varphi'(r)|z|+|D\zeta(x_\nu)||z|+|z|^2\}
 \le A_*.
\end{equation*}
Thus all flux arguments lie in a fixed bounded interval.

\smallskip
\noindent\emph{The joint cone estimate.}
Put $e=a_\nu/r$,
\begin{equation*}
 P=L\varphi'(r)e,\qquad q=m_1D\zeta(x_\nu),\qquad
 \ell_1(z)=-(P+q)\cdot z,\quad \ell_2(z)=-P\cdot z.
\end{equation*}
For parameters $\theta$ and $\delta$ fixed below, set
\begin{align*}
 \mathcal C&:=\{z\in B_{\theta r}:
 |e\cdot z|\ge(1-\theta)|z|\},
 \\
 D_1&:=B_\delta\setminus\mathcal C,\qquad
 D_2:=B_{\widetilde r}\setminus(\mathcal C\cup D_1),\qquad
 D_3:=B_1\setminus B_{\widetilde r},
\end{align*}
where $\delta\le\theta r<\widetilde r$. On
$\mathcal C\setminus B_\delta$, translating one point at a time
gives $A_1\ge\widehat A_1$ and $A_2\le\widehat A_2$ by maximality.
Since $F$ is increasing, it suffices to estimate the model increments
$\widehat A_1=\ell_1+R_1$ and $\widehat A_2=\ell_2-R_2$ on
$\mathcal C\cup D_1$. For $G(x)=\varphi(|x-y_\nu|)$ and
$e_x=(x-y_\nu)/|x-y_\nu|$,
\begin{equation}\label{eq:radial-hessian}
 D^2G=\varphi''e_x\otimes e_x
 +\frac{\varphi'}{|x-y_\nu|}(I-e_x\otimes e_x).
\end{equation}
For $z\in\mathcal C$ and $|t|\le1$ we have $|a_\nu+tz|\asymp r$,
and the component of $z$ perpendicular to $a_\nu+tz$ has length
at most $C\sqrt\theta|z|$. Thus \eqref{eq:radial-hessian} is
negative in direction $z$ if $\theta<c(1-\gamma)$ for the power
profile or $\theta=\varepsilon|\log r|^{-2}$ with $\varepsilon$
small for the Lipschitz profile. Taylor's formula, taking $L$ large
to absorb $m_1\|D^2\zeta\|_\infty$, gives
\begin{equation}\label{eq:R-cone}
 R_i(z)\ge cLd(r)|z|^2,\qquad
 |R_i(z)|\le CL\frac{\varphi'(r)}r|z|^2,
 \qquad i=1,2,
\end{equation}
where $d(r)=r^{\gamma-2}$ for the power profile and
$d(r)=1/(r|\log r|^2)$ for the Lipschitz profile. As $|P|\ge cL$ and $q$ is bounded, we may assume
$|q|\le|P|/4$. Hence $|\ell_i(z)|\ge cL\varphi'(r)|z|$ on the cone,
and \eqref{eq:R-cone} gives $|R_i|\le|\ell_i|/4$ for $\theta$
small. Neither interval from $\ell_i$ to $\widehat A_i$ crosses
zero. By \eqref{eq:F-derivative-comparison}, both
$F(\widehat A_1)-F(\ell_1)$ and $F(\ell_2)-F(\widehat A_2)$
are therefore bounded below, even for $1<p<2$, by
\begin{equation}\label{eq:cone-principal}
 c\{L\varphi'(r)\}^{p-2}Ld(r)|z|^p.
\end{equation}
In the remaining difference $F(\ell_1)-F(\ell_2)$, the $J_p$ terms
integrate to zero on each $\mathcal C\setminus B_\eta$ by symmetry.
Using \eqref{eq:E-prime} and $|\ell_1-\ell_2|\le |q||z|$ gives
\begin{equation}\label{eq:middle-error}
 \left|\pv\int_{\mathcal C}
 \bigl(F(\ell_1)-F(\ell_2)\bigr)K\,dz\right|
 \le C|q|\{L\varphi'(r)\}^{p-1}
 \int_{\mathcal C}|z|^pK(z)\,dz.
\end{equation}

The spherical caps have measure comparable to $\theta^{(n-1)/2}$,
so
\[
 \int_{\mathcal C}|z|^pK(z)\,dz\asymp\theta^\mu r^{p-sp},
 \qquad \mu=p-sp+\frac{n-1}{2}.
\]
For $\varphi(r)=r^\gamma$, take $\theta=\varepsilon$ and
$\delta=\varepsilon_1r$ with $0<\varepsilon_1\ll\varepsilon$.
Then \eqref{eq:cone-principal}--\eqref{eq:middle-error} give
\begin{equation}\label{eq:holder-cone-positive}
 I_{\mathcal C}\ge(c-C|q|r)
 L^{p-1}r^{\gamma(p-1)-sp}.
\end{equation}
For the Lipschitz profile put $\ell_r=|\log r|$, $\beta=\mu+1$,
$\rho=\beta/(p-sp)$, and choose
$\theta=\varepsilon\ell_r^{-2}$, $\delta=\varepsilon_1r\ell_r^{-2\rho}$.
This yields
\begin{equation}\label{eq:lip-cone-positive}
 I_{\mathcal C}\ge(c-C|q|r\ell_r^2)
 L^{p-1}r^{p-1-sp}\ell_r^{-2\beta}.
\end{equation}

\smallskip
\noindent\emph{The inner nonconical region.}
On $D_1$, Taylor's formula gives
$|R_i(z)|\le CL\varphi'(r)|z|^2/r$. Integrating
\eqref{eq:F-derivative-comparison} even over a segment crossing zero
gives
\begin{equation}\label{eq:cross-zero}
 |F(\ell_i\pm R_i)-F(\ell_i)|
 \le C|R_i|\bigl(|\ell_i|+|\ell_i\pm R_i|\bigr)^{p-2}.
\end{equation}
For $p\ge2$ use $|\ell_i|+|R_i|\le CL\varphi'(r)|z|$ to bound the
right-hand side by
\begin{equation}\label{eq:D1-pointwise-super}
 C\{L\varphi'(r)\}^{p-1}|z|^p/r,
 \qquad |z|<\delta\le r.
\end{equation}
For $1<p<2$, write $\omega=z/|z|$, $e_1=(P+q)/|P+q|$ and $e_2=P/|P|$.
Since $|\ell_i|+|\ell_i\pm R_i|\ge|\ell_i|$ and $p-2<0$,
\eqref{eq:cross-zero} gives the bound in \eqref{eq:D1-pointwise-super}
with the additional factor $|\omega\cdot e_i|^{p-2}$. This factor
is integrable on $\mathbb S^{n-1}$ since $p-2>-1$, and equals one
for $n=1$. Thus
\begin{equation*}
 \sum_{i=1}^2\int_{D_1}
 |F(\ell_i\pm R_i)-F(\ell_i)|K\,dz
 \le C\{L\varphi'(r)\}^{p-1}r^{-1}\delta^{p-sp}.
\end{equation*}
As $D_1$ is symmetric, \eqref{eq:middle-error} holds on $D_1$
as well. Combining the bounds gives
\begin{equation}\label{eq:D1-general}
 I_{D_1}\ge
 -C\{L\varphi'(r)\}^{p-1}(r^{-1}+|q|)\delta^{p-sp}.
\end{equation}
Since $\rho(p-sp)=\beta$ in the logarithmic case, choosing
$\varepsilon_1$ small and $L$ large absorbs \eqref{eq:D1-general}
into \eqref{eq:holder-cone-positive} or \eqref{eq:lip-cone-positive}.
The two profiles therefore give, respectively,
\begin{align}
 I_{\mathcal C}+I_{D_1}
 &\ge cL^{p-1}r^{\gamma(p-1)-sp},
 \label{eq:holder-cone}\\
 I_{\mathcal C}+I_{D_1}
 &\ge cL^{p-1}r^{p-1-sp}\ell_r^{-2\beta}.
 \label{eq:lip-cone}
\end{align}

\smallskip
\noindent\emph{The intermediate and far regions.}
On $D_2$, $A_1,A_2$ are increments of $w$. Translating $x_\nu$
and $y_\nu$ simultaneously by $z$ gives
\begin{equation}\label{eq:D2-order}
 A_1(z)-A_2(z)\ge
 m_1\{\zeta(x_\nu)-\zeta(x_\nu+z)\}=:h(z).
\end{equation}
We have $|h|\le C(|D\zeta(x_\nu)||z|+|z|^2)$ and
$(A_2-A_1)_+\le |h|$ by \eqref{eq:D2-order}. Thus
\eqref{eq:F-derivative-comparison} gives
\begin{equation*}
 F(A_1)-F(A_2)\ge
 \begin{cases}
 -C(|A_1|+|A_2|)^{p-2}|h|,&p\ge2,\\
 -C|h|^{p-1},&1<p<2.
 \end{cases}
\end{equation*}
Polar integration with the spatial $C^{0,\kappa}$ bound yields
\begin{align}
 I_{D_2}
 &\ge-C[w]_{C^\kappa}^{p-2}
 \biggl(
 \int_\delta^{\widetilde r}
 \tau^{\kappa(p-2)-sp+1}\,d\tau
 +|D\zeta(x_\nu)|
 \int_\delta^{\widetilde r}
 \tau^{\kappa(p-2)-sp}\,d\tau
 \biggr),\quad p\ge2,
 \label{eq:D2-super}\\
 I_{D_2}
 &\ge-C\biggl(
 \int_\delta^{\widetilde r}\tau^{2(p-1)-sp-1}\,d\tau
 +|D\zeta(x_\nu)|^{p-1}
 \int_\delta^{\widetilde r}\tau^{p-1-sp-1}\,d\tau
 \biggr).
 \label{eq:D2-sub}
\end{align}
The second estimate applies when $1<p<2$. For fixed $L$, take
$\nu$ small enough that
$|w(y_\nu,t_\nu)-w(y_\nu,\tau_\nu)|\le r^\kappa$,
using \eqref{eq:time-coalescence}. Positivity of the maximum gives
$m_1\zeta(x_\nu)\le w(x_\nu,t_\nu)-w(y_\nu,\tau_\nu)\le Cr^\kappa$,
so $|D\zeta(x_\nu)|\le Cr^{\kappa(m-1)/m}$.
Finally $|I_{D_3}|\le C$ by separation from the origin.

\smallskip
\noindent\emph{Bootstrap and the final profile.}
Starting with $\kappa=0$, estimates
\eqref{eq:holder-cone}, \eqref{eq:D2-super}, and
\eqref{eq:D2-sub} improve the spatial exponent to every
\begin{equation}\label{eq:bootstrap}
 \gamma<\min\left\{1,\kappa+\frac1{p-1}\right\}.
\end{equation}
Indeed, the lower endpoints in the two estimates for $I_{D_2}$
give the powers
\begin{align}
 &r^{\kappa(p-2)+2-sp},\qquad
 r^{\kappa(p-2)+1+\kappa(m-1)/m-sp}
 &&(p\ge2),\label{eq:bootstrap-powers-super}\\
 &r^{2(p-1)-sp},\qquad
 r^{p-1-sp+\kappa(m-1)(p-1)/m}
 &&(1<p<2).\label{eq:bootstrap-powers-sub}
\end{align}
By \eqref{eq:bootstrap}, for $m$ sufficiently large every exponent in
\eqref{eq:bootstrap-powers-super}--\eqref{eq:bootstrap-powers-sub} is
strictly greater than $\gamma(p-1)-sp$. The latter is negative
since $\gamma<1$ and $sp>p-1$, so logarithms arising from borderline
integrals are harmless. Summing over the four regions gives
\begin{equation*}
 (cL^{p-1}-C_\kappa)r^{\gamma(p-1)-sp}\le C_{\mathrm{time}}+C,
\end{equation*}
which is impossible for large $L$.

For any $0<\kappa<1$ choose a finite sequence
$0=\kappa_0<\cdots<\kappa_N=\kappa$
with $\kappa_j-\kappa_{j-1}<1/(p-1)$. For $0\le j\le N+1$, set
\begin{equation*}
 R_j=\frac32-\frac{j}{2(N+1)},\qquad
 T_j=-\frac78+\frac{3j}{8(N+1)}.
\end{equation*}
At step $j=1,\ldots,N$, take
$(r_1,r_2)=(R_j,R_{j-1})$ and $(T_-,T_+)=(T_{j-1},T_j)$.
Both contact times and all translations in $D_2$ lie in the preceding
cylinder, so induction gives the uniform $C^{0,\kappa_j}$ estimate
on $B_{R_j}\times[T_j,0]$, including $t=0$ by continuity.
For the final step take $(r_1,r_2)=(R_{N+1},R_N)$ and
$(T_-,T_+)=(T_N,T_{N+1})$. The $C^{0,\kappa}$ bound is now
independent of the final choice of $L$.

For $p\ge2$, choose $\kappa$ close to one and then $m$ large so that
\begin{equation*}
 \kappa(p-2)-sp+2>0,\qquad
 \kappa(p-2)-sp+1+\kappa\frac{m-1}{m}>0.
\end{equation*}
Then \eqref{eq:D2-super} is bounded below uniformly in the Lipschitz
step. For $1<p<2$ any $0<\kappa<1$ suffices. On substituting
$\delta=\varepsilon_1r\ell_r^{-2\rho}$ in \eqref{eq:D2-sub}, the
powers in \eqref{eq:bootstrap-powers-sub} exceed $p-1-sp$ by $p-1$
and $\kappa(m-1)(p-1)/m$, respectively. These gains absorb every
fixed power of $\ell_r$. Thus in both cases
$I_{D_2}\ge-C(1+r^{p-1-sp}\ell_r^{-2\beta})$.
With \eqref{eq:lip-cone} this gives
\[
 (cL^{p-1}-C)r^{p-1-sp}\ell_r^{-2\beta}\le C_{\mathrm{time}}+C .
\]
Since $L\varphi(r)\le\osc w$, we have $r\le C/L$. Hence $sp>p-1$
implies $r^{p-1-sp}\ell_r^{-2\beta}\to\infty$, contradicting
\eqref{eq:same-time-gap}. On $B_{r_1}$ the localization term vanishes.
Interchanging $x$ and $y$ gives \eqref{eq:abstract-lip}, including
$t=0$ by continuity. Here $\nu\downarrow0$ for each fixed $L$ before
$L$ tends to infinity. For the cone estimates for the odd flux and
the time localization, see \cite[Sections 2--4]{BiswasTopp2025} and
\cite[Section 5]{Prasad2026}, respectively.
\end{proof}

\begin{proof}[Proof of Theorem~\ref{thm:main}]
Set $\widetilde u(x,t)=m^{-1}u(x_0+Rx,t_0+R^{sp}t)$ and
$v=\log\widetilde u$. The kernel $R^{n+sp}K(Rz)$ has the original
ellipticity constants, and $1\le\widetilde u\le\kappa=M/m$ in
$B_4\times(-4,0]$. Fix $\xi\in B_1$ and $\tau\in(-1,0]$.
Apply Proposition~\ref{prop:abstract-lipschitz} to
$w(X,T)=v(\xi+X/2,\tau+2^{-sp}T)$. The ambient cylinder
\[
 B_{3/2}(\xi)\times(\tau-2\cdot2^{-sp},\tau]
 \subset B_4\times(-4,0]
\]
has contact region in $B_{3/4}(\xi)\subset B_2$.
With $\rho=1/2$, Lemma~\ref{lem:tail} and
Proposition~\ref{prop:touching} give the required inequalities with
$a_0=p-1$ and source bound $2^{-sp}C_0$. By \eqref{eq:C0-bound}
this depends only on the data in \eqref{eq:main-estimate}. Thus
$[v(\cdot,\tau)]_{C^{0,1}(B_{1/4}(\xi))}\le C$.
Partitioning line segments gives the same bound on $B_1$.
Since the exponential is $\kappa$-Lipschitz on $[0,\log\kappa]$,
rescaling gives \eqref{eq:main-estimate}.
\end{proof}

\section{Logarithmic differences and weighted energy}
\label{sec:log-differences}

Throughout this section $p>2$, $sp>p-1$ and $\sigma=sp-p+2\in(1,2)$.

\subsection{The logarithmic difference equation}
\label{subsec:log-difference-equation}

We work at unit scale with the standard kernel.  Fix an even cutoff
$\chi\in C_c^\infty(B_2)$ with $0\le\chi\le1$, $\chi=1$ on $B_1$,
and $|\nabla\chi|\le C(n)$.  For $x\in B_4$, define
\begin{align}
 g_\chi[U](x,t)
 &:=-\int_{\R^n}\{1-\chi(x-y)\}
 \frac{J_p(U(x,t)-U(y,t))}{|x-y|^{n+sp}}\,dy,
 \notag\\
 f_\chi(x,t)&:=U(x,t)^{1-p}g_\chi[U](x,t).
 \label{eq:smooth-divided-source}
\end{align}
We retain only pairs in the positive phase. For a spatial difference
$\delta_hU$, the time term in the original equation is
$\partial_t(b_h\delta_hU)$, where
$b_h=\int_0^1J_p'(U+\theta\delta_hU)\,d\theta$. Testing by
$\delta_hU$ would require control of $(\partial_tb_h)(\delta_hU)^2$.
Taking logarithms first gives a constant time coefficient at the
expense of symmetry in the spatial kernel.

\begin{lemma}
\label{lem:smooth-tail-lipschitz}
Let $J$ be a time interval.  Suppose that $1\le U\le\kappa$ in
$B_8\times J$, that
$[U(\cdot,t)]_{C^{0,1}(B_4)}\le L_0$ uniformly for $t\in J$, and that
$\Tail_\infty(U;0,8,J)\le T_0$.  Then
\begin{equation}\label{eq:smooth-source-lipschitz}
 \|f_\chi(\cdot,t)\|_{C^{0,1}(B_4)}
 \le C(n,p,s,\kappa,L_0,T_0)
\end{equation}
for almost every $t$.
\end{lemma}

\begin{proof}
The kernel $H(x,y)=(1-\chi(x-y))|x-y|^{-n-sp}$ satisfies
\begin{equation}\label{eq:Hxy-derivative}
 |\nabla_x H(x,y)|\le C\ind_{\{|x-y|\ge1/2\}}|x-y|^{-n-sp-1}.
\end{equation}
For $x,x'\in B_4$ with $0<|x-x'|<1/4$, this bound and
$J_p'(q)=(p-1)|q|^{p-2}$ give, suppressing $t$,
\[
 |g_\chi[U](x)|+
 \frac{|g_\chi[U](x)-g_\chi[U](x')|}{|x-x'|}
 \le C\int_{|x-y|\ge1/4}\frac{1+|U(y)|^{p-1}}{|x-y|^{n+sp}}\,dy.
\]
Split the integral at $\partial B_8$ and use the local bound and
the tail, respectively. The supremum bound handles larger increments.
Since $1\le U\le\kappa$, multiplication by $U^{1-p}$ gives
\eqref{eq:smooth-source-lipschitz}.
\end{proof}

\begin{remark}
\label{rem:scaled-smooth-separation}
Let \(\chi_r(z)=\chi(z/r)\), where \(0<r\le1/8\).  The proof of
Lemma~\ref{lem:smooth-tail-lipschitz}, with \(1/2\) replaced by
\(r/2\) in \eqref{eq:Hxy-derivative}, gives
\begin{equation*}
 \|f_{\chi_r}(\cdot,t)\|_{C^{0,1}(B_4)}
 \le C(n,p,s,\kappa,L_0,T_0)(1+r^{-sp-1}).
\end{equation*}
The retained interactions have length at most \(2r\). The
separation radius $r$ is fixed in physical variables, so the factor
$1+r^{-sp-1}$ must be retained when rescaling the source.
\end{remark}

Since $F$ is not odd, the logarithmic weak formulation retains both
orientations of each pair.

\begin{lemma}
\label{lem:oriented-log-weak}
Let $U$ be a local weak solution of \eqref{eq:trudinger}, put
$v=\log U$, and suppose that $U$ is bounded above, bounded away
from zero, and spatially Lipschitz on a neighbourhood of the retained
interaction region.  Then
\begin{align}
 &-(p-1)\int v\,\partial_t\phi
 +\frac12\int\!\!\iint
 \frac{\chi(x-y)}{|x-y|^{n+sp}}
 \Big\{F(v(x)-v(y))\phi(x)
 \label{eq:oriented-log-weak}\\
 &\hspace{48mm}
 +F(v(y)-v(x))\phi(y)\Big\}
 =\int f_\chi\phi                                      \notag
\end{align}
for every smooth test function $\phi$ whose space--time support and
retained interactions lie in that neighbourhood.  The time integrals
in \eqref{eq:oriented-log-weak} are over the test interval, and the
double integrals are over $\R^n\times\R^n$.
\end{lemma}

\begin{proof}
On the positive region $b=U^{p-1}$ belongs locally to $L^p_tW^{s,p}_x$.
The near-field flux and the bounded separated source give
$\partial_tb\in L^{p'}_t(W^{s,p}_0)^*$ locally, $p'=p/(p-1)$.
Take Steklov averages of the localized equation and test by
$\phi/b_\varepsilon$, where $b_\varepsilon$ is the average of $b$.
The positive lower bound permits spatial approximation of this test.
The time term is
\[
 \int\frac{\phi}{b_\varepsilon}\,\partial_t b_\varepsilon
 =-\int\log b_\varepsilon\,\partial_t\phi
 \longrightarrow -(p-1)\int v\,\partial_t\phi .
\]
The averages and their reciprocals converge strongly in the local
energy space, and the averaged flux converges in its dual.
In the spatial pairing use
$U(x)^{1-p}J_p(U(x)-U(y))=F(v(x)-v(y))$ in each orientation.
Writing $F=J_p+E$, the odd part $J_p$ pairs with $\phi(x)-\phi(y)$
and $|E(v(x)-v(y))|\le C|x-y|^p$ by Lemma~\ref{lem:F-structure}.
Both contributions are integrable at the diagonal since
$\int_0^1 r^{p-sp-1}\,dr<\infty$.
\end{proof}

For $a>0$ set $F_a(q)=a^{1-p}F(aq)$ and denote its odd and even
parts by $F_a^{\rm o}$ and $F_a^{\rm e}$. Set $F_0=J_p$, the
locally uniform limit as $a\downarrow0$.

\begin{lemma}
\label{lem:normalized-flux-parts}
For every \(a\ge0\) and $c_0>0$ there is $C=C(p,c_0)$ such that, if
$|aq|\le c_0$, then
\begin{align}
 |F_a^{\rm e}(q)|+|q|\,|(F_a^{\rm e})'(q)|
 &\le Ca|q|^p,
 \label{eq:Fa-even}\\
 |F_a^{\rm o}(q)-J_p(q)|
 +|q|\,|(F_a^{\rm o})'(q)-J_p'(q)|
 &\le Ca^2|q|^{p+1}.
 \label{eq:Fa-odd}
\end{align}
With $0/0=0$,
\begin{equation}\label{eq:exact-sector-ratio}
 \frac{|(F_a^{\rm e})'(q)|}{(F_a^{\rm o})'(q)}
 =\left|\tanh\frac{paq}{2}\right|
 \le \frac p2a|q|.
\end{equation}
\end{lemma}

\begin{proof}
The case $a=0$ is immediate. For $a>0$,
\begin{align}
 F_a'(q)&=(p-1)e^{-aq}\left|\frac{1-e^{-aq}}a\right|^{p-2},
 \label{eq:Fa-prime}\\
 F_a(-q)&=-e^{(p-1)aq}F_a(q),\qquad F_a'(-q)=e^{paq}F_a'(q).
 \label{eq:Fa-reflection}
\end{align}
The derivative identity gives \eqref{eq:exact-sector-ratio}.
Write $F_a(q)=J_p(q)B(aq)$, where $B(r)=((1-e^{-r})/r)^{p-1}$
extends smoothly across zero with $B(0)=1$. On $[-c_0,c_0]$,
$B(r)=1-(p-1)r/2+O(r^2)$ and $B'(r)=-(p-1)/2+O(r)$.
The linear term in $J_p(q)B(aq)$ is even in $q$, which gives
\eqref{eq:Fa-even} and \eqref{eq:Fa-odd}.
\end{proof}

For $a\ge0$ and a nonnegative even cutoff $\chi$, consider the
rescaled form of \eqref{eq:oriented-log-weak},
\begin{equation}\label{eq:normalized-oriented-equation}
 \begin{aligned}
 &-(p-1)\int v\,\partial_t\phi\\
 &\quad+\frac12\int\!\!\iint
 \frac{\chi(x-y)}{|x-y|^{n+sp}}
 \bigl(F_a(\delta_{xy}v)\phi(x)+F_a(-\delta_{xy}v)\phi(y)\bigr)
 =\int g\phi .
 \end{aligned}
\end{equation}

For $e\in\mathbb S^{n-1}$ and $h\ne0$, set
\begin{equation*}
 D_h^ev(x,t):=\frac{v(x+he,t)-v(x,t)}h,
 \qquad W_{h,e}:=D_h^ev,
\end{equation*}
and
\begin{equation}\label{eq:Q0-Qh}
 Q_0(x,y,t)=v(x,t)-v(y,t),
 \qquad Q_h(x,y,t)=v(x+he,t)-v(y+he,t).
\end{equation}
The difference equation has kernel
\begin{equation}\label{eq:log-difference-kernel}
 \mathbb K_{h,e}^a(x,y,t)=\frac{\chi(x-y)}{|x-y|^{n+sp}}
 \int_0^1 F_a'\bigl((1-\theta)Q_0+\theta Q_h\bigr)\,d\theta .
\end{equation}
Writing $\mathbb K=\mathbb K_{h,e}^a$ and transposing in $x,y$, set
\begin{equation}\label{eq:kernel-sym-skew}
 \mathbb K_{h,s}^a=\tfrac12(\mathbb K+\mathbb K^\mathsf T),
 \qquad
 \mathbb K_{h,a}^a=\tfrac12(\mathbb K-\mathbb K^\mathsf T).
\end{equation}

\begin{proposition}
\label{prop:log-sector}
Let $B_{2R_*}(x_c)\times I$ be compactly contained in the equation
domain, assume that $\chi(z)=1$ for $|z|\le2R_*$, and take $h$ small
enough that the translated segments below remain in this cylinder.
Suppose that $|\nabla v|\le H$ almost everywhere there and
$aHR_*\le c_0$, and use the spatially Lipschitz representative of $v$.
Then
\begin{align}
 0\le \mathbb K_{h,s}^a(x,y,t)
 &\le C H^{p-2}|x-y|^{-n-\sigma},
 \label{eq:log-kernel-upper}\\
 |\mathbb K_{h,a}^a(x,y,t)|
 &\le C aH|x-y|\,\mathbb K_{h,s}^a(x,y,t)
 \label{eq:log-kernel-sector}
\end{align}
for almost every $(x,y,t)$ with $0<|x-y|\le R_*$ whose original
and translated segments lie in $B_{2R_*}(x_c)$, where
$C=C(p,c_0)$. If, in addition,
$e_0\cdot\nabla v\ge\ell>0$ and $|\nabla v|\le H$, define
\begin{equation*}
 \Gamma_{e_0,\ell,H}:=
 \left\{z\ne0:
 \min_{\varepsilon\in\{-1,1\}}
 \left|\frac z{|z|}-\varepsilon e_0\right|
 \le\frac{\ell}{4H}\right\}.
\end{equation*}
Then, for the same pairs,
\begin{equation}\label{eq:log-kernel-cone-lower}
 \mathbb K_{h,s}^a(x,y,t)
 \ge c\ell^{p-2}|x-y|^{-n-\sigma}
 \ind_{\Gamma_{e_0,\ell,H}}(y-x).
\end{equation}
Here $c=c(p,c_0)>0$. Write $\Delta w=w(x)-w(y)$ and
$\Sigma w=w(x)+w(y)$. For tests supported in $B_{R_*}(x_c)\times I$
for which both translates are admissible,
\begin{equation}\label{eq:log-difference-weak}
 \begin{aligned}
 &-(p-1)\int W_{h,e}\,\partial_t\phi\\
 &\quad+\frac12\int\!\!\iint \Delta W_{h,e}
 \bigl(\Delta\phi\,\mathbb K_{h,s}^a+\Sigma\phi\,\mathbb K_{h,a}^a\bigr)
 =\int D_h^eg\,\phi .
 \end{aligned}
\end{equation}
\end{proposition}

\begin{proof}
Subtract spatial translates of \eqref{eq:normalized-oriented-equation}
and use the mean-value formula. Interchanging $x,y$ negates the
argument of $F_a'$ in \eqref{eq:log-difference-kernel}, giving
\eqref{eq:log-difference-weak}. Since $|Q_0|,|Q_h|\le H|x-y|$,
\eqref{eq:Fa-prime} and \eqref{eq:exact-sector-ratio} yield
\eqref{eq:log-kernel-upper} and \eqref{eq:log-kernel-sector}.
For a unit vector $\nu$ in the cap about $e_0$,
$\nu\cdot\nabla v\ge\ell-H|\nu-e_0|\ge3\ell/4$ a.e., with the
opposite inequality for the opposite cap. Absolute continuity on
almost every line gives $Q_0,Q_h$ of the same sign and modulus at
least $3\ell|x-y|/4$. Now \eqref{eq:Fa-prime} gives
\eqref{eq:log-kernel-cone-lower}.
\end{proof}

\subsection{Weighted energy estimates}
\label{subsec:weighted-energy}

The extra factor $|x-y|$ in the sector bound makes the skew part
controllable by the symmetric energy when $\sigma<2$.
We use the convention $0/0=0$.

\begin{lemma}
\label{lem:sector-kato}
Let $\mathcal D=\mathcal D^{\mathsf T}\subset
B_{2R}\times B_{2R}$ and suppose that $|x-y|\le R$ on $\mathcal D$.
Assume that $K_s=K_s^{\mathsf T}\ge0$ and
$K_a=-K_a^{\mathsf T}$ satisfy
\begin{equation*}
 K_s(x,y)\le\Lambda_0|x-y|^{-n-\sigma},
 \qquad |K_a(x,y)|\le\varepsilon|x-y|K_s(x,y).
\end{equation*}
Then
\begin{equation}\label{eq:sector-kato-bound}
 \sup_{x\in B_{2R}}
 \int_{\{y:(x,y)\in\mathcal D\}}
 \frac{|K_a(x,y)|^2}{K_s(x,y)}\,dy
 \le C(n,\sigma)\Lambda_0\varepsilon^2R^{2-\sigma}.
\end{equation}
Consequently, for $\eta>0$,
\begin{equation}\label{eq:antisymmetric-absorption}
 \left|\iint_{\mathcal D}\Delta W\,\Sigma\phi\,K_a\right|
 \le\eta\iint_{\mathcal D}|\Delta W|^2K_s
 +C_\eta\Lambda_0\varepsilon^2R^{2-\sigma}\|\phi\|_{L^2(B_{2R})}^2 .
\end{equation}
The estimates integrate in time under uniform hypotheses.
\end{lemma}

\begin{proof}
The quotient in \eqref{eq:sector-kato-bound} is bounded by
$\varepsilon^2|x-y|^2K_s(x,y)$.  Polar integration gives
$C\Lambda_0\varepsilon^2\int_0^Rr^{1-\sigma}\,dr$.
Cauchy--Schwarz in $K_s\,dx\,dy$ and Young's inequality give
\eqref{eq:antisymmetric-absorption}.
\end{proof}

We can now prove the weighted estimate without a conical lower bound.

\begin{proof}[Proof of
Theorem~\ref{thm:unconditional-nonlinear-energy}]
By translation and the normalization
\begin{equation}\label{eq:unconditional-normalization}
 U(X,T)=\frac{u(x_0+RX,t_0+R^{sp}T)}m,
 \qquad v=\log U,
\end{equation}
it is enough to prove the estimate for $R=m=1$ and
$(x_0,t_0)=(0,0)$.  Theorem~\ref{thm:main}, applied at radius $4$,
and Lemma~\ref{lem:smooth-tail-lipschitz} give
\begin{equation*}
 \|\nabla v\|_{L^\infty(B_4\times(-4^{sp},0])}\le H_0,
 \qquad
 \esssup_t\|f_\chi(\cdot,t)\|_{C^{0,1}(B_4)}\le L_f,
\end{equation*}
where $H_0,L_f$ depend only on the data in
\eqref{eq:unconditional-energy-constant}. Indeed $4\cdot4^{sp}\le16^{sp}$,
and splitting the tail at radius $16$ controls the tail at radius $8$
since $U\le M/m$ in the intervening annulus. Fix $I=(-2,0)$,
$e\in\mathbb S^{n-1}$ and $0<|h|<1/8$. Take
$\eta\in C_c^\infty(B_{3/2})$, $0\le\eta\le1$, equal to one on
$B_1$, with $|\nabla\eta|\le C$. On the set
\[
 \mathcal D=\{(x,y):\chi(x-y)\ne0,\ 
                 x\in B_{3/2}\ \text{or}\ y\in B_{3/2}\}
\]
both endpoints and their translates by $he$ lie in $B_4$, since
$3/2+2+1/8<4$. Subtracting translates in \eqref{eq:oriented-log-weak}
therefore gives \eqref{eq:log-difference-weak} on $B_{3/2}\times I$
with $a=1$ and $g=f_\chi$.

Write $W_h=D_h^ev$, $K_s=\mathbb K_{h,s}^1$, $K_a=\mathbb K_{h,a}^1$
and $S_h=|Q_0|+|Q_h|\le2H_0|x-y|$. The elementary comparison
\[
 \int_0^1|(1-\theta)q+\theta r|^{p-2}\,d\theta
 \asymp_p (|q|+|r|)^{p-2}
\]
together with \eqref{eq:exact-sector-ratio} and \eqref{eq:Fa-prime}
gives, on $\mathcal D$,
\begin{equation}\label{eq:unconditional-Ks-comparison}
 K_s\asymp\chi(x-y)\frac{S_h^{p-2}}{|x-y|^{n+sp}}
 \le C|x-y|^{-n-\sigma},\qquad
 |K_a|\le C|x-y|K_s ,
\end{equation}
with constants depending on $p,H_0$. Writing
$\mathcal D_x=\{y:(x,y)\in\mathcal D\}$, we obtain from
Lemma~\ref{lem:sector-kato} and the Lipschitz bound on $\eta$
\[
 A_a:=\sup_x\int_{\mathcal D_x}\frac{|K_a|^2}{K_s}\,dy\le C,\qquad
 \sup_x\int_{\mathcal D_x}|\Delta\eta|^2K_s\,dy
 \le C\int_0^2r^{1-\sigma}\,dr\le C .
\]

For fixed $h$, $|W_h|\le H_0$ and
$|\Delta W_h|\le2H_0|x-y|/|h|$ on these pairs. Thus
$E_h(t)=\iint_{\mathcal D}|\Delta W_h|^2K_s$ belongs to $L^1(I)$
and $\eta W_h\in L^2(I;H_0^{\sigma/2}(B_{3/2}))$.
Testing the difference equation against $\eta\psi$ and applying
Cauchy--Schwarz to both kernels gives
\[
 \|\partial_t(\eta W_h)\|_{H^{-\sigma/2}(B_{3/2})}
 \le C\bigl(E_h(t)^{1/2}+L_f\bigr).
\]
The Hilbert space chain rule thus permits the test $\zeta\eta^2W_h$
up to each $\tau<0$, where $0\le\zeta\le1$ vanishes near $-2$,
equals one on $[-1,0]$ and satisfies $|\zeta'|\le C$.

Set $\mathcal I_h(t)=\iint_{\mathcal D}\Sigma(\eta^2)|\Delta W_h|^2 K_s$.
Expanding the symmetric term and using the cutoff bound gives
\begin{equation*}
 \frac12\iint_{\mathcal D}\Delta W_h\,\Delta(\eta^2W_h)K_s
 \ge c\mathcal I_h(t)-C.
\end{equation*}
For the skew term use
\begin{equation*}
 |\Sigma(\eta^2 W_h)|^2\le\Sigma(\eta^2)\,\Sigma(\eta^2 W_h^2)
\end{equation*}
and Cauchy--Schwarz to obtain
\begin{equation*}
 \left|\iint_{\mathcal D}\Delta W_h\,\Sigma(\eta^2W_h)K_a\right|
 \le\varepsilon\mathcal I_h(t)
      +C_\varepsilon A_a\int\eta^2 W_h^2 .
\end{equation*}
Absorb the first term, bound the terms with $\zeta'$ and
$D_h^ef_\chi$ by $C(H_0^2+H_0L_f)$ and let $\tau\uparrow0$. This gives
\begin{equation}\label{eq:unconditional-W-energy}
 \sup_{0<|h|<1/8}\int_{-1}^0\iint_{B_1^2}
 |\Delta W_h|^2 K_s\,dx\,dy\,dt\le C .
\end{equation}

On $\mathcal P=\{(x,y)\in B_1^2:|x-y|<1\}$ we have $\chi(x-y)=1$.
Since $\Delta W_h=(Q_h-Q_0)/h$, the scalar inequality
\begin{equation*}
 |\mathbf V_p(q)-\mathbf V_p(r)|^2
 \le C_p(|q|+|r|)^{p-2}|q-r|^2
\end{equation*}
and \eqref{eq:unconditional-Ks-comparison}, \eqref{eq:unconditional-W-energy}
imply
\begin{equation*}
 \sup_{0<|h|<1/8}\int_{-1}^0\iint_{\mathcal P}
 \frac{|\mathbf V_p(Q_h)-\mathbf V_p(Q_0)|^2}
 {h^2|x-y|^{n+sp}}\,dx\,dy\,dt\le C .
\end{equation*}
For $G(x,y,t)=\mathbf V_p(v(x,t)-v(y,t))$ spatial differentiability
of $v$ gives convergence of the quotient to $e\cdot\nabla_{\rm d}G$
almost everywhere. Fatou's lemma and summation over the coordinate directions
give the bound for $\nabla_{\rm d}G$ on $\mathcal P$. By the chain rule,
\[
 |\nabla_{\rm d}G|^2
 =\frac{p^2}{4}|\Delta v|^{p-2}|\Delta\nabla v|^2
 \le C H_0^p|x-y|^{p-2},
\]
which also controls the integral over $B_1^2\setminus\mathcal P$.
Undoing \eqref{eq:unconditional-normalization} gives the factor $R^{n-2}$.
\end{proof}

\subsection{One-sided truncations}
\label{subsec:one-sided-truncations}

The truncation estimate below keeps the interaction between the
superlevel and sublevel sets.

\begin{lemma}
\label{lem:gap-preserving-truncation}
Let \(\mathcal D\subset\R^n\times\R^n\) be symmetric under interchange
of the variables, and set
\(\mathcal D_x=\{y:(x,y)\in\mathcal D\}\).  Let
\(K_s(x,y)=K_s(y,x)\ge0\),
\(K_a(x,y)=-K_a(y,x)\), and assume
\begin{equation}\label{eq:gap-truncation-sector}
 K_s+K_a\ge0,\qquad |K_a|\le d\,K_s,\qquad 0\le d<1.
\end{equation}
Set $z=(W-\phi)_+$, $r=(\phi-W)_+$ and
$\mathcal E_{\mathcal D}^{L}(w,w)=\iint_{\mathcal D}|\Delta w|^2L(x,y)\,dx\,dy$.
Whenever the following integrals are finite, one has the exact identity
\begin{align}
 &\frac12\iint_{\mathcal D}
 \Delta W\bigl(\Delta z\,K_s+\Sigma z\,K_a\bigr)
 \label{eq:gap-truncation-identity}\\
 &\quad=\frac12\mathcal E_{\mathcal D}^{K_s}(z,z)
 +\iint_{\mathcal D}r(y)z(x)(K_s+K_a)(x,y)\,dx\,dy\notag\\
 &\qquad\quad
 +\frac12\iint_{\mathcal D}\Delta\phi\,\Delta z\,K_s
 +\frac12\iint_{\mathcal D}\Delta z\,\Sigma z\,K_a
 +\frac12\iint_{\mathcal D}\Delta\phi\,\Sigma z\,K_a.\notag
\end{align}
If, in addition,
\begin{equation*}
 A_a:=\sup_x\int_{\mathcal D_x}
 \frac{|K_a(x,y)|^2}{K_s(x,y)}\,dy<\infty,
\end{equation*}
with the quotient zero where both kernels vanish, then, with
\[
 A=\{x:z(x)>0\},\qquad
 \Gamma_{K_s,\mathcal D}\phi(x)
 :=\int_{\mathcal D_x}|\phi(x)-\phi(y)|^2K_s(x,y)\,dy,
\]
one has
\begin{align}
 &\frac12\iint_{\mathcal D}
 \Delta W\bigl(\Delta z\,K_s+\Sigma z\,K_a\bigr)
 \label{eq:gap-truncation-lower}\\
 &\quad\ge
 \frac14\mathcal E_{\mathcal D}^{K_s}(z,z)
 +(1-d)\iint_{\mathcal D}r(y)z(x)K_s(x,y)\,dx\,dy\notag\\
 &\qquad
 -C\int_A\Gamma_{K_s,\mathcal D}\phi(x)\,dx
 -CA_a\|z\|_{L^2(\R^n)}^2.\notag
\end{align}
If $0\le z\le\delta$ and $\sup_A\Gamma_{K_s,\mathcal D}\phi\le C_\phi\delta^2$,
the total error is at most $C(C_\phi+A_a)\delta^2|A|$.
\end{lemma}

\begin{proof}
Since $zr=0$, exchanging $x$ and $y$ gives
\[
 -\frac12\iint_{\mathcal D}\Delta r(\Delta z\,K_s+\Sigma z\,K_a)
 =\iint_{\mathcal D}r(y)z(x)(K_s+K_a)(x,y)\,dx\,dy .
\]
Expanding $W=\phi+z-r$ proves \eqref{eq:gap-truncation-identity}.
By \eqref{eq:gap-truncation-sector}, $K_s+K_a\ge(1-d)K_s$.
Both $\Delta z$ and $\Sigma z$ vanish off
$\mathcal D_A=\{(x,y)\in\mathcal D:x\in A\ \text{or}\ y\in A\}$.
By symmetry,
\[
 \iint_{\mathcal D_A}|\Delta\phi|^2 K_s\le2\int_A\Gamma_{K_s,\mathcal D}\phi,
 \qquad
 \iint_{\mathcal D}|\Sigma z|^2\frac{|K_a|^2}{K_s}\le4A_a\|z\|_2^2.
\]
Cauchy--Schwarz and Young's inequality on the last three terms of
\eqref{eq:gap-truncation-identity} now give \eqref{eq:gap-truncation-lower},
absorbing one quarter of the $z$-energy. Finally,
$\|z\|_2^2\le\delta^2|A|$ when $z\le\delta$.
\end{proof}

\section{Gradient H\"older regularity}
\label{sec:unconditional-reduction}

Let $p>2$ and $1<\sigma=sp-p+2<2$. We use difference quotients
to justify the moving truncations of
\cite[Section~4]{GiovagnoliJesusSilvestreParabolic2026}.
At each scale either the gradient bound decreases or the gradient
is close to a unit vector and a linear H\"older estimate applies.

\subsection{Localization of difference quotients}

For an even smooth cutoff $\chi$ and $0<\gamma<1$, put
\begin{equation}\label{eq:new-transition-envelope}
 \Xi_\chi^{(\gamma)}(z)
 :=\sup_{|\zeta-z|\le\gamma|z|}
 \{\chi(\zeta)+|\zeta|\,|\nabla\chi(\zeta)|\}.
\end{equation}
The envelopes are uniformly bounded for dilates of a fixed cutoff.
We use the tail
\begin{equation}\label{eq:new-centered-derivative-tail}
 \mathcal S_\chi(z;R,I)
 :=\esssup_{t\in I}\int_{|y|>R}
 \frac{|z(y,t)-z(0,t)|^{p-1}\Xi_\chi^{(1/2)}(y)}
 {|y|^{n+sp+1}}\,dy.
\end{equation}

\begin{lemma}
\label{lem:new-full-pair-localization}
Let $z$ solve \eqref{eq:normalized-oriented-equation}, with right-hand
side $g$.  Suppose $|\nabla z|\le H$ on $B_R\times I$.
Take $\eta\in C_c^\infty(B_{3R/4})$, $\eta=1$ on $B_{R/2}$,
$0\le\eta\le1$, and $|\nabla\eta|\le C/R$.  Set
\[
 W_h=D_h^ez,\qquad \eta_h(x)=\eta(x+he),\qquad V_h=\eta_hW_h,
 \qquad 0<|h|<R/128.
\]
Assume that $|a(z(\xi,t)-z(y,t))|\le b$ on all pairs with
$\xi\in B_{R/3}$ and $\Xi_\chi^{(1/4)}(\xi-y)>0$, for almost every $t$.
Then $V_h$ solves
\[
 (p-1)\partial_tV_h+\mathcal L_{\mathbb K_{h,e}^a}V_h=f_h
 \quad\text{in } B_{R/4}\times I
\]
in the sense of \eqref{eq:log-difference-weak}, with kernel
\eqref{eq:log-difference-kernel}. If
\[
 D_R^{p-1}:=\esssup_{t\in I}\sup_{\xi\in B_{R/3}}
 \int_{|y-\xi|>R/8}
 \frac{|z(y,t)-z(\xi,t)|^{p-1}\Xi_\chi^{(1/4)}(y-\xi)}
 {|y-\xi|^{n+sp+1}}\,dy,
\]
then
\begin{equation}\label{eq:new-localized-source-bound}
 \|f_h\|_\infty\le[g]_{L^\infty_tC_x^{0,1}}
 +C_b\{H^{p-1}R^{-\sigma}
       +HR^{-\sigma/(p-1)}D_R^{p-2}+D_R^{p-1}\}.
\end{equation}
The bound is uniform in $h$ and involves no exterior derivative.
\end{lemma}

\begin{proof}
Write $k_\chi(\zeta)=\chi(\zeta)|\zeta|^{-n-sp}$ and
\begin{align*}
 F_1(x)&=\int\eta(y)k_\chi(x-y)F_a(z(x)-z(y))\,dy,\\
 F_2(x)&=\int(1-\eta(y))k_\chi(x-y)F_a(z(x)-z(y))\,dy.
\end{align*}
In the weak integral $F_1(x+he)$ translate $y$ by $he$.
Subtracting with a common diagonal cutoff gives
\[
 D_h^eF_1=\mathcal L_{\mathbb K_{h,e}^a}V_h-W_hA_h+B_h,
\]
where
\begin{align*}
 A_h(x)&=\int(1-\eta_h(y))\mathbb K_{h,e}^a(x,y)\,dy,\\
 B_h(x)&=\int D_h^e\eta(y)k_\chi(x-y)F_a(z(x)-z(y))\,dy.
\end{align*}
Thus $f_h=D_h^eg+W_hA_h-B_h-D_h^eF_2$. For $|aq|\le b$ we have
$|F_a(q)|\le C_b|q|^{p-1}$ and $F_a'(q)\le C_b|q|^{p-2}$.
H\"older's inequality gives
\begin{equation}\label{eq:new-tail-holder-step}
 \int_{|y-\xi|>R/8}
 \frac{|z(y)-z(\xi)|^{p-2}\Xi_\chi^{(1/4)}(y-\xi)}
 {|y-\xi|^{n+sp}}\,dy
 \le CR^{-\sigma/(p-1)}D_R^{p-2}.
\end{equation}
The remaining weight is $\Xi_\chi^{(1/4)}(y-\xi)|y-\xi|^{-n-\sigma}$.
This controls $W_hA_h$. In $B_h$ the cutoff difference restricts $y$
to the transition annulus, giving $|B_h|\le CH^{p-1}R^{-\sigma}$.

In $D_h^eF_2$ keep $y$ fixed.  The difference falls either on the
local value $z(x)$, giving \eqref{eq:new-tail-holder-step}, or on
$k_\chi(x-y)$, whose difference quotient is bounded by
$C\Xi_\chi^{(1/4)}(x-y)|x-y|^{-n-sp-1}$.  Mixed local increments
contribute at most $CH^{p-1}R^{-\sigma}$.
These terms are separated from the diagonal, so removing the cutoff
proves \eqref{eq:new-localized-source-bound}.
\end{proof}

\subsection{Coercivity at differentiability points}

\begin{lemma}
\label{lem:new-lipschitz-ray}
Let $x\in D\subset B_R(x)$ with $D$ open and convex, and let
$z\in W^{1,\infty}(D)$ with $|\nabla z|\le2$. For a measurable
$S\subset D$ and $e\in\mathbb S^{n-1}$ assume $|\nabla z-e|\le1/15$
almost everywhere in $D\setminus S$ and at the differentiability
point $x$. If $K_s(x,y)\ge\lambda|z(x)-z(y)|^{p-2}|x-y|^{-n-sp}$,
then for $C_e(x)=\{y:|(y-x)\cdot e|>|y-x|/6\}$,
\begin{equation*}
 \int_{S\cap C_e(x)}K_s(x,y)\,dy
 \ge cR^{-n-\sigma}|S\cap C_e(x)|.
\end{equation*}
\end{lemma}

\begin{proof}
For almost every $\nu$ with $|\nu\cdot e|>1/6$, the restriction
of $z$ to the ray $x+r\nu$ in $D$, $0<r<R_\nu\le R$, is absolutely
continuous with derivative $\nabla z\cdot\nu$ almost everywhere
by Rademacher's theorem and polar integration. Set
\[
 S_\nu=\{r\in(0,R_\nu):x+r\nu\in S\},\quad
 h_\nu(r)=|S_\nu\cap(0,r)|,\quad c_0=1/42.
\]
Differentiability at $x$ gives $|z(x+r\nu)-z(x)|\ge r/20$ for small
$r$. If $h_\nu(r_i)\ge c_0r_i$ along $r_i\downarrow0$, the radial
kernel integral over $S_\nu$ is at least
$cr_i^{-1-\sigma}h_\nu(r_i)\ge cc_0 r_i^{-\sigma}$, hence infinite.

Otherwise let $\ell_\nu$ be the first positive radius where
$h_\nu(r)=c_0r$, or $R_\nu$ if none exists. After reversing the sign
when $\nu\cdot e<0$, the derivative is at least $1/10$ off $S_\nu$
and at least $-2$ on $S_\nu$. For $r<\ell_\nu$ this gives
$|z(x+r\nu)-z(x)|\ge\{(1-c_0)/10-2c_0\}r=r/20$. Hence
\[
 \int_{S_\nu} K_s(x,x+r\nu)r^{n-1}\,dr
 \ge c\ell_\nu^{-1-\sigma}h_\nu(\ell_\nu)
 \ge cR^{-1-\sigma}|S_\nu|,
\]
since either $h_\nu(\ell_\nu)=c_0\ell_\nu$ or
$h_\nu(\ell_\nu)=|S_\nu|$. Integrating over these directions and
using $|S\cap C_e(x)|\le R^{n-1}\int_{|\nu\cdot e|>1/6}|S_\nu|\,d\nu$
proves the estimate.
\end{proof}

\subsection{Weak moving truncations and mass transfer}

The truncation and mass-transfer arguments below follow
\cite[Lemmas~4.1, 4.3 and~4.4]{GiovagnoliJesusSilvestreParabolic2026},
with the antisymmetric part controlled by the sector bound.

\begin{lemma}
\label{lem:weak-gradient-truncation}
For $c_t>0$ and $0<|h|<1/16$ put $D_h=B_{1-|h|}$. Suppose $V_h$ solves
\[
 c_t\partial_tV_h+\mathcal L_{K_h}V_h=f_h
 \quad\hbox{in }B_{7/8}\times(-1,0)
\]
in the sense of \eqref{eq:log-difference-weak}, with $|V_h|\le1$ on
$D_h\times(-1,0)$ and $\|f_h\|_\infty\le\epsilon_{\rm src}$.
For each fixed $h$, assume that the interaction terms are locally
integrable and, for every $\xi\in C_c^\infty(B_{7/8})$,
\[
 \xi V_h\in L^2_{\loc}((-1,0);H^{\sigma/2}(\R^n)),\qquad
 \partial_t(\xi V_h)\in
 L^2_{\loc}((-1,0);H^{-\sigma/2}(\R^n)).
\]
Write $K_h=K_{h,s}+K_{h,a}\ge0$.  On $D_h^2$, assume
\begin{gather*}
 0\le K_{h,s}(x,y,t)\le\Lambda|x-y|^{-n-\sigma},
 \qquad |K_{h,a}|\le dK_{h,s},\\
 \sup_{x\in D_h}\int_{D_h}
       \frac{|K_{h,a}(x,y,t)|^2}{K_{h,s}(x,y,t)}\,dy\le A_0,
\end{gather*}
where $d<1$ and the constants are independent of $h$ and $t$.
The quotient is zero when both kernels vanish.

Let $\eta\in C_c^{0,1}(B_{3/4})$, $0\le\eta\le1$, and let
$A\in W^{1,\infty}(-1,0)$ be nonnegative.  For $\epsilon_2>0$, set
\begin{gather*}
 \phi(x,t)=1-A(t)\eta(x)+\epsilon_2(t+1),\\
 v_h=(V_h-\phi)_+\ind_{D_h},\qquad
 \mathcal A_h(t)=\{x\in D_h:V_h(x,t)>\phi(x,t)\}.
\end{gather*}
Suppose that the retained cross interactions satisfy
\begin{equation}\label{eq:moving-finite-cross-budget}
 \int_{D_h}\int_{D_h^c}
 (V_h(x)-V_h(y))v_h(x)K_h(x,y)\,dy\,dx
 \ge-\epsilon_{\rm tail}\int v_h
      -C_T A(t)\int v_h\eta,
\end{equation}
and that $c_t\epsilon_2\ge\epsilon_{\rm src}+\epsilon_{\rm tail}$.
Set $E_h(t)=\int v_h^2$ and
\begin{align*}
 J_h(t)&=\iint_{D_h^2}|v_h(x)-v_h(y)|^2K_{h,s}(x,y)\,dx\,dy,\\
 G_h(t)&=\iint_{D_h^2}
       (\phi(y)-V_h(y))_+v_h(x)K_{h,s}(x,y)\,dx\,dy.
\end{align*}
Then, in $\mathcal D'(-1,0)$,
\begin{equation}\label{eq:finite-difference-moving-energy}
 \frac{c_t}{2}DE_h+\{cJ_h+(1-d)G_h\}\,dt
 \le c_t A'\int v_h\eta\,dt
     +C(1+\|\nabla\eta\|_\infty^2)A^2|\mathcal A_h|\,dt.
\end{equation}
The constants depend only on $n,\sigma,\Lambda,A_0,C_T$.

If $V_h\to w$ strongly in $L^2_{\loc}(B_1\times(-1,0))$ and
$K_{h,s}\to K_s$ almost everywhere on $B_1^2\times(-1,0)$, put
\[
 v=(w-\phi)_+\ind_{B_1},\qquad
 \mathcal A(t)=\{x\in B_1:w(x,t)\ge\phi(x,t)\},
\]
and define $E,J,G$ with $D_h,V_h,K_{h,s}$ replaced by $B_1,w,K_s$.
Then
\begin{equation}\label{eq:new-moving-master-before-ode}
 \frac{c_t}{2}DE+\{cJ+(1-d)G\}\,dt
 \le c_t A'\int v\eta\,dt
     +C(1+\|\nabla\eta\|_\infty^2)A^2|\mathcal A|\,dt.
\end{equation}
\end{lemma}

\begin{proof}
Since $|V_h|\le1$ on $D_h$, we have $0\le v_h\le A\eta$.
Testing with $v_h$ after Steklov regularization gives the time term
\[
 \frac{c_t}{2}DE_h-
 c_tA'\int\eta v_h\,dt+c_t\epsilon_2\int v_h\,dt .
\]
Apply Lemma~\ref{lem:gap-preserving-truncation} on $D_h^2$.
The bound $K_{h,s}\le\Lambda|x-y|^{-n-\sigma}$ gives
$\Gamma_{K_{h,s},D_h^2}\phi\le CA(t)^2\|\nabla\eta\|_\infty^2$
by integration in $y$.
The antisymmetric error and the last term of
\eqref{eq:moving-finite-cross-budget} are bounded by
$C(A_0+C_T)A^2|\mathcal A_h|$. The term $c_t\epsilon_2\int v_h$
absorbs the remaining cross contribution and the source, proving
\eqref{eq:finite-difference-moving-energy}.

Test this inequality with $0\le\psi\in C_c^\infty(-1,0)$ and pass
to a subsequence with $V_h\to w$ almost everywhere. The common
compact spatial support gives $v_h\to v$ in local space--time $L^2$
and $E_h\to E$ in $L^1_{\loc}(-1,0)$, so the terms with $\psi'$ and
$A'\psi$ converge. Extend the nonnegative integrands of $J_h,G_h$
by zero to $B_1^2$ and apply Fatou's lemma. For the cutoff error use
the reverse Fatou inequality with
\[
 \limsup_{h\to0}\ind_{\mathcal A_h(t)}(x)
 \le\ind_{\{w(x,t)\ge\phi(x,t)\}}.
\]
This proves \eqref{eq:new-moving-master-before-ode} without any
assumption on the time trace of $w$.
\end{proof}

\begin{lemma}
\label{lem:cap-mass-transfer}
Let $z$ be spatially Lipschitz with $|\nabla z|\le1$ almost everywhere
on $B_1\times(-1,0)$. Fix $e\in\mathbb S^{n-1}$, set $w=\partial_ez$
and suppose
\[
 c_b\frac{|z(x,t)-z(y,t)|^{p-2}}{|x-y|^{n+sp}}
 \le K_s(x,y,t)\le C_b|x-y|^{-n-\sigma}
 \quad\hbox{on }B_1^2\times(-1,0).
\]
Fix $x_*\in\overline{B_{1/2}}$, $0<r\le1/30$, and
$-1\le t_a<t_b<0$.  Assume that
\eqref{eq:new-moving-master-before-ode} holds with $c_t=p-1$ and
fixed constants for every nonnegative Lipschitz height $A$ and
every cutoff supported in $B_{1/8}(x_*)$. Let $S_*(t)$ be measurable
sets with $\int_{t_a}^{t_b}|S_*(t)|\,dt\ge\mu_0>0$ and
\[
 S_*(t)\subset\{y\in B_1:|\nabla z(y,t)-e|\ge r\},\qquad
 S_*(t)\subset C_e(x)\quad(x\in B_{1/8}(x_*)).
\]
There are constants $d_{\rm cap},\epsilon_{\rm cap}>0$ such that
$0<\epsilon_2\le\epsilon_{\rm cap}$ implies
\[
 \partial_ez\le1-d_{\rm cap}
 \quad\hbox{a.e. on }B_{1/16}(x_*)\times(t_b/2,0].
\]
The constants depend only on $n,p,s$, the kernel and energy
constants, $r$, $\mu_0$, and $|t_b|$.
\end{lemma}

\begin{proof}
Put $g_0(t)=|S_*(t)|$ and $c_t=p-1$. Denote by $v_k,E_k,J_k,G_k,A_k$
the quantities $v,E,J,G,\mathcal A$ of
Lemma~\ref{lem:weak-gradient-truncation} for height $a_k$ and
cutoff $\eta_k$. Write $B=B_{r_1}(x_*)$ with $r_1=5/64$.
For the preliminary levels take a common cutoff $\eta_k=\eta_0$
equal to one on $B$ and supported in $B_{(1+\bar\epsilon)r_1}(x_*)$,
with $0<\bar\epsilon<1/8$ and
$|\nabla\eta_0|\le C/\bar\epsilon$. For $0<\lambda\le1/4$ set
\begin{equation*}
 a_1'=\kappa g_0\ind_{(t_a,t_b)},\quad a_1(-1)=0,
 \qquad a_k=\lambda^{k-1}a_1\quad(k\ge1).
\end{equation*}
Choose $\kappa$ so that
$\bar a:=\kappa|B_1|\le\min\{r^2/8,1/450\}$.
Then $|\nabla z-e|\le\sqrt{2\bar a}\le1/15$ on $A_k$.
On $S=\{|\nabla z-e|\ge r\}\cap B_1$ we have
$w\le1-r^2/2$, hence $\phi-w\ge r^2/4$.
Since $|\nabla z-e|<r\le1/30$ off $S$ and $S_*(t)\subset S\cap C_e(x)$
for each active $x$, Lemma~\ref{lem:new-lipschitz-ray} with $R=2$ gives
$G_k\ge cr^2g_0(t)\int v_k$. Choosing $\kappa$ smaller if necessary,
we absorb the height derivative in \eqref{eq:new-moving-master-before-ode}
and obtain
\begin{equation}\label{eq:new-moving-master}
 DE_k+c(G_k+J_k)\,dt
 \le C(1+\|\nabla\eta_k\|_\infty^2)a_k^2|A_k|\,dt.
\end{equation}

By the geometry of the double cone, we may fix $\mu_1>0$ with
$4\mu_1\le\inf_{x\in\overline B}|B\cap C_e(x)|$.
For $k\ge2$, take $S=B\setminus A_{k-1}$. The gap on $S$ is
at least $(1-\lambda)a_{k-1}$ and $|\nabla z-e|\le\sqrt{2\bar a}$
on $B\setminus S$. If $|S\cap C_e(x)|\ge\mu_1$ for every $x\in B$,
Lemma~\ref{lem:new-lipschitz-ray} gives
\begin{equation}\label{eq:new-second-gap}
 G_k\ge c\mu_1(1-\lambda)a_{k-1}
           \int_B v_k.
\end{equation}

Set $F_k=E_k/a_k^2$ on $\{a_k>0\}$. By
\eqref{eq:new-moving-master} and $a_k'\ge0$,
\begin{equation}\label{eq:new-normalized-bv-energy}
 DF_k+c a_k^{-2}G_k\,dt
 \le C\bar\epsilon^{-2}|A_k|\,dt.
\end{equation}
Indeed, $F_k-C\bar\epsilon^{-2}\int^t|A_k(\tau)|\,d\tau$
has a nonincreasing representative.  Hence $F_k\in BV_{\loc}$ on
$\{a_k>0\}$ and
\begin{equation}\label{eq:new-bv-positive-variation}
 (DF_k)^+\le C\bar\epsilon^{-2}|A_k|\,dt.
\end{equation}
The right limit of $F_k$ at the first positive-height time is zero since
\[
 E_k(t)\le C\bar\epsilon^{-2}a_k(t)^2
 \int_{\{a_1>0\}\cap(-1,t)}|A_k(\tau)|\,d\tau.
\]
Extend $F_k$ by zero where $a_k=0$ and write
$\omega_k=\int_{-1}^0|A_k(t)|\,dt$.
Since $\eta_k=1$ on $B$,
$v_k\ge(1-\lambda)a_k$ on $A_{k+1}\cap B$, so
$F_k\ge(1-\lambda)^2|A_{k+1}\cap B|$.

Fix $0<\omega_*\le\mu_1/2$ below the threshold of the final
iteration, depending only on the structural constants and $|t_b|$.
Take $\bar\epsilon=c_*\omega_*$ so that
$|\operatorname{supp}\eta_0\setminus B|<\omega_*/32$.
If $\int_{t_b}^0|A_{k+1}|>\omega_*$, then $|t_b|\le1$ gives a
Lebesgue time $t_0\in(t_b,0)$ with $|A_{k+1}(t_0)|>\omega_*$. Hence
\[
 F_k(t_0)\ge(1-\lambda)^2
       (|A_{k+1}(t_0)|-\omega_*/32)>\omega_*/4.
\]
Before $t_0$ consider the band
$\mathcal B_k=\{t\in(-1,t_0):\omega_*/16<F_k(t)<\omega_*/8\}$.
The truncation of $F_k$ to $[\omega_*/16,\omega_*/8]$ has positive
variation at least $\omega_*/16$. Since the singular part of $DF_k$
is nonpositive, the BV chain rule and \eqref{eq:new-bv-positive-variation}
give
\[
 \omega_*/16\le C\bar\epsilon^{-2}|B_1|\,|\mathcal B_k|,
 \qquad |\mathcal B_k|\ge c\omega_*^3.
\]
For almost every $t\in\mathcal B_k$, the bounds on the cutoff ring
and $0\le v_k/a_k\le1$ yield
\begin{align*}
 |A_{k+1}(t)|&\le(1-\lambda)^{-2}F_k(t)+\omega_*/32<\omega_*,\\
 a_k^{-1}\int_B v_k&\ge a_k^{-2}\int_B v_k^2
               \ge F_k-\omega_*/32>\omega_*/32.
\end{align*}
If $|A_{k-1}\cap B|\le\mu_1$, then each cone contains at least
$\mu_1$ of $B\setminus A_{k-1}$, so \eqref{eq:new-second-gap}
gives $a_k^{-2}G_k\ge c\mu_1\omega_*/\lambda$.
By \eqref{eq:new-normalized-bv-energy}, the time integral of
$a_k^{-2}G_k$ is at most $C\bar\epsilon^{-2}$. For
$\lambda\le c\omega_*^6$, we thus have
$|A_{k-1}|\ge\mu_1$ and $|A_{k+1}|\le\omega_*\le\mu_1/2$ on at least
half the band. By nesting, for every $k\ge2$,
\begin{equation*}
 \int_{t_b}^0|A_{k+1}|\le\omega_*
 \quad\hbox{or}\quad
 \omega_{k-1}-\omega_{k+1}\ge\gamma_*>0.
\end{equation*}
Here $\gamma_*$ is independent of the heights and $\epsilon_2$.
Choose an odd $N_*\ge3$ with $(N_*-1)\gamma_*/2>|B_1|$. Then
\[
 \int_{t_b}^0|A_{N_*}(t)|\,dt\le\omega_*.
\]
Otherwise nesting would force the second alternative for
$k=2,4,\ldots,N_*-1$, giving
$|B_1|\ge\omega_1-\omega_{N_*}\ge(N_*-1)\gamma_*/2>|B_1|$.

For the final iteration set $\delta_0=\lambda^{N_*-1}\kappa\mu_0/2$.
Take cutoffs equal to one on $B_{1/16+4^{-j-3}}(x_*)$ and supported
in $B_{1/16+4^{-j-2}}(x_*)$, for $j\ge1$.  Then
$\eta_{N_*+j}=1$ on $\operatorname{supp}\eta_{N_*+j+1}$ and
$\|\nabla\eta_{N_*+j}\|_\infty\le C2^{2j}$.
Put $t_j=(t_b/2)(1+2^{-j+1})$. The height $a_{N_*+j}$ vanishes
before $t_j$, rises linearly to $(1+2^{-j})\delta_0$ at $t_{j+1}$,
and stays constant thereafter. Since $t_1=t_b$, $A_{N_*+1}$ is
empty for $t\le t_b$. For $t>t_b$,
$a_{N_*+1}\le3\delta_0/2<2\delta_0\le a_{N_*}$ and
$\eta_{N_*}=1$ on the new support. Thus
$A_{N_*+1}\subset A_{N_*}$ and $\omega_{N_*+1}\le\omega_*$.

The new levels are nested and
$a_{N_*+j}'a_{N_*+j}\le C2^j\delta_0^2/|t_b|$.
On $A_{N_*+j+1}$ the preceding height has reached its plateau,
so $v_{N_*+j}\ge c2^{-j}\delta_0$. The ray lemma gives
\begin{equation*}
 J_{N_*+j}\ge c\delta_0^2 2^{-2j}
 |A_{N_*+j+1}|\,|A_{N_*+j}|^{-\sigma/n}.
\end{equation*}
For $x\in A_{N_*+j+1}$, choose
$R=(2|A_{N_*+j}|/|B_1\cap C_e(0)|)^{1/n}$ and apply the ray lemma
to $B_R(x)\setminus A_{N_*+j}$ when $R\le1/4$.
If $R>1/4$, use $D=B_{1/4}(x)$ and $S=D\setminus A_{N_*+j}$.
Since $x$ and $\operatorname{supp}\eta_{N_*+j}$ lie in $B_{5/64}(x_*)$,
$S$ contains the annulus $3/16<|x-y|<1/4$, whose intersection with
the cone has fixed positive measure. Also $|A_{N_*+j}|^{-\sigma/n}$
is bounded in this case.

In \eqref{eq:new-moving-master-before-ode}, the height derivative
contributes at most $C2^j\delta_0^2|A_{N_*+j}|/|t_b|$ since
$v_{N_*+j}\le a_{N_*+j}$.
Write $m_j(t)=|A_{N_*+j}(t)|$, with
$m_{j+1}m_j^{-\sigma/n}=0$ when $m_j=0$. We obtain
\begin{equation*}
 DE_{N_*+j}
 +c\delta_0^2 2^{-2j}m_{j+1}m_j^{-\sigma/n}\,dt
 \le C_{|t_b|}2^{4j}\delta_0^2m_j\,dt .
\end{equation*}
The energy vanishes before $t_j$.  Integrating this inequality,
and using $v_{N_*+j}\ge c2^{-j}\delta_0$ on $A_{N_*+j+1}$, gives
\[
 \esssup_{t} m_{j+1}(t)\le C2^{6j}\omega_{N_*+j},\qquad
 \int m_{j+1}m_j^{-\sigma/n}\le C2^{6j}\omega_{N_*+j}.
\]
H\"older's inequality therefore gives
\begin{equation*}
 \omega_{N_*+j+1}\le C2^{6j}
 \omega_{N_*+j}^{\,1+\sigma/(n+\sigma)}.
\end{equation*}
The constants depend only on the structural data and $|t_b|$,
so $\omega_{N_*+j}\to0$ by the choice of $\omega_*$.
On $B_{1/16}(x_*)\times(t_b/2,0]$ the levels converge to
$1-\delta_0+\epsilon_2(t+1)$, giving the assertion with
$d_{\rm cap}=\epsilon_{\rm cap}=\delta_0/2$.
\end{proof}

\begin{lemma}
\label{lem:new-directional-reduction}
Fix $r,\mu,\tau\in(0,1/2)$ and $b>0$.  There are
$\delta_1,d_1,\varepsilon_1\in(0,1/2)$ and $K_0\in\mathbb N$
such that the following holds for every $K\ge K_0$.
Let $0\le a\le1$, let $\chi=\chi_0(\cdot/L)$, where
$L\ge2^{K+2}$ and $\chi_0$ is a fixed even cutoff, equal to one on
$B_1$ and supported in $B_2$. Let $z\in C(B_{8L}\times(-1,0])$
be a weak solution of \eqref{eq:normalized-oriented-equation} in
$Q_{2^{K+1},1}$, locally Lipschitz in space, with
\begin{align}
 \|\nabla z\|_{L^\infty(Q_{2^j,1})}
 &\le(1-\delta_1)^{-j},\qquad 0\le j\le K,
 \notag\\
 \max\{[g]_{L^\infty_tC_x^{0,1}},
 \mathcal S_\chi(z;2^{K-4},(-1,0])^{1/(p-1)}\}
 &\le\varepsilon_1,
 \qquad a\,\osc_{B_{8L}}z(\cdot,t)\le b.
 \label{eq:new-reduction-smallness}
\end{align}
If, for some $e\in\mathbb S^{n-1}$,
\begin{equation}\label{eq:new-past-bad-mass}
 \int_{-1}^{-2\tau}
 |\{x\in B_1:|\nabla z(x,t)-e|\ge r\}|\,dt\ge\mu,
\end{equation}
then
\begin{equation}\label{eq:new-directional-drop}
 e\cdot\nabla z\le1-d_1
 \quad\hbox{a.e. in }Q_{1/2,\tau/16}.
\end{equation}
The constants are uniform in $a$, $L$, and the solution.  In
\eqref{eq:new-reduction-smallness}, the oscillation bound is imposed
for almost every time.
\end{lemma}

\begin{proof}
By decreasing $r$ we may assume $r\le1/30$ in
\eqref{eq:new-past-bad-mass}. Put $c_t=p-1$ and take $\delta_1$
so small that $\alpha_0=-\log_2(1-\delta_1)$ satisfies
$\alpha_0(p-1)<\sigma/2$. In Lemma~\ref{lem:new-full-pair-localization}
take $R=2^{K-1}$, $I=(-1,0]$ and
$H_K=\|\nabla z\|_{L^\infty(B_{2R}\times I)}\le2^{K\alpha_0}$.
We claim
\[
 D_R^{p-1}\le C H_K^{p-1}R^{-\sigma}
              +C\mathcal S_\chi(z;2^{K-4},I).
\]
For $\xi\in B_{R/3}$ the Lipschitz bound on $B_{2R}$ controls
the part inside this ball by
$CH_K^{p-1}\int_{R/8}^\infty r^{-1-\sigma}\,dr$.
For $|y|>2R$, $|\xi|\le|y|/6$ and $|y-\xi|\asymp|y|$.
If $|\zeta-(y-\xi)|\le|y-\xi|/4$, then
$|\zeta-y|\le |y-\xi|/4+|\xi|\le 11|y|/24$.
Thus $\Xi_\chi^{(1/4)}(y-\xi)\le\Xi_\chi^{(1/2)}(y)$.
Splitting the increment at $z(0,t)$ bounds the exterior part by
\[
 C\mathcal S_\chi(z;2^{K-4},I)+
 C(H_KR)^{p-1}\int_{2R}^{\infty}r^{-sp-2}\,dr.
\]
The last term is $O(H_K^{p-1}R^{-\sigma})$, as claimed.
Young's inequality bounds the mixed term in
\eqref{eq:new-localized-source-bound} by
$H_K^{p-1}R^{-\sigma}+D_R^{p-1}$. Thus
\eqref{eq:new-reduction-smallness} gives, uniformly in $h,L$,
\[
 \|f_h\|_{L^\infty(B_1\times I)}
 \le \varepsilon_1+
 C_b\bigl(2^{-K(\sigma-\alpha_0(p-1))}
             +\varepsilon_1^{p-1}\bigr).
\]
On $B_1^2$ the kernel $K_\infty=F_a'(z(x)-z(y))|x-y|^{-n-sp}$
has symmetric and antisymmetric parts satisfying
\begin{equation}\label{eq:new-reduction-kernel-package}
\begin{gathered}
 c_b\frac{|z(x)-z(y)|^{p-2}}{|x-y|^{n+sp}}
 \le K_s\le C_b|x-y|^{-n-\sigma},\\
 |K_a|\le d_bK_s,\quad
 \sup_x\int_{B_1}\frac{K_a^2}{K_s}\le C_b,
\end{gathered}
\end{equation}
where $d_b=\tanh(pb/2)<1$.  The last estimate uses
$|K_a|\le C_ba|x-y|K_s$ locally and $\sigma<2$.
The same upper and sector bounds hold for $K_h=\mathbb K_{h,e}^a$
on $D_h^2$, where $D_h=B_{1-|h|}$ and $0<|h|<1/16$.
On $D_h$ the localized difference $V_h$ equals $D_h^ez$ and
$|V_h|\le1$. For fixed $h$, the spatial Lipschitz bound gives
local $L^2_tH^{\sigma/2}_x$ regularity. The equation, the sector
bound and the separated interactions then give the local
$L^2_tH^{-\sigma/2}_x$ bound for the time derivative required in
Lemma~\ref{lem:weak-gradient-truncation}.

To check \eqref{eq:moving-finite-cross-budget}, take $x$ in the
support of a cap cutoff, so $|x|<5/8$. For $y\in B_R\setminus D_h$,
the dyadic gradient bounds, also on the translated segments, give
\[
 |V_h(y)|\le(4|y|)^{\alpha_0},\qquad
 K_h(x,y)\le C_b|y|^{-n-\sigma+\alpha_0(p-2)} .
\]
For $|y|\ge R$, $V_h(y)=0$. Applying
\eqref{eq:new-tail-holder-step} to both increments in
\eqref{eq:log-difference-kernel}, with the change of variables
$y\mapsto y+he$ in the translated term, gives
\[
 \int_{|y|\ge R}K_h(x,y)\,dy
 \le C_b R^{-\sigma/(p-1)}D_R^{p-2}\le C_b .
\]
On the active set $V_h(x)\ge1-A(t)\eta(x)$. Hence
\eqref{eq:moving-finite-cross-budget} holds with $C_T$ uniform and
\begin{equation*}
 \epsilon_{\rm tail}=
 C_b\int_{|y|>15/16}
 \frac{(4|y|)^{\alpha_0}-1}{|y|^{n+\sigma-\alpha_0(p-2)}}\,dy
 \longrightarrow0\quad\hbox{as }\delta_1\downarrow0 .
\end{equation*}
Dominated convergence applies because $\alpha_0(p-1)<\sigma/2$.
Take $c_t\epsilon_2\ge\epsilon_{\rm src}+\epsilon_{\rm tail}$.
Since $D_h^ez\to\partial_ez$ strongly in local space--time $L^2$
and $K_h\to K_\infty$ almost everywhere on $B_1^2\times I$,
Lemma~\ref{lem:weak-gradient-truncation} gives
\eqref{eq:new-moving-master-before-ode} uniformly for all centres
in $\overline B_{1/2}$.

We apply Lemma~\ref{lem:cap-mass-transfer} three times.
Partition the set in \eqref{eq:new-past-bad-mass} according to
$y\cdot e\le0$ and $y\cdot e>0$. The first part belongs to $C_e(x)$
for every $x\in B_{1/8}(e/2)$ and the second for every
$x\in B_{1/8}(-e/2)$, since $|(y-x)\cdot e|\ge3/8$ and
$|y-x|\le13/8$. One part has mass at least $\mu/2$ on $(-1,-2\tau)$.
This gives a drop $d^{(1)}>0$ on the corresponding $B_{1/16}$
for $t\in(-\tau,0]$.
Since a directional drop of size $d$ implies
$|\nabla z-e|\ge d$, this core supplies bad mass
$(\tau/2)|B_{1/16}|$ on $(-\tau,-\tau/2)$, with threshold
$\min\{d^{(1)}/2,1/30\}$.  It is visible from the opposite cap,
where the second application gives a drop $d^{(2)}>0$ for
$t\in(-\tau/4,0]$.

For $x\in B_{1/2}$ choose $x_1\in\{e/2,-e/2\}$ with
$|(x_1-x)\cdot e|\ge1/2$. If $y\in B_{1/16}(x_1)$ and
$\xi\in B_{1/8}(x)$, then $|(y-\xi)\cdot e|\ge5/16$ and
$|y-\xi|\le19/16$, so $y\in C_e(\xi)$.
On $(-\tau/4,-\tau/8)$ this ball supplies mass
$(\tau/8)|B_{1/16}|$ with threshold
$\min\{d^{(1)},d^{(2)},1/30\}/2$.
The third application gives a uniform drop on
$B_{1/16}(x)\times(-\tau/16,0]$.
A finite covering of $B_{1/2}$ proves
\eqref{eq:new-directional-drop}.

The three drops and the corresponding bounds $\epsilon_{\rm cap}$
are fixed in this order using \eqref{eq:new-reduction-kernel-package}.
We choose a positive $\epsilon_2$ below all three
upper bounds. We then decrease $\delta_1$ and $\varepsilon_1$ and
increase $K_0$ until
$\epsilon_{\rm src}+\epsilon_{\rm tail}\le c_t\epsilon_2$.
All choices are uniform in $x$.
\end{proof}

\subsection{The near-affine alternative}

\begin{lemma}
\label{lem:new-near-affine}
Fix $T_0,b<\infty$.  There are $r_0,\mu_0>0$, depending only on
$n,p,s,T_0,b$ and the fixed cutoff, with the following property.
Let $z$ solve the normalized logarithmic equation on $Q_{4,1}$,
with $0\le a\le1$, and suppose that
\begin{gather*}
 |\nabla z|\le1\ \hbox{in }Q_{1,1},\quad
 |\nabla z|\le4\ \hbox{in }Q_{4,1},\\
 \|g\|_\infty+[g]_{L^\infty_tC_x^{0,1}}\le2,
 \quad\mathcal S_\chi(z;1,(-1,0])\le T_0.
\end{gather*}
Write $\chi=\chi_0(\cdot/L)$ as in
Lemma~\ref{lem:new-directional-reduction}. Assume $\chi=1$ on $B_8$,
$z\in C(B_{8L}\times(-1,0])$, and
$a\,\osc_{B_{8L}}z(\cdot,t)\le b$ for almost every $t$.
If $|\{(x,t)\in Q_{1,1}:|\nabla z-e|\ge r_0\}|\le2\mu_0$
for some unit vector $e$, then
\begin{equation}\label{eq:new-near-affine-conclusion}
 |\nabla z-e|\le\frac18
 \quad\hbox{a.e. in }Q_{1/2,1/2}.
\end{equation}
\end{lemma}

\begin{proof}
For $x,y\in B_{3/4}$, test with the difference $\psi_r$ of two
mollifiers centred at $x,y$ of radius $r<1/32$. Then $\int\psi_r=0$
and $\|\psi_r(\cdot+\zeta)-\psi_r\|_1\le C\min\{|\zeta|/r,1\}$.
The odd part of the local flux contributes at most
$C\int_0^{1/8}\rho^{-\sigma}\min\{\rho/r,1\}\,d\rho
\le Cr^{1-\sigma}$.
The even part is absolutely integrable, with bound
$Ca\int_0^{1/8}\rho^{1-\sigma}\,d\rho\le C$.
The source and the separated operator contribute at most $C(1+T_0)$
by cancellation of spatial constants. For the latter use the Lipschitz
estimate in the proof of Lemma~\ref{lem:new-full-pair-localization},
with the local bound on $B_4$ and the envelope in
\eqref{eq:new-centered-derivative-tail} outside $B_4$.
Integrating in time gives an error $C|t-\tau|r^{1-\sigma}$ in
addition to the mollification error $Cr$. Taking
$r\asymp|t-\tau|^{1/\sigma}$ for small increments gives
\begin{equation}\label{eq:new-increment-time-modulus}
 |[z(x,t)-z(y,t)]-[z(x,\tau)-z(y,\tau)]|
 \le C|t-\tau|^{1/\sigma}.
\end{equation}
Larger time separations follow from the local spatial bound.

Except on a set of times of measure at most $2\sqrt{\mu_0}$,
$|\{x\in B_1:|\nabla z-e|\ge r_0\}|\le\sqrt{\mu_0}$.
At these good times Morrey's inequality with exponent $2n$ gives
$\osc_{B_{3/4}}(z(\cdot,t)-e\cdot x)\le C(r_0+\mu_0^{1/(4n)})$.
Since every $t\in[-3/4,0]$ is within $C\sqrt{\mu_0}$ of a good time,
\eqref{eq:new-increment-time-modulus} makes this oscillation at most
$\epsilon$ throughout $[-3/4,0]$ for $r_0,\mu_0$ sufficiently small.

Put $G=\|g\|_\infty$ and $k_\chi(\zeta)=\chi(\zeta)|\zeta|^{-n-sp}$.
At an upper contact with a noncritical smooth test $\phi$ patched
by $z$ outside a ball about $x$, we claim
\[
 (p-1)\phi_t(x,t)+\pv\int
 F_a(\phi(x,t)-\phi(x+\zeta,t))k_\chi(\zeta)\,d\zeta\le G .
\]
At a contact from below the left-hand side is at least $-G$.
For $a>0$, set $Z=e^{az}$. With $\mathcal L_\chi$ denoting the
operator with flux $J_p$ and kernel $k_\chi$, we have weakly
\[
 a^{p-2}\partial_t Z^{p-1}+\mathcal L_\chi Z
       =a^{p-1}g Z^{p-1}.
\]
Indeed, on compact subcylinders the odd part of the spatial form
is bounded on $H^{\sigma/2}$ by Cauchy--Schwarz, since the local
increments of its flux are $O(|\zeta|^{p-1})$ and
$\int_0^1 r^{1-\sigma}\,dr<\infty$. The even part and the separated
term are locally bounded. Thus for each interior spatial cutoff $\xi$,
$\xi z\in L^2_{\loc,t}H^{\sigma/2}_x$ and
$\partial_t(\xi z)\in L^2_{\loc,t}H^{-\sigma/2}_x$.
In the time-averaged equation use the test
$a^{p-1}e^{a(p-1)z_h}\varphi$, where $z_h$ is the time average
and $\varphi$ is smooth and compactly supported.
The tests converge strongly in $L^2_tH^{\sigma/2}_x$ by the local
uniform spatial Lipschitz bound and continuity. Integration by parts
in time and the identity
$a^{p-1}Z(x)^{p-1}F_a(z(x)-z(y))=J_p(Z(x)-Z(y))$
give the equation for $Z$.

If the upper touching inequality failed, the construction in
Proposition~\ref{prop:touching} applied to $e^{a\phi}$ would give a
strict supersolution $W$ on a smaller backward cylinder with
\[
 a^{p-2}\partial_t W^{p-1}+\mathcal L_\chi W
 \ge a^{p-1}G W^{p-1}+\delta,\qquad \delta>0.
\]
Here $\delta$ can be fixed before the small downward perturbation,
and $v=(Z-W)_+$ has compact spatial support in the cylinder.
The values of $Z,W$ lie in a compact subinterval of $(0,\infty)$
on the retained region. In the proof of
Lemma~\ref{lem:perturbative-comparison} the additional term satisfies
\[
 a^{p-1}\iint (gZ^{p-1}-GW^{p-1})v
 \le C a^{p-1}G\iint v^2 .
\]
Together with the relative energy estimate this gives
\[
 \delta\iint v
 \le C\bigl(a^{p-2}\|W_t\|_\infty+a^{p-1}G\bigr)
       \|v\|_\infty\iint v .
\]
For each fixed $a>0$ the perturbation makes $\|v\|_\infty$
arbitrarily small with $\|W_t\|_\infty$ bounded, a contradiction.
For a lower contact use $-G$ and $(W-Z)_+$.
When $a=0$ the time term is linear and testing the difference with
the positive part gives the comparison directly.

We now use the doubled-variable argument of
\cite[Lemma~7.3]{GiovagnoliJesusSilvestreParabolic2026}.
Fix $-1/2<t_0<0$, $L_*=1/8$, $\gamma>1$ and
$\kappa>4^{1+\gamma}$. Set
\[
 \omega(d)=d+\frac{d}{20\log(d/4)}\quad(0<d\le3/2),\qquad \omega(0)=0.
\]
Take $\psi=\psi_0^m$ with $\psi_0$ smooth, $0\le\psi_0\le1$,
zero on $B_{1/2}$ and one outside $B_{9/16}$, and an integer
$m>\max\{4,2/(2-\sigma)\}$. Maximize
\[
 z(x,t)-z(y,t)-e\cdot(x-y)-L_*\omega(|x-y|)
 -\kappa\epsilon\bigl(\psi(x)+(t_0-t)^{1+\gamma}\bigr)
\]
on $(\overline B_{3/4})^2\times[-3/4,t_0]$. At a positive maximum,
the oscillation bound $\epsilon$ excludes $t=-3/4$ and forces
$x\in B_{9/16}$ and $0<d=|x-y|\le C\epsilon$. Thus
$y\in B_{5/8}$ for $\epsilon$ small. The spatial Lipschitz bound
also gives
\[
 \kappa\epsilon\bigl(\psi(x)+(t_0-t)^{1+\gamma}\bigr)
 \le 2d .
\]

Replace $z(y,t)$ by $z(y,s)$, $s\in[-3/4,t_0]$, and subtract
$|t-s|^2/(2\nu)$. As $\nu\downarrow0$, $|t-s|\to0$, so a subsequence
of maximizers converges to a positive common-time maximum.
At the approximating maxima use one-variable tests patched with $z$
outside balls of fixed radius
\[
 r_d=c d|\log d|^{-q}<d/4,\qquad q>(n+p-1)/(2-\sigma),
\]
where $d$ is the limiting separation. Both spatial test gradients
have modulus between $1/2$ and $2$. The time penalty cancels on
subtraction. Off the patches we may pass to the limit by continuity
on $B_{8L}\times(-1,0]$. Within them the Hessians are bounded by
$C/d$ and the odd affine terms integrate to zero, leaving an
integrable majorant $C_d|\zeta|^p k_\chi(\zeta)$.
Writing $A_x,B_y$ for the increments of the limiting patched tests
(value at the center minus value at the translate by $\zeta$), we get
\[
 \pv\int\bigl(F_a(A_x)-F_a(B_y)\bigr)k_\chi(\zeta)\,d\zeta
 \le 2G+C d^{\gamma/(1+\gamma)} .
\]
Here the time cutoff contributes at most
$C\kappa\epsilon(t_0-t)^\gamma\le C d^{\gamma/(1+\gamma)}$.

For $E_a=F_a-J_p$, \eqref{eq:E-prime} gives
$|E_a'(q)|\le C_ba|q|^{p-1}$ on the relevant range. When $|\zeta|<1/16$,
\begin{equation*}
 |A_x|+|B_y|\le C|\zeta|,\qquad
 |A_x-B_y|\le C\min\{d,|\zeta|\}.
\end{equation*}
Here we use the Hessian bound and $r_d<d/4$ inside the patches
and the Lipschitz bound on $z$ outside. Hence
\begin{align*}
 \int_{|\zeta|<1/16}
 \frac{|E_a(A_x)-E_a(B_y)|}{|\zeta|^{n+sp}}\,d\zeta
 &\le Ca\left\{\int_0^d r^{1-\sigma}\,dr
             +d\int_d^{1/16}r^{-\sigma}\,dr\right\}
 \\
 &\le Ca d^{2-\sigma}.
\end{align*}
For the $J_p$ part, put $\eta=c/|\log d|$ and
\[
 \begin{gathered}
 \mathcal K_d=\{\zeta:|\zeta|<d/2,\
 |\zeta\cdot(x-y)|\ge\sqrt{1-\eta^2}\,d|\zeta|\},\\
 D_1=B_{r_d}\setminus\mathcal K_d,\quad
 D_2=B_{1/16}\setminus(\mathcal K_d\cup D_1).
 \end{gathered}
\]
Denote the integrals of $(J_p(A_x)-J_p(B_y))|\zeta|^{-n-sp}$
on $\mathcal K_d,D_1,D_2$ by $I_1,I_2,I_3$, respectively, taking
principal values at the origin. We give the estimates of
\cite[Lemma~7.5]{GiovagnoliJesusSilvestreParabolic2026} in this notation.
Put $\nu_0=(x-y)/d$,
$P=e+L_*\omega'(d)\nu_0$ and $Q=P+\kappa\epsilon\nabla\psi(x)$.
On $\mathcal K_d$,
\[
 A_x\ge-Q\cdot\zeta+cL_*\eta^2|\zeta|^2/d,\qquad
 B_y\le-P\cdot\zeta-cL_*\eta^2|\zeta|^2/d .
\]
Indeed, in \eqref{eq:radial-hessian} the negative radial curvature
is comparable to $1/(d|\log d|^2)$ along the segments
$d\nu_0\pm t\zeta$, $0\le t\le1$. The tangential contribution is at
most $C\eta^2|\zeta|^2/d$. Take $c$ in $\eta$ small, then $d$ small
to absorb the bounded Hessian of the cutoff. Outside the patches
the same inequalities follow by varying one point at a time.
The affine fluxes integrate to zero by symmetry. Since
$J_p(b)-J_p(b-h)\ge c_p h|b|^{p-2}$ for $h\ge0$, the second
inequality gives
\begin{align*}
 I_1&\ge \frac{cL_*\eta^2}{d}\int_0^{d/2}r^{1-\sigma}\,dr
   \int_{\{|\theta\cdot\nu_0|\ge\sqrt{1-\eta^2}\}}
      |P\cdot\theta|^{p-2}\,d\theta\\
 &\ge cL_*\eta^{n+p-1}d^{1-\sigma}.
\end{align*}
For the last bound, $|P|\ge1/2$ and a fixed fraction of the
spherical cap satisfies $|P\cdot\theta|\ge c\eta$. This follows
by parametrizing the cap over the tangent disk and excluding a strip
of width $c\eta$ when the tangential component of $P$ is large.
On $D_1$ the absolute remainders after subtracting the affine
increments are at most $CL_*|\zeta|^2/d$. Thus
\[
 I_2\ge -\frac{CL_*}{d}\int_0^{r_d}r^{1-\sigma}\,dr
       \ge -CL_*(r_d/d)^{2-\sigma}d^{1-\sigma}.
\]
On $D_2$ both increments are those of $z$. Translating the two points
together yields
\[
 A_x-B_y\ge\kappa\epsilon(\psi(x)-\psi(x+\zeta))
 \ge-C\bigl(d^{1-1/m}|\zeta|+|\zeta|^2\bigr)
\]
because $\kappa\epsilon\psi(x)\le2d$. For $|\zeta|\ge\sqrt d$
use $|A_x-B_y|\le2d$ instead. Since $m>2/(2-\sigma)$, we obtain
\[
 I_3\ge-C\left(d^{1-1/m}r_d^{1-\sigma}
             +d^{1-\sigma/2}\right)\ge-Cd^{1-\sigma/2}.
\]
Since $q(2-\sigma)>n+p-1$, $I_1$ absorbs the error in $I_2$.
The separated $F_a$ term is $O(d)$ by the Lipschitz tail bound.
For a sharp cutoff at $1/16$ the additional boundary annulus has
measure $O(d)$ and bounded integrand. The touching inequalities yield
\begin{equation}\label{eq:new-IL-contradiction}
 \frac{cL_*d^{1-\sigma}}{|\log d|^{n+p-1}}
 \le C\{1+d^{\gamma/(1+\gamma)}
            +d^{1-\sigma/2}+a d^{2-\sigma}+d\}.
\end{equation}
As $\sigma>1$ and $0<d\le C\epsilon$, this is impossible for
small $\epsilon$. Interchanging $x,y$ at $t=t_0$ and using continuity
up to $t=0$ yields
$\operatorname{Lip}(z(\cdot,t)-e\cdot x;B_{1/2})\le1/8$ for
$-1/2<t\le0$, proving \eqref{eq:new-near-affine-conclusion}.
\end{proof}

In the next lemma and proposition $n\ge2$, so $n>\sigma$ as required
in Proposition~\ref{prop:sector-conical-holder}.

\begin{lemma}
\label{lem:new-uniform-stopping}
Under the bounds of Lemma~\ref{lem:new-near-affine}, suppose
$|\nabla z-e|\le1/4$ on $Q_{1/2,1/2}$.
There are $\beta>0$, $c_*>0$, and $C$, independent of $a$ and $L$,
such that
\begin{equation}\label{eq:new-uniform-stopping}
 [\nabla z]_{C_x^\beta C_t^{\beta/\sigma}(Q_{c_*,c_*^\sigma})}
 \le C.
\end{equation}
Only $C$ may depend on $b,T_0$.  The product notation denotes the sum of the spatial and
temporal H\"older seminorms.
\end{lemma}

\begin{proof}
Apply Lemma~\ref{lem:new-full-pair-localization} in direction $e_i$
with $R=1/2$ and $0<|h|<1/256$. The cutoff equals one on $B_{1/4}$
and vanishes off $B_{3/8}$, so $V_h=D_h^{e_i}z$ on $B_{1/8}$.
The gradient bound on $B_4$ and \eqref{eq:new-centered-derivative-tail}
outside give $\|f_h\|_\infty\le C(1+T_0)$. Retain the pairs
\[
 \mathcal P=\{(x,y):0<|x-y|<1/4,\quad
                   x\in B_{1/8}\ \hbox{or}\ y\in B_{1/8}\}.
\]
Both segments lie in $B_{1/2}$, where $z-e\cdot x$ is
$1/4$-Lipschitz. On the cone $|(y-x)\cdot e|\ge |x-y|/2$, the
two increments have the same sign and modulus at least $|x-y|/4$.
Thus \eqref{eq:Fa-prime} gives a lower bound for the symmetric part
of $K_h=\mathbb K_{h,e_i}^a$ on this cone and an upper bound on
all of $\mathcal P$, both of order $|x-y|^{-n-\sigma}$.
Since $a|Q_0|,a|Q_h|\le5/16$ in \eqref{eq:Q0-Qh},
\[
 |K_{h,a}|\le C_pa|x-y|K_{h,s},\qquad
 |K_{h,a}|\le\tanh(5p/32)K_{h,s}.
\]
For $\lambda_*>0$ no larger than the conical lower constant, set
\[
 \widehat K_s=K_{h,s}\ind_{\mathcal P}
 +\lambda_*|x-y|^{-n-\sigma}
 \ind_{\mathcal P^c\cap\{0<|x-y|<1/4\}},
 \qquad \widehat K_a=K_{h,a}\ind_{\mathcal P}.
\]
By symmetry of $\mathcal P$ these are the symmetric and antisymmetric
parts of a kernel satisfying the same bounds throughout its range.
All near pairs meeting $B_{1/8}$ belong to $\mathcal P$, so the
modified equation there has source
\begin{equation*}
 q_h(x,t)=f_h(x,t)-
 \int_{|x-y|\ge1/4}(V_h(x,t)-V_h(y,t))K_h(x,y,t)\,dy.
\end{equation*}
Since $V_h$ is bounded uniformly and compactly supported,
\eqref{eq:new-tail-holder-step} at fixed radius gives
$\|q_h\|_\infty\le C(1+T_0)$ uniformly in $h,a,L$.

Set $r_*=1/16$ and divide the equation by $p-1$.  Under
$x=r_*X$, $t=r_*^\sigma T$, the kernels and source become
\begin{align*}
 \widetilde K_{s,a}(X,Y,T)
 &=\frac{r_*^{n+\sigma}}{p-1}
   \widehat K_{s,a}(r_*X,r_*Y,r_*^\sigma T),\\
 \widetilde q_h(X,T)
 &=\frac{r_*^\sigma}{p-1}q_h(r_*X,r_*^\sigma T).
\end{align*}
The rescaled kernel has range $4$ and satisfies
\eqref{eq:sector-cone-ellipticity}--\eqref{eq:sector-strict-skew}
with structural constants. Its source is uniformly bounded on
$B_2\times(-2^\sigma,0]$. In particular, the two sector constants are
uniform: the first skew estimate gains a factor $ar_*|X-Y|$, with
$a\le1$ and $r_*=1/16$, and the strict skew ratio remains bounded by
$\tanh(5p/32)<1$. On the retained pairs the conical lower bound comes from the two
local increments, so it involves neither the cutoff scale $L$ nor a
derivative of the exterior values.

For each fixed $h$, $V_h$ is spatially Lipschitz with constant
at most $C/|h|$ on the cutoff region. Its quadratic energy is finite
since $\sigma<2$, and continuity of $z$ gives a strong local $L^2$
trace at the terminal time. The upper kernel bound and
Lemma~\ref{lem:sector-kato} make the spatial form continuous on
$L^2_tH^{\sigma/2}_x$ for tests compactly supported in the cylinder.
By Lemma~\ref{lem:cone-coercivity}, every compactly supported test
of finite energy belongs to this space. Spatial mollification thus
extends the equation to the time-smooth energy tests of
Proposition~\ref{prop:sector-conical-holder}. The proposition gives
a H\"older estimate independent of $h$ on a smaller fixed cylinder,
with $c_*\le1/32$.

As $h\to0$, Arzel\`a--Ascoli and local $L^2$ convergence identify
the H\"older limit $G_i$ of $V_h$ with $\partial_i z$. For
$\zeta\in C_c^\infty(B_{c_*})$, the identity
$\int z\partial_i\zeta=-\int G_i\zeta$ holds for almost every time,
hence at every time up to $t=0$ by continuity on both sides.
This proves \eqref{eq:new-uniform-stopping}.
\end{proof}

\subsection{Intrinsic iteration and preservation of the tails}

\begin{proposition}
\label{prop:new-unconditional-modulus}
For $n\ge2$ and $b=1$ there are structural constants $T_0\ge1$, $K\in\mathbb N$,
$\varepsilon_1,\delta,\rho\in(0,1/2)$ and $\alpha>0$ with the following
property. Take $0\le a\le1$ and $\chi=\chi_0(\cdot/L)$ with $L\ge2^{K+2}$
as in Lemma~\ref{lem:new-directional-reduction}. Let
$z\in C(B_{8L}\times(-1,0])$ be a weak solution of
\eqref{eq:normalized-oriented-equation} in $Q_{2^{K+1},1}$, locally
Lipschitz in space. Suppose $a\,\osc_{B_{8L}}z(\cdot,t)\le1$ for
almost every $t$. Put $\ell=1-\delta$
and assume
\begin{align}
 \|\nabla z\|_{L^\infty(Q_{2^j,1})}&\le\ell^{-j}
       \quad(0\le j\le K),\notag\\
 \|g\|_\infty&\le1,\qquad
 [g]_{L^\infty_tC_x^{0,1}}\le\varepsilon_1,\notag\\
 \mathcal S_\chi(z;1,(-1,0])&\le T_0,\qquad
 \mathcal S_\chi(z;2^{K-4},(-1,0])
       \le\varepsilon_1^{p-1}.
 \label{eq:new-iteration-initial-data}
\end{align}
Then for $0<r<c_*$,
\begin{equation}\label{eq:new-terminal-essential-oscillation}
 \operatorname*{ess\,osc}_{Q_{r,r^\sigma}}\nabla z\le Cr^\alpha.
\end{equation}
The oscillation denotes the essential diameter of the vector range.
The exponent obtained in the iteration satisfies
\begin{equation}\label{eq:new-safe-exponent}
 0<\alpha<\min\left\{\beta,
                  \frac{\sigma-1}{p-1}\right\},
\end{equation}
where $\beta$ is the exponent in
Lemma~\ref{lem:new-uniform-stopping}.
\end{proposition}

\begin{proof}
Take $T_0$ sufficiently large in terms of $n,p,s$ and the bound
on $\Xi_\chi^{(1/2)}$. Fix $0<r_0,\mu_0<1/2$ by
Lemma~\ref{lem:new-near-affine}, decreasing $\mu_0$ so that
$\tau=\mu_0/(2|B_1|)<1/2$. With these parameters
Lemma~\ref{lem:new-directional-reduction} fixes
$\delta_1,d_1,\varepsilon_1,K_0$. Take
$\delta\le\min\{\delta_1,d_1/4,1/4\}$ and $K\ge K_0$ so large
that, for $R_*=2^{K-4}$,
\begin{equation}\label{eq:new-iteration-remote-choice}
 \frac{C2^{p-1}}{\sigma}R_*^{-\sigma}
       \le\frac12\varepsilon_1^{p-1}.
\end{equation}
Keeping these constants fixed, take $\rho>0$ so small that
\begin{equation}\label{eq:new-iteration-contractions}
 \begin{gathered}
 \rho\le1/2,\qquad \rho R_*\le1,\qquad
 \rho_1:=\rho^\sigma\ell^{2-p}\le\tau/16,\\
 q:=\rho^\sigma\ell^{1-p}\le1/2,\qquad
 qT_0\le\varepsilon_1^{p-1}/2,\qquad
 b_g:=\rho^{\sigma-1}\ell^{1-p}<1.
 \end{gathered}
\end{equation}
The last condition is possible because $\sigma>1$.
Set
\[
 r_k=\rho^k,\quad \ell_k=\ell^k,\quad
 T_k=\rho_1^k=r_k^\sigma\ell_k^{2-p},\quad
 z_k(X,T)=\frac{z(r_kX,T_kT)}{r_k\ell_k}.
\]
The rescaled equation has parameters
\begin{equation}\label{eq:new-iteration-transformed-data}
 a_k=ar_k\ell_k,\quad \chi_k(Y)=\chi(r_kY),\quad
 g_k(X,T)=r_k^{\sigma-1}\ell_k^{1-p}g(r_kX,T_kT).
\end{equation}
Thus $\|g_k\|_\infty\le1$ and $[g_k]_{C_x^{0,1}}\le
\varepsilon_1$.  Writing $L_k=L/r_k$, we have
$\chi_k=\chi_0(\cdot/L_k)$ and $z_k\in C(B_{8L_k}\times(-1,0])$.
Moreover, for almost every $T$,
\[
 a_k\osc_{B_{8L_k}}z_k(\cdot,T)
 =a\osc_{B_{8L}}z(\cdot,T_kT)\le1 .
\]

Suppose \eqref{eq:new-iteration-initial-data} holds at step $k$.
For $\rho R\le1$, rescale the tail
\eqref{eq:new-centered-derivative-tail}, using
$\Xi_{\chi_{k+1}}^{(1/2)}(Y)=\Xi_{\chi_k}^{(1/2)}(\rho Y)$.
Restrict the time interval and split the tail at radius one.
We suppress the interval $(-1,0]$ in the tail notation.
Since $|z_k(y,t)-z_k(0,t)|\le|y|$ on $B_1$, we obtain
\[
 \mathcal S_{\chi_{k+1}}(z_{k+1};R)
 \le q\,\mathcal S_{\chi_k}(z_k;\rho R)
 \le qT_0+\frac{C}{\sigma\ell^{p-1}}R^{-\sigma}.
\]
For $R=1$ this preserves $T_0$ because $\ell\ge1/2$ and $q\le1/2$.
For $R=R_*$ it preserves the second tail bound by
\eqref{eq:new-iteration-remote-choice} and
\eqref{eq:new-iteration-contractions}.

At each stage, if \eqref{eq:new-past-bad-mass} holds for all
directions, apply Lemma~\ref{lem:new-directional-reduction} to a
finite $d_1/2$-net of the unit sphere. Since $|\nabla z_k|\le1$
on $Q_{1,1}$, this yields
$|\nabla z_k|\le 1-d_1/2\le\ell$ almost everywhere on $Q_{1/2,\tau/16}$.
Consequently $|\nabla z_{k+1}|\le1$ on $Q_{1,1}$.
For $1\le j\le K$, the inclusion
$B_{2^j\rho}\subset B_{2^{j-1}}$ gives
$\|\nabla z_{k+1}\|_{L^\infty(Q_{2^j,1})}\le\ell^{-j}$.
This proves \eqref{eq:new-iteration-initial-data} at step $k+1$.

If \eqref{eq:new-past-bad-mass} first fails at index $N$ for some
$e$, then
\[
 |\{(x,t)\in Q_{1,1}:|\nabla z_N-e|\ge r_0\}|
 <\mu_0+2\tau |B_1|=2\mu_0 .
\]
Since $\|\nabla z_N\|_{L^\infty(Q_{4,1})}\le\ell^{-2}\le4$,
Lemmas~\ref{lem:new-near-affine} and
\ref{lem:new-uniform-stopping} give a structural H\"older estimate
for $\nabla z_N$ on a fixed smaller cylinder.

Choose $0<\alpha<\min\{\alpha_{\rm red},\beta\}$ with
$\alpha_{\rm red}=\log\ell/\log\rho$. At each step reached,
$\|\nabla z\|_{L^\infty(Q_{r_k,T_k})}\le\ell_k$ and
$T_k\ge r_k^\sigma$. Thus for $r_{k+1}<r\le r_k$,
$\operatorname*{ess\,osc}_{Q_{r,r^\sigma}}\nabla z
\le 2\ell_k\le2\rho^{-\alpha}r^\alpha$.
If the iteration stops at $N$, then for $r\le c_*r_N$ we have
\[
 \operatorname*{ess\,osc}_{Q_{r,r^\sigma}}\nabla z
 \le C\ell_N\left(\frac r{c_*r_N}\right)^\beta
 \le C r^\alpha.
\]
Indeed $T_N\ge r_N^\sigma$ controls the time scale. For
$c_*r_N\le r\le r_N$, use $2\ell_N\le2c_*^{-\alpha}r^\alpha$.
The constants are independent of $N$. Finally $b_g<1$ gives
$\alpha_{\rm red}<(\sigma-1)/(p-1)$, proving \eqref{eq:new-safe-exponent}.
\end{proof}

\subsection{The gradient estimate in the original variables}

\begin{proof}[Proof of Theorem~\ref{thm:new-unconditional-C1a}]
For $n\ge2$ normalize as in \eqref{eq:unconditional-normalization}.
Theorem~\ref{thm:main} gives $|\nabla v|\le H$ a.e. in
$B_4\times(-4^{sp},0]$, with $H\ge1$ depending only on the data in
\eqref{eq:unconditional-energy-constant}.
Fix $r_{\rm ph}=1/(128H)$ and $\chi_{\rm ph}=\chi_0(\cdot/r_{\rm ph})$.
By Remark~\ref{rem:scaled-smooth-separation}, the corresponding
source satisfies $\|f_{\rm ph}\|_{L^\infty_tC_x^{0,1}}\le L_f$
with the same dependence.

Fix $(x_c,t_c)\in B_1\times(-1,0]$ and choose a common
$\theta>0$, depending only on these data, so small that
\begin{equation*}
 \begin{gathered}
 \theta\le 2^{-K-2}r_{\rm ph},\qquad \theta H\le1,\qquad
 \theta^\sigma H^{2-p}\le1,\\
 \theta^{\sigma-1}H^{1-p}L_f\le1,\qquad
 \theta^\sigma H^{1-p}L_f\le\varepsilon_1.
 \end{gathered}
\end{equation*}
With $a=\theta H$, $L=r_{\rm ph}/\theta$ and cutoff $\chi_0(\cdot/L)$,
the rescaled solution and source are
\begin{align*}
 z(X,T)&=\frac{v(x_c+\theta X,t_c+\theta^\sigma H^{2-p}T)-v(x_c,t_c)}
                    {\theta H},\\
 g(X,T)&=\theta^{\sigma-1}H^{1-p}
 f_{\rm ph}(x_c+\theta X,t_c+\theta^\sigma H^{2-p}T).
\end{align*}
Thus $g$ satisfies \eqref{eq:new-iteration-initial-data}.
Since $B_{8r_{\rm ph}}(x_c)\subset B_4$, $z$ is continuous on
$B_{8L}\times(-1,0]$ with $|\nabla z|\le1$ and
$a\,\osc_{B_{8L}}z(\cdot,T)\le16Hr_{\rm ph}\le1$.
As $\Xi_\chi^{(1/2)}$ vanishes outside $B_{4L}$,
\begin{equation*}
 \mathcal S_\chi(z;R,(-1,0])
 \le C\int_R^\infty r^{-1-\sigma}\,dr
 =\frac C\sigma R^{-\sigma}.
\end{equation*}
For $R=1$ and $R=2^{K-4}$ these are the two tail bounds in
\eqref{eq:new-iteration-initial-data}. Hence
Proposition~\ref{prop:new-unconditional-modulus} applies at each
$(x_c,t_c)$ with the same constants.

In the normalized variables the essential oscillation of $\nabla v$
is at most $Cr^\alpha$ on every sufficiently small backward cylinder
of radius $r$ and time length $H^{2-p}r^\sigma$. For two interior
parabolic Lebesgue points take such a cylinder centred at the later
point with radius $2(|x-y|+(H^{p-2}|t-\tau|)^{1/\sigma})$. At larger
distances use the uniform gradient bound. This yields a joint
H\"older representative by density, extending to $t=0$ by continuity.
As in Lemma~\ref{lem:new-uniform-stopping}, testing against spatial
derivatives of smooth compactly supported functions identifies this
representative with the gradient of every slice, including $t=0$.

To estimate $\nabla U=U\nabla v$ in time, put $w=J_p(U)$ for
the normalized solution $1\le U\le M/m$. Both functions are Lipschitz
in space, uniformly on
$B_4\times(-1,0]$. Fix $x\in B_1$, let $\eta$ be a nonnegative smooth
function of unit integral supported in $B_1$, and put
$\eta_{r,x}(y)=r^{-n}\eta((y-x)/r)$ and
$w_r(t)=\int w(y,t)\eta_{r,x}(y)\,dy$ for $0<r\le1/2$.
Use $\eta_{r,x}$ times a smooth time test in the weak equation for $U$.
For increments $|z|<1$ meeting the support of the test, both spatial
arguments lie in $B_3$. The flux is bounded by $C|z|^{p-1}$ and
$\|\eta_{r,x}(\cdot+z)-\eta_{r,x}\|_1\le C\min\{1,|z|/r\}$.
The integral for $|z|\ge1$ is bounded uniformly by the local bound
and the tail at radius $16$. The distributional derivative thus satisfies
\[
 |w_r'(t)|\le C\left(1+r^{-1}\int_0^r h^{1-\sigma}\,dh
                         +\int_r^1 h^{-\sigma}\,dh\right)
            \le C r^{1-\sigma},
\]
since $1<\sigma<2$. By continuity up to $t=0$ and the averaging error
$Cr$, we have $|w(x,t)-w(x,\tau)|\le C(r+r^{1-\sigma}|t-\tau|)$.
Take $r=|t-\tau|^{1/\sigma}$ for $0<|t-\tau|\le2^{-\sigma}$ and use
boundedness for larger increments. Since $J_p^{-1}$ is Lipschitz on
the range of $w$, this gives
$|U(x,t)-U(y,\tau)|\le Cd$ with $d=|x-y|+|t-\tau|^{1/\sigma}$.
The identity $\nabla U=U\nabla v$ now bounds the gradient increment
by $C(d+d^\alpha)\le Cd^\alpha$. Restoring $R,m$ proves
\eqref{eq:new-unconditional-u-estimate},
\eqref{eq:positive-u-gradient-joint} and the corresponding estimates
for $v$.

It remains to treat $n=1$. Set
\[
 c_{s,p}=\int_{\R}(1+q^2)^{-(2+sp)/2}\,dq,\qquad
 U(x,\xi,t)=u(x,c_{s,p}t),\quad (x,\xi)\in\R^2 .
\]
We claim that $U$ solves \eqref{eq:trudinger} with the standard
two-dimensional kernel in the lifted domain. Indeed, for $x\ne y$,
\begin{equation}\label{eq:lift-kernel}
 \int_{\R}
 \frac{d\zeta}{\big((x-y)^2+(\xi-\zeta)^2\big)^{(2+sp)/2}}
 =c_{s,p}|x-y|^{-1-sp}.
\end{equation}
On bounded rectangles this identity bounds the local fractional
energy of $U$ by a constant times that of $u$. Local continuity
in time with values in $L^p$ follows by integration in $\xi$.
For the tail, one may integrate first in the added variable when
$|y|$ is large and use the one-dimensional local $L^{p-1}$ bound
for bounded $y$. Thus the weak pairing with a compactly supported
test $\varphi(x,\xi,t)$ is absolutely integrable. Delete
$|x-y|\le\varepsilon$ from its spatial integral and apply
\eqref{eq:lift-kernel} separately to the two test values. Defining
\[
 \psi(x,\tau)=\int_{\R}\varphi(x,\xi,\tau/c_{s,p})\,d\xi,
\]
we obtain, after $\tau=c_{s,p}t$, the spatial pairing for $u$ and
$\psi$ with the same deletion. The time term becomes
$-\int J_p(u)\partial_\tau\psi\,dx\,d\tau$. Letting
$\varepsilon\downarrow0$ proves the claim.

Fix $(x,t)\in Q_{R,R^{sp}}(x_0,t_0)$ and choose $r=\theta R$,
where $0<\theta<1$ satisfies $1+16\theta<16$ and
$1+c_{s,p}(16\theta)^{sp}<16^{sp}$. The closed two-dimensional
cylinder of radius $16r$ and time length $(16r)^{sp}$ ending at
$((x,0),t/c_{s,p})$ projects into \eqref{eq:C1a-large-cylinder}.
In particular $m\le U\le M$ there. Write $J$ for its time interval.
For the tail over $|y-x_0|<16R$ use $|U|\le M$ and integrate
outside the two-dimensional ball of radius $16r$. On the complement
use $|x-y|\ge(15/16)|y-x_0|$ and \eqref{eq:lift-kernel}. This gives
\[
 \Tail_\infty(U;(x,0),16r,J)^{p-1}
 \le C_{s,p}\bigl(M^{p-1}+(r/R)^{sp}\mathfrak T^{p-1}\bigr).
\]
Apply the two-dimensional estimates on the cylinder of radius $r$
and restrict to $\xi=0$. The logarithms formed with the two local
minima differ by a constant. For a pair of points take the later
one as centre. If the spatial distance is less than $r$ and the
time difference less than $c_{s,p}r^{sp}$, the estimates follow
with $r=\theta R$. For all other pairs the gradient bounds at the
two points suffice. This proves the theorem in dimension one.
\end{proof}

\section{Short-time profiles and gradient estimates}
\label{sec:startup}

\subsection{Time discretization and comparison}
\label{sec:startup-euler}

Let $p>2$, $0<s<1$ and $K(z)=|z|^{-n-sp}$. Fix $T_{\rm f}>0$,
$\tau=T_{\rm f}/N$ and $t_k=k\tau$. Start with $z^0=g$, extended
by zero in $\Omega$. For $w$ in
$X_g=\{w\in W^{s,p}(\R^n):w=g\ \text{a.e. on }\Omega^c\}$, put
\[
 E(w)=\frac{1}{2p}\iint_{\R^n\times\R^n}
 \frac{|w(x)-w(y)|^p}{|x-y|^{n+sp}}\,dx\,dy .
\]
Given \(z^{k-1}\), minimize over \(X_g\) the functional
\[
 E(w)+\frac{1}{\tau}\int_\Omega
 \left(\frac{|w|^p}{p}-J_p(z^{k-1})w\right)dx .
\]
Coercivity, weak lower semicontinuity and strict convexity give a
unique minimizer \(z^k\). Its Euler equation is
\begin{equation}\label{eq:startup-euler-step}
 \frac{J_p(z^k)-J_p(z^{k-1})}{\tau}+\cL_K z^k=0
 \qquad\text{in }\Omega,
\end{equation}
in duality with $X_0$. Each step preserves order. For a subsolution
$v$ and a supersolution $w$ with ordered preceding and exterior data,
test the difference by $(v-w)_+$. The spatial term is nonnegative by
monotonicity of $J_p$ and of the positive part. Strict monotonicity
in the time term gives $v\le w$. Testing the excess above
$\|g\|_\infty$ and below $-\|g\|_\infty$ gives $|z^k|\le\|g\|_\infty$.

Taking \(z^k-z^{k-1}\in X_0\) in \eqref{eq:startup-euler-step}
and using the convexity of \(E\), we obtain
\begin{equation}\label{eq:startup-euler-energy}
 E(z^j)+c_p\sum_{k=1}^j
 \frac{\|\mathbf V_p(z^k)-\mathbf V_p(z^{k-1})\|_{L^2(\Omega)}^2}
      {\tau}
 \le E(g),\qquad 1\le j\le N .
\end{equation}
Here we used
\((J_p(b)-J_p(d))(b-d)\ge c_p|\mathbf V_p(b)-\mathbf V_p(d)|^2\).
Let $z_\tau=z^k$ on $(t_{k-1},t_k]$, $z_\tau(0)=g$, and let
$V_\tau,B_\tau$ interpolate $\mathbf V_p(z^k),J_p(z^k)$ affinely
in time. Since $J_p\circ\mathbf V_p^{-1}(q)=
\operatorname{sgn}(q)|q|^{2(p-1)/p}$ is Lipschitz on bounded sets,
\eqref{eq:startup-euler-energy} bounds both interpolants in
$H^1(0,T_{\rm f};L^2(\Omega))$. Each differs from its step function
by at most $C\sqrt\tau$ in $L^2(\Omega)$ uniformly in time.

By compactness of $W^{s,p}(\Omega)\hookrightarrow L^p(\Omega)$ and
the homeomorphism $\mathbf V_p:L^p(\Omega)\to L^2(\Omega)$, all
nodal values of $V_\tau$ lie in a fixed compact set in $L^2(\Omega)$.
The union of the segments joining pairs of points in this set is
compact. The time derivative bound gives equicontinuity in $L^2(\Omega)$.
By Arzel\`a--Ascoli, along a subsequence there is a limit
$u\in C([0,T_{\rm f}];L^p(\Omega))$ with $u(0)=0$ in $\Omega$ and
\begin{equation}\label{eq:startup-euler-limit}
 \sup_{0\le t\le T_{\rm f}}\|z_\tau(t)-u(t)\|_{L^p(\Omega)}
 \longrightarrow0 .
\end{equation}
Consequently $V_\tau$ and $B_\tau$ converge weakly in
$H^1(0,T_{\rm f};L^2(\Omega))$ to $\mathbf V_p(u)$ and $J_p(u)$.

Set $u=g$ on $\Omega^c$ for $t>0$. Along a further subsequence
$z_\tau\to u$ a.e., hence $|u|\le\|g\|_\infty$ and $E(u(t))\le E(g)$
for a.e. $t$. The fluxes $J_p(\delta_{xy}z_\tau)$ converge a.e. and
are bounded by \eqref{eq:startup-euler-energy} in
$L^{p/(p-1)}(\R^{2n}\times(0,T_{\rm f}),K(x-y)\,dx\,dy\,dt)$.
They therefore converge weakly to $J_p(\delta_{xy}u)$ in that space.
Testing \eqref{eq:startup-euler-step} in time and using the weak
convergence of $\partial_tB_\tau$ gives, for a.e. $t$ and all
$\varphi\in X_0$,
\[
 \int_\Omega\partial_tJ_p(u)\varphi\,dx
 +\frac12\iint_{\R^{2n}}J_p(\delta_{xy}u)\,\delta_{xy}\varphi
 K(x-y)\,dx\,dy=0 .
\]
Here we used the separability of $X_0$ to choose the exceptional
set of times independently of $\varphi$.

To prove uniqueness of the limit we use the comparison argument
of \cite[Theorem~8.1]{CollierHauer2023}. Let $u_1,u_2$ be two limits
for the same data and put $B=J_p(u_1)-J_p(u_2)$. In the difference
of the two identities take
$\varphi=\min\{1,(u_1-u_2)_+/\varepsilon\}\in X_0$.
Monotonicity makes the spatial term nonnegative. Letting
$\varepsilon\downarrow0$ and using the chain rule for $B$ gives
\[
 \frac{d}{dt}\int_\Omega B_+\,dx
 =\int_\Omega \ind_{\{B>0\}}\,\partial_t B\,dx\le0
 \quad\text{for a.e. }t .
\]
Since $B(0)=0$, interchanging $u_1$ and $u_2$ yields $u_1=u_2$.
By relative compactness, \eqref{eq:startup-euler-limit} holds for
the full sequence. The same argument gives agreement on common
time intervals for different choices of $T_{\rm f}$.

The zero initial trace of $J_p(u)$ in $\Omega$ allows us to set $u=0$
on $\R^n$ for $t\le0$ in the weak formulation of Section~\ref{sec:weak}.
The extended solution is bounded and has bounded tail.
By \cite[Theorem~1.1]{Adimurthi2025} it has a locally H\"older
continuous representative in $\Omega\times\R$, which we use below.

\subsection{The short-time profile}
\label{sec:startup-barriers}

\begin{proof}[Proof of Theorem~\ref{thm:startup-profile}]
Put $a=1/(p-1)$, $j=J_p^{-1}$ and $\cL=\cL_K$. Since the support
of $g$ is separated from $\overline\Omega$, the potential $S_g=-\cL g$
in $\Omega$ extends smoothly to a neighbourhood of $\overline\Omega$.
For $h\in C_c^\infty(\R^n)$ set $W_k=g+t_k^a h$. In $\Omega$,
\begin{equation}\label{eq:startup-discrete-barrier}
 \frac{J_p(W_k)-J_p(W_{k-1})}{\tau}=J_p(h).
\end{equation}
If $h\ge0$ on $\Omega^c$ and $J_p(h)+\cL W_k\ge0$ in $\Omega$
at every step, then $z^k\le W_k$ by discrete comparison, since
$W_0=z^0$. Indeed, the pointwise inequality gives the variational
inequality on $X_0$ by symmetrizing the truncated integral and
letting the truncation radius tend to zero. For a smooth $W_k$ the
paired numerator is $O(|z|^p)$ at the origin, as $p>2$.
Reversing the two inequalities gives a lower barrier.

First take $h=\pm B\zeta$ with $B=\|S_g\|_{L^\infty(\Omega)}^a$
and $\zeta\in C_c^\infty(\R^n)$, $0\le\zeta\le1$, equal to one on
$\overline\Omega$. For $x\in\Omega$, the upper barrier has
$W_k(x)-W_k(y)\ge-g(y)$, hence $\cL W_k(x)\ge-S_g(x)$.
The reverse inequalities hold for the lower barrier. Comparison
and \eqref{eq:startup-euler-limit} yield
\begin{equation}\label{eq:startup-global-bound}
 \|u(\cdot,t)\|_{L^\infty(\Omega)}\le B t^a .
\end{equation}

For $x\in\Omega$, $\rho>0$ and $0<T\le1$ it follows that
\begin{equation}\label{eq:startup-matching-tail}
 \Tail_\infty(u;x,\rho,(0,T])^{p-1}\le C(T+\rho^{sp}).
\end{equation}
Indeed, before multiplication by $\rho^{sp}$ the interior contribution
is at most $CB^{p-1}T\rho^{-sp}$ and the exterior one is bounded
by separation.

Fix $D\Subset\Omega$ and choose $0\le\chi\le1$ in
$C_c^\infty(\Omega)$ equal to one on a neighbourhood of
$\overline D$. For $0<\delta<1$ let $j_\delta=j*\varrho_\delta$,
where $\varrho_\delta(v)=\delta^{-1}\varrho(v/\delta)$ for a fixed
nonnegative $\varrho\in C_c^\infty((-1,1))$ of integral one.
Monotonicity gives
$j(v-\delta)\le j_\delta(v)\le j(v+\delta)$ for $v\in\R$.
With $\zeta$ as above, put
\[
 h_\pm=\chi j_\delta(S_g\pm2\delta)\,\pm\,(1-\chi)M\zeta ,
\]
where $M$ exceeds the supremum of
$|j_\delta(S_g\pm2\delta)|$ on $\Omega$ for all $0<\delta<1$.
The term containing $\chi$ is extended by zero outside $\Omega$.
Then $h_-\le0\le h_+$ on $\Omega^c$, and in $\Omega$
\[
 J_p(h_-)\le S_g-\delta,\qquad J_p(h_+)\ge S_g+\delta .
\]
On $D$ we also have $J_p(h_-)\ge S_g-3\delta$ and
$J_p(h_+)\le S_g+3\delta$.

The constants below may depend on $D,g,\Omega,n,p,s$.
Since $j$ is globally $a$-H\"older, $h_\pm$ are uniformly bounded
in $C^a(\R^n)$. Cancellation of the derivatives of the mollifier gives
\[
 \|\nabla h_\pm\|_\infty\le C\delta^{a-1},\qquad
 \|D^2 h_\pm\|_\infty\le C\delta^{a-2}.
\]
For $h=h_\pm$, pair $z$ and $-z$ in the principal value integral.
When $|z|<\delta$, the paired numerator is bounded in absolute
value by
\[
 C\|\nabla h\|_\infty^{p-2}\|D^2 h\|_\infty |z|^p
 \le C\delta^{1-p}|z|^p .
\]
Here we used $a(p-1)=1$. For $\delta\le |z|\le1$, the
$C^a$ bound gives $|J_p(h(x)-h(x+z))|\le C|z|$. The integral
over $|z|>1$ is uniformly bounded. In polar coordinates we obtain
\[
 \|\cL h\|_\infty
 \le C\left(\delta^{1-p}\int_0^\delta r^{p-sp-1}\,dr
          +\int_\delta^1 r^{-sp}\,dr+1\right)
 \le C\Phi(\delta),
\]
where
\[
 \Phi(\delta)=
 \begin{cases}
 \delta^{1-sp}, & sp>1,\\
 1+|\log\delta|, & sp=1,\\
 1, & sp<1.
 \end{cases}
\]

For $x\in\Omega$, the integrand of
$\cL(g+t^ah)-\cL g-t\cL h$ vanishes unless $x+z\in
\operatorname{supp}g$. On that set $|z|$ is bounded away from zero.
The local Lipschitz bound for $J_p$ on bounded intervals therefore
gives, for $0<t\le1$,
\begin{equation}\label{eq:startup-operator-residual}
 \|\cL(g+t^a h)+S_g\|_{L^\infty(\Omega)}
 \le C\bigl(t\Phi(\delta)+t^a\bigr).
\end{equation}
Take $T_{\rm f}=T\le1$, $\eta=\min\{a,1/(sp)\}$ and
$\delta=LT^\eta$ with $L\ge1$. Then $T^a/\delta\le L^{-1}$. For
$sp>1$ we have $T\Phi(\delta)/\delta=L^{-sp}T^{1-sp\eta}\le L^{-sp}$.
For $sp\le1$ the ratio tends to zero as $T\downarrow0$ since
$\eta=a<1$. Choose $L$ large and then $T$ small so that $\delta<1$
and \eqref{eq:startup-operator-residual} is at most $\delta/2$
throughout $(0,T]$. By \eqref{eq:startup-discrete-barrier} and
comparison, $g+t_k^ah_-\le z^k\le g+t_k^ah_+$. At $k=N$ this gives
\[
 S_g-3\delta\le T^{-1}J_p(z^N)\le S_g+3\delta\quad\text{on }D.
\]
By \eqref{eq:startup-euler-limit}, $J_p(z^N)\to J_p(u(T))$ in
$L^{p/(p-1)}(\Omega)$, proving \eqref{eq:startup-trace-rate}.
Applying the $a$-H\"older map $j$ gives \eqref{eq:startup-height-rate}
since $j(Tv)=T^a j(v)$.

If $D\Subset\Omega\cap\{S_g\ne0\}$, choose $\chi$ supported in
this set and use $j(S_g\pm2\delta)$ in place of
$j_\delta(S_g\pm2\delta)$. For small $\delta$ the arguments stay
away from zero on $\operatorname{supp}\chi$. Thus $h_\pm$ are
uniformly bounded in $C^2$ and the paired integral estimate bounds
$\|\cL h_\pm\|_\infty$ independently of $\delta$.
The right-hand side of \eqref{eq:startup-operator-residual} reduces
to $C_D(t+t^a)$. Taking $\delta=LT^a$ with $L$ large gives
\[
 j(S_g-2\delta)\le T^{-a}u(\cdot,T)\le j(S_g+2\delta)\quad\text{on }D .
\]
The mean value theorem gives \eqref{eq:startup-smooth-rate}.
\end{proof}

\subsection{Gradient decay where \texorpdfstring{$S_g\ne0$}{Sg is nonzero}}

\begin{proof}[Proof of Corollary~\ref{cor:startup-gradient}]
Choose an open $U$ with $\overline D\subset U\Subset\Omega\cap\{S_g\ne0\}$
and set $r=(t/2)^{1/(sp)}/16$. For every $x\in D$ and small $t$,
$\overline B_{16r}(x)\subset U$ and $S_g$ has constant sign there.
By oddness, $w=\operatorname{sgn}(S_g(x))u$ is a solution.
Theorem~\ref{thm:startup-profile} gives
$c_Dt^a\le w\le C_Dt^a$ on
$\overline B_{16r}(x)\times[t/2,t]$. The exterior datum need not
decay as $t\downarrow0$: it is the radius factor in the tail
that gives the same scale as the interior size. Indeed,
\eqref{eq:startup-matching-tail} and $(16r)^{sp}=t/2$ give
\[
 \Tail_\infty(w;x,16r,(t/2,t])^{p-1}
 \le C\bigl(t+(16r)^{sp}\bigr)\le Ct .
\]
Thus both ratios in Theorem~\ref{thm:new-unconditional-C1a} are
bounded independently of $x,t$. Applying it to $w$ gives
\[
  \|\nabla_x u(\cdot,t)\|_{L^\infty(B_r(x))}
      \le C_D t^a/r,\qquad
  [\nabla_x u(\cdot,t)]_{C^\alpha(B_r(x))}
      \le C_D t^a/r^{1+\alpha}.
\]
The second inequality controls pairs $x,y\in D$ with $|x-y|<r$.
For $|x-y|\ge r$, use the first inequality at each point and
divide by $|x-y|^\alpha$. This proves \eqref{eq:startup-holder-decay}.
The exponent is positive because $1+\alpha<sp/(p-1)$.

For the supremum norm we use the more precise expansion
\eqref{eq:startup-smooth-rate} on $U$. Put
$F_t=t^{-a}u(\cdot,t)-H_g$. Then
\[
 \|F_t\|_{L^\infty(U)}\le C_D t^a,\qquad
 [\nabla F_t]_{C^\alpha(B_r(x))}\le C_D r^{-1-\alpha},
\]
since $H_g$ is smooth near $\overline U$. A directional difference
quotient of step $0<d<r$ gives
$|\nabla F_t(x)|\le C_D(t^a/d+d^\alpha r^{-1-\alpha})$.
Taking $d=r t^{a/(1+\alpha)}$ and recalling $r=(t/2)^{1/(sp)}/16$,
we obtain
\[
 |\nabla_xu(x,t)|\le C_D t^a\bigl(1+r^{-1}t^{a\alpha/(1+\alpha)}\bigr)
 \le C_D t^{b_1}.
\]
Indeed $\alpha/(1+\alpha)<(sp-p+1)/(sp)$ and $a(sp-p+1)<1$.
This proves \eqref{eq:startup-grad-decay}.

Finally take $-t_D\le\tau<t\le t_D\le1/2$, $t>0$, and put
$h=t-\tau$, $\nu=\alpha/\sigma$. For $0<h<r^{sp}$,
\eqref{eq:positive-u-gradient-joint} gives
\[
 |\nabla_xu(x,t)-\nabla_xu(x,\tau)|
 \le C_D\frac{t^a}{r}\left(\frac h{r^{sp}}\right)^\nu
 \le C_Dt^{b-\nu}h^\nu\le C_Dh^{\min\{b,\nu\}},
\]
since $h<t\le1$. For $h\ge r^{sp}$ the difference is at most
$2C_Dt^{b_1}\le C_Dh^b$ by \eqref{eq:startup-grad-decay}, also
when $\tau\le0$. This proves \eqref{eq:startup-temporal-modulus},
as the gradient vanishes at nonpositive times.
If $g\ge0$ and $g\not\equiv0$, then $S_g>0$ throughout $\Omega$.
\end{proof}

\subsection{An obstruction at a simple zero}

\begin{proof}[Proof of Proposition~\ref{prop:startup-obstruction}]
Take $\Omega=B_1(0)$ and choose a radial function
$0\le\psi\in C_c^\infty(B_{1/4}(0))$ with $\psi\not\equiv0$.
Let $e_1$ be the first coordinate vector and set
\[
  g(y)=\psi(y-3e_1)-\psi(y+3e_1).
\]
The data are odd under $x_1\mapsto -x_1$. Uniqueness at each Euler
step preserves this symmetry, so the continuous representative of
$u$ vanishes on $\{x_1=0\}$ in $B_1$.
The potential $S_g$ has the same symmetry. Differentiation away
from the support of $g$ gives
\[
  S_g(0)=0,\qquad
  \ell:=\partial_1S_g(0)
     =(n+sp)\int_{\Omega^c}
       \frac{y_1 J_p(g(y))}{|y|^{n+sp+2}}\,dy>0 .
\]
Write $H=J_p^{-1}(S_g)$. Along the positive $e_1$-axis,
$H(re_1)=\ell^a r^a+O(r^{a+1})$. Since $a<1$,
\[
 \big|H(2re_1)-2H(re_1)+H(0)\big|
 \ge c r^a
\]
for all sufficiently small $r>0$. Since $sp>p-1$, we have
$\eta=1/(sp)$. Estimate \eqref{eq:startup-height-rate} bounds
the error in replacing $t^{-a}u(\cdot,t)$ by $H$ on $B_{1/2}$ by
$C t^{a/(sp)}$. Take $r=A t^{1/(sp)}$ with
$A$ fixed so large that $4C\le c A^a/2$. It follows that
\[
 \big|u(2re_1,t)-2u(re_1,t)+u(0,t)\big|
 \ge \tfrac12 c\,t^a r^a
\]
for sufficiently small $t>0$. Given $0<\rho<1$, take $t$ still
smaller so that $2r<\rho$. If $u(\cdot,t)\in C^{1,\beta}(B_\rho)$,
integration along the two successive segments bounds this second
difference by $r^{1+\beta}[\nabla_xu(\cdot,t)]_{C^\beta(B_\rho)}$.
Hence
\[
  [\nabla_xu(\cdot,t)]_{C^\beta(B_\rho)}
  \ge c_A\,t^{\,a+(a-1-\beta)/(sp)}
  =c_A\,t^{-(\beta-\alpha_*)/(sp)} .
\]
This proves \eqref{eq:startup-obstruction-rate}, with the convention
in Proposition~\ref{prop:startup-obstruction}.
\end{proof}

\section{Further questions}
\label{sec:further-questions}

At a zero $x_0$ of $S_g$, \eqref{eq:startup-height-rate} gives
$|u(x_0,t)|\le Ct^{a(1+\eta)}$ but no gradient bound.
For $sp>p-1$, the exponent in Theorem~\ref{thm:new-unconditional-C1a}
satisfies $\alpha<(sp-p+1)/(p-1)<\alpha_*$. The obstruction in
Proposition~\ref{prop:startup-obstruction} applies only to
$\beta>\alpha_*$. It remains open whether a uniform $C^{1,\alpha}$
estimate holds up to $t=0$ near a simple zero of $S_g$.

Even when $g\ge0$ and $g\not\equiv0$, the logarithmic source becomes
singular at each fixed cutoff radius. Fix $D\Subset\Omega$ and
$0<\rho<\operatorname{dist}(D,\Omega^c)$. By \eqref{eq:startup-global-bound},
the contribution of $\Omega\setminus B_\rho(x)$ to $g_\rho[u]$ is
$O_{D,\rho}(t)$, while the exterior contribution tends uniformly to
$S_g$ on $D$ by separation. Since $\inf_D S_g>0$,
\eqref{eq:startup-smooth-rate} gives, uniformly on $D$,
\[
 \frac{t\,g_\rho[u](x,t)}{u(x,t)^{p-1}}\longrightarrow1,\qquad
 \frac{u(x,t)-u(x,0)}{t}
 =t^{a-1}\bigl(H_g(x)+O_D(t^a)\bigr)\longrightarrow+\infty .
\]
For $sp>p-1$ the spatial gradient nevertheless tends to zero.
In Corollary~\ref{cor:startup-gradient}, taking $\rho\asymp t^{1/(sp)}$
keeps the rescaled source bounded. For nonnegative solutions with
general exterior data, can one obtain spatial gradient estimates
independent of the positive lower bound? For the local equation,
B\"ogelein et al.~\cite{BogeleinDuzaarGianazzaLiaoScheven2026}
use exponential barriers near the zero set.

\begin{remark}
For the standard kernel, spatial regularity across zeros follows
under a hypothesis on the time derivative. Suppose $u$ is a continuous
local weak solution, $p>2$, $sp>p-1$ and
\[
 f=\partial_tJ_p(u)\in L^\infty_{\loc}(I;L^q_{\loc}(\Omega)),
 \qquad q>n/(sp-p+1).
\]
Testing with products of spatial and temporal functions gives
$\cL_Ku(\cdot,t)=-f(\cdot,t)$ for almost every $t$. Since
$sp-n/q>p-1$, the elliptic estimate of Giovagnoli and Jesus
\cite[Theorem~1.1]{GiovagnoliJesus2026Poisson} gives an interior
spatial $C^{1,\theta}$ bound for some $\theta>0$, uniform on compact
time intervals by the tail assumption of Section~\ref{sec:weak}.
Approximating any time by such times, compactness in $C^1$ on
smaller balls and continuity of $u$ extend the bound to every slice.
\end{remark}

The restriction $sp>p-1$ also merits further study. For the fractional
$p$-caloric equation, the gradient estimates in
\cite{GiovagnoliJesusSilvestreParabolic2026} hold for $sp>p-2$.
Here $\sigma>1$ ensures that the cone contribution in
\eqref{eq:new-IL-contradiction} dominates the bounded source as the
contact points coalesce and that the rescaled source decays in
\eqref{eq:new-iteration-transformed-data}. For $0<\sigma\le1$, its
spatially constant part would require a different estimate.
For merely measurable kernels, the differentiation away from the
origin in Lemma~\ref{lem:smooth-tail-lipschitz} is unavailable.
For $1<p<2$, the factor $|v(x)-v(y)|^{p-2}$ in the linearized
kernel is singular at vanishing increments.

\appendix
\section{Linear estimates for sectorial conical kernels}
\label{sec:aligned-linearized}

The difference quotients in Lemma~\ref{lem:new-uniform-stopping}
have time-dependent kernels with a lower bound on a fixed double
cone. In \cite[Theorem~1.5]{KassmannWeidner2025} the symmetric
part is pointwise comparable to a fixed kernel, uniformly in time.
Here the lower bound is imposed only on a cone. Equivalence of
quadratic forms on balls \cite{BuxKassmannSchulze2019} supplies the
coercivity needed for the power and logarithmic tests.
We use radial cutoffs to pass from comparison on balls to weighted
energy comparison. The rest of the weak Harnack argument follows the
power iteration and logarithmic estimate of
\cite{KassmannWeidner2025}. The time regularization below acts on the
test functions, not on the kernels.

\subsection{Coercivity and weak Harnack estimates}

\begin{lemma}
\label{lem:cone-coercivity}
Let $0<\sigma<2$ and let $\Gamma\subset\R^n\setminus\{0\}$ be a
double cone with nonempty spherical interior.  For every ball
$B_r(x_c)$ and every $z\in L^2(B_r(x_c))$,
\begin{align}
 [z]_{H^{\sigma/2}(B_r(x_c))}^2
 \le C\iint_{B_r(x_c)\times B_r(x_c)}
 \frac{|z(x)-z(y)|^2\ind_\Gamma(y-x)}
 {|x-y|^{n+\sigma}}\,dx\,dy,
 \label{eq:cone-coercivity}
\end{align}
where $C$ depends only on $n,\sigma$, and the aperture of $\Gamma$.
\end{lemma}

\begin{proof}
Apply \cite[Theorem~1.1]{BuxKassmannSchulze2019} on $B_r(x_c)$ with
the same double cone $\Gamma$ at every point. The resulting kernel
$\ind_\Gamma(y-x)|x-y|^{-n-\sigma}$ is symmetric.
\end{proof}

\begin{lemma}
\label{lem:form-transfer-harnack}
Let \(1<\sigma<2\), \(n>\sigma\), and let \(k(t)\ge0\) be a
measurable family of kernels on a time interval \(I\), with
symmetric part \(k_s(t)\) and antisymmetric part \(k_a(t)\).
For a symmetric kernel \(L\) and a ball \(B\), set
\begin{equation*}
 \mathcal E_B^L(v,v)
 :=\iint_{B\times B}(v(x)-v(y))^2L(x,y)\,dx\,dy.
\end{equation*}
Suppose that there are fixed symmetric nonnegative kernels \(J,j\)
and constants \(c_J,C_j,c_0>0\), independent of \(t\), such that on
every ball \(B_\varrho\Subset B_3\), \(0<\varrho\le2\),
\begin{align}
 c_J\mathcal E^{J}_{B_\varrho}(v,v)
 &\le \mathcal E^{k_s(t)}_{B_\varrho}(v,v)
 \le C_j\mathcal E^{j}_{B_\varrho}(v,v),
 &&v\in L^2(B_\varrho),
 \label{eq:transfer-form-comparison}\\
 k(t;x,y)&\ge c_0j(x,y),
 &&x,y\in B_\varrho,
 \label{eq:transfer-k2}\\
 \mathop{\rm ess\,sup}_{x\in\R^n}
 \int_{\R^n}\frac{|k_a(t;x,y)|^2}{J(x,y)}\,dy
 &\le A_0.
 \label{eq:transfer-k1}
\end{align}
In \eqref{eq:transfer-k1} we take \(0/0=0\) and \(a/0=+\infty\)
for \(a>0\).

Assume the following estimates uniformly in time. For any concentric
\(B_R\Subset B_{R+h}\Subset B_3\), \(0<h\le R\le1\), suppose there
is a time-independent, radially nonincreasing Lipschitz cutoff
\(0\le\eta=\eta_{R,h}\le1\), equal to one on \(B_R\) and zero off
\(B_{R+h}\), with \(|\nabla\eta|\le C_\eta/h\) and
\begin{equation}\label{eq:transfer-cutoff}
 \operatorname*{ess\,sup}_{t\in I}\sup_{x\in\R^n}
 \int_{\R^n}(\eta(x)-\eta(y))^2
 k_s(t;x,y)\,dy\le C_\eta h^{-\sigma}.
\end{equation}
Assume \eqref{eq:transfer-poincare} for $B_R\Subset B_3$, $0<R\le3/2$,
and \eqref{eq:transfer-sobolev} for the concentric balls above.
\begin{align}
 \int_{B_R}|v-(v)_{B_R}|^2
 &\le C_P R^\sigma\mathcal E^{k_s(t)}_{B_R}(v,v),
 \label{eq:transfer-poincare}\\
 \|v^2\|_{L^{n/(n-\sigma)}(B_R)}
 &\le C_S\left\{
 \mathcal E^{k_s(t)}_{B_{R+h}}(v,v)
 +h^{-\sigma}\|v\|_{L^2(B_{R+h})}^2\right\}.
 \label{eq:transfer-sobolev}
\end{align}
Finally, assume
\begin{equation*}
 \sup_x\int_{\R^n\setminus B_\rho(x)}
 \bigl(k_s(t;x,y)+|k_a(t;x,y)|\bigr)\,dy
 \le C_T\rho^{-\sigma},
 \qquad0<\rho\le1.
\end{equation*}

Whenever the integrals are finite, put
\begin{align*}
 \mathfrak a_t(u,\phi)
 :={}&\frac12\iint_{\R^n\times\R^n}
 (u(x)-u(y))(\phi(x)-\phi(y))k_s(t;x,y)\,dx\,dy
 \\
 &+\frac12\iint_{\R^n\times\R^n}
 (u(x)-u(y))(\phi(x)+\phi(y))k_a(t;x,y)\,dx\,dy.
\end{align*}
Fix \(0<r\le1\) with \(I_r=(t_0-(2r)^\sigma,t_0)\subseteq I\).
For balls centred at the origin write
\[
 \mathcal N_k(B_{2r};I_r)
 :=\left\{(y,t)\in\R^n\times I_r:
 \int_{B_{2r}}\bigl(k_s(t;x,y)+|k_a(t;x,y)|\bigr)\,dx>0\right\}.
\]
Let \(z\) be locally bounded on \(B_{2r}\times I_r\), with
\(\int_{I'}\mathcal E_B^{k_s(t)}(z,z)\,dt<\infty\) whenever
\(B\Subset B_{2r}\) and \(I'\Subset I_r\).  Assume that, for every
$\xi\in C_c^\infty(B_{2r})$ and $I'\Subset I_r$,
\begin{equation}\label{eq:transfer-time-class}
 \xi z\in L^2(I';H^{\sigma/2}(\R^n)),\qquad
 \partial_t(\xi z)\in L^2(I';H^{-\sigma/2}(\R^n)).
\end{equation}
Suppose that \(z\) satisfies the supersolution inequality
\begin{equation}\label{eq:transfer-supersolution}
 -\int_{I_r}\!\int z\,\partial_t\phi
 +\int_{I_r}\mathfrak a_t(z,\phi)\,dt
 \le\int_{I_r}\!\int f\phi
\end{equation}
for every nonpositive test compactly supported in \(B_{2r}\times I_r\),
smooth in time and of finite integrated \(k_s(t)\)-energy.
If \(f\in L^\infty(B_{2r}\times I_r)\) and \(z\ge0\) a.e. on
\((B_{2r}\times I_r)\cup\mathcal N_k(B_{2r};I_r)\), then
\begin{equation}\label{eq:form-transfer-weak-harnack}
 \operatorname*{ess\,inf}_{D_r^+}z
 \ge \frac{c_1}{|D_r^-|}\int_{D_r^-}z
      -C_1r^\sigma\|f_-\|_\infty .
\end{equation}
Here $f_-=\max\{-f,0\}$ and, with $t_-=t_0-(2r)^\sigma$,
\begin{equation}\label{eq:linear-harnack-cylinders}
 \begin{aligned}
 D_r^-&=B_{r/2}\times\bigl(t_-,t_-+(r/2)^\sigma\bigr),\\
 D_r^+&=B_{r/2}\times\bigl(t_0-(r/2)^\sigma,t_0\bigr).
 \end{aligned}
\end{equation}
The constants depend only on
\(n,\sigma,c_J,C_j,c_0,A_0,C_\eta,C_P,C_S,C_T\).
\end{lemma}

\begin{proof}
By symmetry of $j$, \eqref{eq:transfer-k2} gives
\begin{equation}\label{eq:transfer-common-space}
 k_s(t;x,y)=\frac{k(t;x,y)+k(t;y,x)}2\ge c_0j(x,y).
\end{equation}
Together with \eqref{eq:transfer-form-comparison} this gives
$\mathcal E_B^{k_s(t)}\asymp\mathcal E_B^j$ uniformly in time.
For $\eta=\eta_{R,h}$ define
\[
 \mathcal E_\eta^L(v)=\iint_{B_{R+h}^2} (v(x)-v(y))^2
 (\eta(x)^2\wedge\eta(y)^2)L(x,y)\,dx\,dy.
\]
Radial monotonicity gives a positive measure $\nu$ on $[R,R+h]$
such that $\eta^2=\int_R^{R+h}\ind_{B_\rho}\,d\nu(\rho)$. Thus
$\mathcal E_\eta^L(v)=\int_R^{R+h}\mathcal E_{B_\rho}^L(v,v)\,d\nu(\rho)$,
as in \cite[Lemma~2.6]{KassmannWeidner2025}. Integrating
\eqref{eq:transfer-form-comparison} yields
\begin{equation}\label{eq:transfer-weighted-comparison}
 c_J\mathcal E_\eta^J(v)\le\mathcal E_\eta^{k_s(t)}(v)
 \le C_j\mathcal E_\eta^j(v).
\end{equation}

First assume the local bounds and integrability hold up to both
ends of \(I_r\) on compact subsets of \(B_{2r}\).
Fix \(D=B_{R+h}\Subset B_{2r}\), \(0<h\le R\le1\), and put
\(Z_\varepsilon=z+\varepsilon\), \(\varepsilon>0\). Write
\[
 \kappa=1+\frac{\sigma}{n},\qquad m_*=\kappa^{-1},\qquad
 g(q)=q^{\ell-1},\quad \ell\le m_*.
\]
Denote by \(\mathfrak a_t^D\) the form restricted to \(D\times D\).
For \(\phi=-\eta^2g(Z_\varepsilon)\), the remaining term satisfies
\begin{align}
 (\mathfrak a_t-\mathfrak a_t^D)(z,\phi)
 &=\int_D\int_{D^c}(z(x)-z(y))\phi(x)k(t;x,y)\,dy\,dx
 \label{eq:transfer-exterior}\\
 &\ge -C h^{-\sigma}\int_D Z_\varepsilon^\ell\,dx.\notag
\end{align}
Indeed, \(z(y)\ge0\) on the interaction region and
\(\eta(x)^2\int_{D^c} k(t;x,y)\,dy\le 2 C_\eta h^{-\sigma}\)
by \eqref{eq:transfer-cutoff}, since \(|k_a|\le k_s\).

We give the spatial estimate on each time slice, following
\cite[Lemmas~3.5 and~3.6]{KassmannWeidner2025}.  Let
\(G'(q)=\sqrt{-g'(q)}=\sqrt{1-\ell}\,q^{\ell/2-1}\).
Order each pair so that \(a=Z_\varepsilon(x)\le b=Z_\varepsilon(y)\),
and put \(A=\eta(x)\), \(B=\eta(y)\), \(d=|A-B|\), \(e=A\wedge B\).
The paired integrand of
\(\mathfrak a_t^D(z,-\eta^2g(Z_\varepsilon))\) is
\begin{align*}
 &(b-a)\{A^2g(a)k(t;x,y)-B^2g(b)k(t;y,x)\}\\
 &\quad=(b-a)(g(a)-g(b))A^2k(t;x,y)\\
 &\qquad\quad +(b-a)g(b)\{(A^2-B^2)k_s+(A^2+B^2)k_a\}.
\end{align*}
Put \(\Delta G=G(b)-G(a)\).  By Cauchy--Schwarz and
\eqref{eq:transfer-k2}, the first term is bounded below by
\(c_0 e^2|\Delta G|^2j\).  Since \(G'\) is decreasing,
\[
 (b-a)g(b)\le
 \min\{b^\ell,(1-\ell)^{-1/2}b^{\ell/2}\Delta G\}.
\]
By \(A+B=2e+d\), \(|k_a|\le k_s\) and Young's inequality, the
absolute value of the second term is bounded for any \(\delta>0\) by
\[
 \delta e^2|\Delta G|^2(k_s+J)
 +C_\delta b^\ell
 \left(d^2 k_s+e^2\frac{|k_a|^2}{J}\right).
\]
The constant is uniform in \(\ell\) since \(1-\ell\ge1-m_*>0\).
After integration we absorb the terms with coefficient \(\delta\)
by \eqref{eq:transfer-weighted-comparison}. Using
\eqref{eq:transfer-k1}, \eqref{eq:transfer-cutoff} and
\eqref{eq:transfer-exterior}, with \(\Lambda_h=A_0+h^{-\sigma}\),
gives
\[
 c\mathcal E_\eta^{k_s(t)}(G(Z_\varepsilon))
 \le \mathfrak a_t(z,-\eta^2g(Z_\varepsilon))
       +C\Lambda_h\int_D Z_\varepsilon^\ell\,dx .
\]
For \(\ell\ne0\), take \(G(q)=2\sqrt{1-\ell}\,q^{\ell/2}/\ell\).
For \(w=\eta Z_\varepsilon^{\ell/2}\), we have
\[
 |w(x)-w(y)|\le e\,|a^{\ell/2}-b^{\ell/2}|
                     +d\,(a^{\ell/2}+b^{\ell/2}).
\]
Using \(\ell^2/(1-\ell)\le C|\ell|\) and
\eqref{eq:transfer-cutoff} gives
\[
 \mathcal E_D^{k_s(t)}(w,w)
 \le C|\ell|\,\mathfrak a_t(z,-\eta^2 Z_\varepsilon^{\ell-1})
 +C(1+|\ell|)\Lambda_h\int_D Z_\varepsilon^\ell\,dx .
\]
For \(\ell=0\), take \(G(q)=\log q\) to obtain
\begin{equation}\label{eq:transfer-logarithmic}
 c\mathcal E_\eta^{k_s(t)}(\log Z_\varepsilon)
 \le\mathfrak a_t(z,-\eta^2Z_\varepsilon^{-1})+C\Lambda_h|D|.
\end{equation}

For $f=0$ we test with $-\chi\eta^2 Z_\varepsilon^{\ell-1}$,
$0\le\chi\in C_c^\infty(I_r)$. Fix $D\Subset B\Subset B_{2r}$.
Let $\mathcal V(B)$ consist of the functions with finite norm
\[
 \|v\|_{\mathcal V(B)}^2=\|v\|_{H^{\sigma/2}(B)}^2+\mathcal E_B^j(v,v).
\]
By \eqref{eq:transfer-common-space} and \eqref{eq:transfer-time-class},
$z\in L^2_{\loc}(I_r;\mathcal V(B))$. The map
$q\mapsto(q+\varepsilon)^{\ell-1}$ is Lipschitz on $[0,\infty)$
and multiplication by $\eta^2$ preserves $\mathcal V(B)$ by
\eqref{eq:transfer-common-space} and \eqref{eq:transfer-cutoff}.
Extend the time-cutoff test by zero in time and mollify it with
a nonnegative time mollifier. Its sign and spatial support are
unchanged; with sufficiently small mollification radius its time
support remains in $I_r$. These tests converge strongly in
$L^2(I_r;\mathcal V(B))$. We pair them with the full form
$\mathfrak a_t$ at time $t$. In particular, neither $k_s(t)$ nor
$k_a(t)$ is averaged in time.

Cauchy--Schwarz and
\eqref{eq:transfer-form-comparison}--\eqref{eq:transfer-k1} give
\[
 |\mathfrak a_t^B(z,\psi)|
 \le C\mathcal E_B^{k_s(t)}(z,z)^{1/2}
 \left\{\mathcal E_B^j(\psi,\psi)^{1/2}
       +A_0^{1/2}\|\psi\|_{L^2(B)}\right\}.
\]
Hence the local form converges without time averaging the kernel.
For \(x\in D\), the tail bound controls the integral of \(k(t;x,\cdot)\)
over \(B^c\) uniformly. Local boundedness of \(z\) then gives
domination for the negative part of the exterior term, and Fatou's
lemma applies to its positive part. By \eqref{eq:transfer-time-class}
and the chain rule in \(H^{\sigma/2}\)--\(H^{-\sigma/2}\) duality,
the distributional time terms are
\[
 \frac1m\frac{d}{dt}\int_D\eta^2Z_\varepsilon^{-m},\qquad
 -\frac1m\frac{d}{dt}\int_D\eta^2Z_\varepsilon^{m},\qquad
 -\frac{d}{dt}\int_D\eta^2\log Z_\varepsilon
\]
for \(\ell=-m,m,0\), respectively.

Take \(\mathcal J=(a,b)\subseteq I_r\), \(0<\tau<b-a\). For \(\ell=-m<0\)
increase \(\chi\) from zero to one over \((a,a+\tau)\) and integrate
up to a Lebesgue time in \(\mathcal J'=(a+\tau,b)\). For \(\ell=m>0\)
decrease \(\chi\) from one to zero over \((b-\tau,b)\) and integrate
from a Lebesgue time in \(\mathcal J'=(a,b-\tau)\). Approximating the interval
indicator gives a nonnegative term at the free endpoint in either
case. Take the supremum over these times, then let them tend to the
free endpoint for the energy integral. This gives
\begin{align}
 \mathop{\rm ess\,sup}_{t\in \mathcal J'}\int_D\eta^2Z_\varepsilon^{-m}(t)
 &+\int_{\mathcal J'}\mathcal E_D^{k_s(t)}
       (\eta Z_\varepsilon^{-m/2},
        \eta Z_\varepsilon^{-m/2})\,dt
 \label{eq:transfer-space-time-negative}\\
 &\le C(1+m)^2
  (A_0+h^{-\sigma}+\tau^{-1})
  \int_{\mathcal J}\int_DZ_\varepsilon^{-m},
 \notag\\
 \mathop{\rm ess\,sup}_{t\in \mathcal J'}\int_D\eta^2Z_\varepsilon^m(t)
 &+\int_{\mathcal J'}\mathcal E_D^{k_s(t)}
       (\eta Z_\varepsilon^{m/2},
        \eta Z_\varepsilon^{m/2})\,dt
 \label{eq:transfer-space-time-positive}\\
 &\le C
  (A_0+h^{-\sigma}+\tau^{-1})
  \int_{\mathcal J}\int_DZ_\varepsilon^m,
 \qquad0<m\le m_*.
 \notag
\end{align}
The factor \(\tau^{-1}\) comes only from the indicated transition.
If this meets an endpoint of \(I_r\), start the transition just
inside \(I_r\) and pass to the limit.

We record the dependence on the initial exponent in the iteration
of \cite[Theorems~4.1 and~4.2]{KassmannWeidner2025}.  For
\(1\le\lambda\le2\), set
\[
 I_R^-(s)=(s-\lambda R^\sigma,s),\qquad
 I_R^+(s)=(s,s+\lambda R^\sigma),\qquad
 P_R^\pm=B_R\times I_R^\pm(s).
\]
Take \(0<R\le r\) with the relevant interval contained in \(I_r\).
Use \(Y=Z_\varepsilon^{-1}\) on \(P^-\) and \(Y=Z_\varepsilon\)
on \(P^+\).  Write \(\langle h\rangle_E=|E|^{-1}\int_E h\).
For \(R/2\le\rho<\rho'\le R\), take the cutoff
\(\eta_{\rho,\rho'-\rho}\) and the time gap
\(\tau=\lambda((\rho')^\sigma-\rho^\sigma)\ge(\rho'-\rho)^\sigma\).
For \(w=\eta Y^{m/2}\), H\"older's inequality in space gives
\[
 \int_{B_\rho}|w|^{2\kappa}
 \le \left(\int_{B_\rho}w^2\right)^{\sigma/n}
      \|w^2\|_{L^{n/(n-\sigma)}(B_\rho)}.
\]
By \eqref{eq:transfer-sobolev} and
\eqref{eq:transfer-space-time-negative} or
\eqref{eq:transfer-space-time-positive}, integration in time gives
\[
 \langle Y^{m\kappa}\rangle_{P_\rho^\pm}^{1/(m\kappa)}
 \le\left[C(1+m)^2
       \left(\frac{R}{\rho'-\rho}\right)^\sigma\right]^{1/m}
       \langle Y^m\rangle_{P_{\rho'}^\pm}^{1/m}.
\]
This holds for every \(m>0\) on \(P^-\), and for \(0<m\le m_*\)
on \(P^+\).  Take radii \(R_i=R(\theta+(1-\theta)2^{-i})\),
\(1/2\le\theta<1\), and exponents \(m_i=m\kappa^i\).
On \(P^-\) let \(i\to\infty\).  On \(P^+\) stop at the first \(i\)
with \(m_i\ge m_*\), lower the exponent to \(m_*\) by H\"older's
inequality for averages, and apply one last step to reach
\(\kappa m_*=1\).  The logarithm of the product of the factors is
bounded by
\[
 \frac C m\sum_{i=0}^\infty
 \frac{1+i+|\log(1-\theta)|}{\kappa^i}
 \le\frac C m(1+|\log(1-\theta)|)
 \qquad(0<m\le1).
\]
Here \(m_i/m_*<\kappa\) at the stopping index when \(m<m_*\),
and the last cylinder has volume at most \(2^{n+\sigma}\) times
that of \(P_{\theta R}^+\).
Since \(1/m\le(1/m-1)/(1-m_*)\) for \(m\le m_*\), we obtain
\begin{align}
 \operatorname*{ess\,inf}_{P_{\theta R}^-}
 Z_\varepsilon
 &\ge c_{\theta,m}
 \bigl\langle Z_\varepsilon^{-m}
 \bigr\rangle_{P_R^-}^{-1/m},
 &&0<m\le1,
 \label{eq:transfer-moser-negative}\\
 \bigl\langle Z_\varepsilon
 \bigr\rangle_{P_{\theta R}^+}
 &\le C_{\theta,m}
 \bigl\langle Z_\varepsilon^m
 \bigr\rangle_{P_R^+}^{1/m},
 &&0<m<m_*.
 \label{eq:transfer-moser-positive}
\end{align}
Here
\[
 c_{\theta,m}=\bigl[c(1-\theta)^\delta\bigr]^{1/m},
 \qquad
 C_{\theta,m}=\bigl[C(1-\theta)^{-\delta}\bigr]^{1/m-1},
\]
with structural constants $0<c<1$, $C\ge1$ and $\delta>0$.

For the logarithmic estimate, take \(R\le r\), \(h=R/2\) and
\(\eta=\eta_{R,h}\). Set \(v=-\log Z_\varepsilon\), and let \(V(t)\)
and \(a(t)\) be the means of \(v(\cdot,t)\) with weights \(\eta^2\)
and \(\ind_{B_R}\), respectively. For \(R\le\rho\le3R/2\),
Jensen's inequality on \(B_R\) and \eqref{eq:transfer-poincare} give
\[
 \int_{B_\rho}|v-a(t)|^2
 \le C\int_{B_\rho}|v-(v)_{B_\rho}|^2
 \le CR^\sigma\mathcal E_{B_\rho}^{k_s(t)}(v,v).
\]
Integrating against \(\nu\) and using the minimizing property of
\(V(t)\), we obtain
\begin{equation}\label{eq:transfer-weighted-poincare}
 \int_D|v-V(t)|^2\eta^2
 \le\int_D|v-a(t)|^2\eta^2
 \le CR^\sigma\mathcal E_\eta^{k_s(t)}(v).
\end{equation}
Testing with \(-\eta^2Z_\varepsilon^{-1}\) and combining
\eqref{eq:transfer-logarithmic} with \eqref{eq:transfer-weighted-poincare}
yields
\begin{equation}\label{eq:transfer-log-differential}
 V(t_2)-V(t_1)
 +cR^{-n-\sigma}\int_{t_1}^{t_2}\int_{B_R}
       |v(x,t)-V(t)|^2\,dx\,dt
 \le C(t_2-t_1)R^{-\sigma}.
\end{equation}
Here $\int_D\eta^2\asymp R^n$ and $\eta=1$ on $B_R$.
Let $H_r=2^{\sigma-1}r^\sigma$, $t_m=t_-+H_r$, and split the cylinder
into $S^-=B_r\times(t_-,t_m)$ and $S^+=B_r\times(t_m,t_0)$.
With \(R=r\) in \eqref{eq:transfer-log-differential}, put
\(U(t)=V(t)-C(t-t_m)r^{-\sigma}\), \(u_0=v-C(t-t_m)r^{-\sigma}\)
and \(b=U(t_m)\).  The chain rule gives absolute continuity of \(U\).
It is nonincreasing and, for \(t>t_m\) and \(s>0\),
\[
 |\{x\in B_r:u_0(x,t)>b+s\}|
 \le Cr^{n+\sigma}\frac{-U'(t)}{(s+b-U(t))^2}
\]
for almost every \(t\).  For \(t<t_m\) the set
\(\{x\in B_r:u_0(x,t)<b-s\}\) satisfies the same bound with
denominator \((s+U(t)-b)^2\).  Integrating on each half interval
and using \(|u_0-v|\le C2^{\sigma-1}\) gives, as in
\cite[Theorem~4.3]{KassmannWeidner2025},
\begin{align}
 \bigl|\{(x,t)\in S^+:\log Z_\varepsilon<-b-s\}\bigr|
 &\le \frac{C|S^+|}{s},
 \label{eq:transfer-log-lower-level}\\
 \bigl|\{(x,t)\in S^-:\log Z_\varepsilon>-b+s\}\bigr|
 &\le \frac{C|S^-|}{s},
 \qquad s>0.
 \label{eq:transfer-log-upper-level}
\end{align}
For $1/2\le\theta\le1$, set
\begin{align*}
 \mathcal D_r^-(\theta)
   &=B_{\theta r}\times(t_-,t_-+\theta^\sigma H_r),\\
 \mathcal D_r^+(\theta)
   &=B_{\theta r}\times(t_0-\theta^\sigma H_r,t_0).
\end{align*}
Then \(\mathcal D_r^\pm(1)=S^\pm\). For \(1/2\le\theta<\theta'\le1\),
use \(\lambda=2^{\sigma-1}\), \(R=\theta'r\) and ratio \(\theta/\theta'\)
in \eqref{eq:transfer-moser-positive} with \(s=t_-\) and in
\eqref{eq:transfer-moser-negative} with \(s=t_0\). These give the
respective estimates on the early and late families, with
\(1-\theta/\theta'\ge\theta'-\theta\). Together with
\eqref{eq:transfer-log-lower-level}--\eqref{eq:transfer-log-upper-level},
they allow us to apply the Bombieri--Giusti lemma as in
\cite[proof of Theorem~1.1(i)]{KassmannWeidner2025} to
\(e^b Z_\varepsilon\) on the early family and to
\(e^{-b}Z_\varepsilon^{-1}\) on the late family. Thus
\[
 \bigl\langle Z_\varepsilon
 \bigr\rangle_{\mathcal D_r^-(1/2)}\le Ce^{-b},\qquad
 \operatorname*{ess\,inf}_{\mathcal D_r^+(1/2)}
 Z_\varepsilon\ge ce^{-b}.
\]
By \eqref{eq:linear-harnack-cylinders},
$D_r^\pm\subset\mathcal D_r^\pm(1/2)$ with volume ratio $2^{\sigma-1}$.
Positivity and passage to the limit $\varepsilon\downarrow0$ give
\eqref{eq:form-transfer-weak-harnack} for $f=0$.

For general $f$, put $F=\|f_-\|_\infty$. The function
$\widetilde z=z+F(t-t_-)$ is a nonnegative homogeneous supersolution
since its source is $f+F\ge0$. The result follows from the homogeneous
case and $0\le\widetilde z-z\le (2r)^\sigma F$.

To remove the endpoint assumptions, apply the estimate for $r_i\uparrow r$,
$r_i<r$, on intervals of length $(2r_i)^\sigma$ centred at $t_m$.
These cylinders are compactly contained in the original one.
The early indicators converge a.e. to $\ind_{D_r^-}$, so Fatou's
lemma bounds the early average by the limit inferior of the corresponding
averages. Every compact subcylinder of $D_r^+$ eventually lies in
all the late cylinders. Passing to the limit there and exhausting
$D_r^+$ proves \eqref{eq:form-transfer-weak-harnack}.
\end{proof}

\subsection{H\"older regularity}

We apply Lemma~\ref{lem:form-transfer-harnack} to conical kernels,
including the negative exterior part in the source. Write
$Q_r^\sigma=B_r\times(-r^\sigma,0]$.

\begin{proposition}
\label{prop:sector-conical-holder}
Let $n\ge2$, $1<\sigma<2$ and $I_{\rm lin}=(-2^\sigma,0)$. Let $K\ge0$ be
a measurable, possibly time-dependent kernel with symmetric
and antisymmetric parts $K_s,K_a$.
Suppose that for a fixed double cone $\Gamma$ of positive aperture and constants
$0<\lambda_0\le\Lambda_0$, $B_0<\infty$, $d_0\in(0,1)$ we have,
for a.e. $t\in I_{\rm lin}$ and $x,y\in\R^n$,
\begin{align}
 \lambda_0\frac{\ind_\Gamma(y-x)}{|x-y|^{n+\sigma}}
 &\le K_s(x,y,t)
 \le\Lambda_0|x-y|^{-n-\sigma},
 &&0<|x-y|<4,
 \label{eq:sector-cone-ellipticity}\\
 |K_a(x,y,t)|
 &\le B_0\min\{1,|x-y|\}K_s(x,y,t),
 \label{eq:sector-cone-skew}\\
 |K_a(x,y,t)|&\le d_0K_s(x,y,t).
 \label{eq:sector-strict-skew}
\end{align}
Assume $K=0$ for $|x-y|\ge4$. Let $W:\R^n\times I_{\rm lin}\to\R$ be
measurable, with $W\in L^\infty(B_6\times I_{\rm lin})$,
$W\in L^2(I_{\rm lin};H^{\sigma/2}(B_2))$ and finite quadratic interaction
energy between $B_2$ and $B_6$. For $k=K$ in $\mathfrak a_t$,
suppose
\begin{equation}\label{eq:sector-linear-equation}
 -\int_{I_{\rm lin}}\!\int W\partial_t\phi
 +\int_{I_{\rm lin}}\mathfrak a_t(W,\phi)\,dt
 =\int_{I_{\rm lin}}\!\int q\phi
\end{equation}
for compactly supported energy tests in $B_2\times I_{\rm lin}$ smooth
in time, where $q\in L^\infty(Q_2^\sigma)$. If $W$ has a strong
one-sided local $L^2$ trace at $t=0$, it admits a representative
satisfying, for some $\beta\in(0,1)$ and $C>0$,
\begin{align}
 |W(x,t)-W(y,\tau)|
 &\le C\bigl(\|W\|_{L^\infty(B_6\times I_{\rm lin})}
       +\|q\|_{L^\infty(Q_2^\sigma)}\bigr)
 \label{eq:sector-holder-estimate}\\
 &\quad\times
 \bigl(|x-y|+|t-\tau|^{1/\sigma}\bigr)^\beta
 \notag
\end{align}
for $(x,t),(y,\tau)\in Q_{1/2}^\sigma$.  Here $\beta$ and $C$ depend only on
$n,\sigma,\lambda_0,\Lambda_0,B_0,d_0$ and the aperture of $\Gamma$.
\end{proposition}

\begin{proof}
For $\xi\in C_c^\infty(B_2)$, let $\mathcal E_{\rm int}(W;t)$
denote the $K_s$-energy of pairs meeting $\operatorname{supp}\xi$.
By \eqref{eq:sector-cone-ellipticity}--\eqref{eq:sector-cone-skew}
and $\sigma<2$, $\sup_{x,t}\int |K_a|^2/K_s\,dy<\infty$.
Cauchy--Schwarz therefore gives
\[
 |\mathfrak a_t(W,\xi\phi)|
 \le C_\xi\mathcal E_{\rm int}(W;t)^{1/2}
             \|\phi\|_{H^{\sigma/2}(\R^n)} .
\]
Hence $\xi W\in L^2_tH^{\sigma/2}(\R^n)$ and
$\partial_t(\xi W)\in L^2_tH^{-\sigma/2}(\R^n)$ on \(I_{\rm lin}\), by
\eqref{eq:sector-linear-equation} and the bound on $q$.
This gives \eqref{eq:transfer-time-class} and local $L^2$ continuity
up to the prescribed terminal trace.

To apply Lemma~\ref{lem:form-transfer-harnack}, set
\begin{equation*}
 J(x,y)=\ind_{\{|x-y|<4\}}|x-y|^{-n-\sigma},\qquad
 j(x,y)=\lambda_0\ind_\Gamma(y-x)J(x,y).
\end{equation*}
On every $B_{2r}\Subset B_3$ with $r\le1$, the diameter is at most
$4$. Lemma~\ref{lem:cone-coercivity} gives, for a.e. $t$,
\begin{equation*}
 \mathcal E^j_{B_{2r}}(z,z)
 \le \mathcal E^{K_s(t)}_{B_{2r}}(z,z)
 \le \Lambda_0\mathcal E^J_{B_{2r}}(z,z)
 \le C\mathcal E^j_{B_{2r}}(z,z).
\end{equation*}
The fractional Poincar\'e inequality on $B_R$ and the fractional
Sobolev inequality on $B_{R+h}$, with exponent $2n/(n-\sigma)$,
therefore give \eqref{eq:transfer-poincare} and
\eqref{eq:transfer-sobolev}, since $n>\sigma$ and $h\le R$.
Moreover $K\ge(1-d_0)K_s\ge(1-d_0)j$. By polar integration,
\begin{equation*}
 \sup_{x,t}\int\frac{|K_a(x,y,t)|^2}{J(x,y)}\,dy
 \le C B_0^2\Lambda_0^2
 \int_0^4\min\{1,r\}^2r^{-1-\sigma}\,dr<\infty .
\end{equation*}
For the radial cutoffs in \eqref{eq:transfer-cutoff}, use
$|\eta(x)-\eta(y)|\le C\min\{1,|x-y|/h\}$. The upper bound on $K_s$
and $|K_a|\le K_s$ yield
\begin{align*}
 \sup_{x,t}\int|\eta(x)-\eta(y)|^2K_s(x,y,t)\,dy
 &\le Ch^{-\sigma},\\
 \sup_{x,t}\int_{\R^n\setminus B_r(x)}
 (K_s+|K_a|)(x,y,t)\,dy
 &\le Cr^{-\sigma}.
\end{align*}
Thus the weak Harnack inequality \eqref{eq:form-transfer-weak-harnack}
holds with uniform constants.

Set $\theta=1/8$, $r_k=\theta^k$ and
$\widehat Q_r^\sigma=B_{3r}\times(-(2r)^\sigma,0]$. Define
\begin{equation}\label{eq:oscillation-normalization}
 \mathcal N=2\|W\|_{L^\infty(B_6\times I_{\rm lin})}
 +C_H\|q\|_{L^\infty(Q_2^\sigma)},
\end{equation}
with $C_H$ chosen below. Assume $\mathcal N>0$.
Starting from $m_0=-M_0=-\mathcal N/2$, we construct nested
intervals $[m_k,M_k]$ such that
\begin{equation}\label{eq:oscillation-envelopes}
 m_k\le W\le M_k\quad\hbox{in }\widehat Q_{r_k}^\sigma,
 \qquad M_k-m_k=\mathcal N r_k^\beta.
\end{equation}
The initial step follows from \eqref{eq:oscillation-normalization}.
Assuming the bounds through level $k$, put
$Y_k=(W-m_k)/(\mathcal N r_k^\beta)$. Choose $Z_k$ from $Y_k$ and
$1-Y_k$ so that $\{Z_k\ge1/2\}$ occupies at least half of
$D_{r_k}^-$ with $t_0=0$. The previous bounds imply, for $1\le j\le k$,
\begin{equation*}
 Z_k(x,t)\ge1-\theta^{-j\beta}
 \quad\text{when }|x|\le3r_{k-j},
\end{equation*}
throughout the time interval at level $k$. The bound for $j=k$
extends to $B_6$ by \eqref{eq:oscillation-normalization}, since
$0\le m_k-m_0,M_0-M_k\le\mathcal N(1-r_k^\beta)$.
No point outside $B_6$ interacts with $B_{2r_k}$.

Since \(Z_k\ge0\) on \(\widehat Q_{r_k}^\sigma\), passing to its
positive part preserves \eqref{eq:transfer-time-class} on the cylinder
with base \(B_{2r_k}\) and adds only the separated source
\begin{equation*}
 f_k^{\rm ext}(x,t)=
 -\int_{\R^n}(Z_k)_-(y,t)K(x,y,t)\,dy .
\end{equation*}
For \(k=0\) this term vanishes.  For \(k\ge1\), divide
\(B_6\setminus B_{3r_k}\) into the annuli
\(3r_{k-j+1}<|y|\le3r_{k-j}\), \(1\le j<k\), and the remaining
annulus \(3r_1<|y|<6\) indexed by \(j=k\).  On the \(j\)-th annulus
\((Z_k)_-\le\theta^{-j\beta}-1\), and \(|x-y|\ge|y|/3\) for
\(x\in B_{2r_k}\). By polar integration, with the norm taken over
\(B_{2r_k}\times I_{r_k}\) for \(t_0=0\),
\[
 r_k^\sigma\|f_k^{\rm ext}\|_\infty
 \le C\sum_{j=1}^k
 \bigl(\theta^{-j\beta}-1\bigr)\theta^{(j-1)\sigma}
 \le S_\beta,
\]
where \(S_\beta\) denotes the same sum extended to infinity.
It converges for $\beta<\sigma$ and tends to zero as
$\beta\downarrow0$. The original source satisfies
\begin{equation}\label{eq:rescaled-source-small}
 r_k^\sigma
 \left\|\frac{\pm q}{\mathcal N r_k^\beta}\right\|_\infty
 \le\frac{r_k^{\sigma-\beta}}{\mathcal N}\|q\|_{L^\infty(Q_2^\sigma)}
 \le C_H^{-1}.
\end{equation}

The average of $(Z_k)_+$ on $D_{r_k}^-$ is at least $1/4$.
With $c_1,C_1$ from \eqref{eq:form-transfer-weak-harnack}, choose
$\beta\in(0,1)$ small and then $C_H$ large so that
\begin{equation*}
 1-\theta^\beta\le c_1/8,\qquad C_1(S_\beta+C_H^{-1})\le c_1/8 .
\end{equation*}
Apply \eqref{eq:form-transfer-weak-harnack} to $(Z_k)_+$ with source
$\pm q/(\mathcal N r_k^\beta)+f_k^{\rm ext}$. By
\eqref{eq:rescaled-source-small}, $Z_k\ge c_1/8$ a.e. in $D_{r_k}^+$,
which contains $\widehat Q_{r_{k+1}}^\sigma$ up to its top face
since $3\theta,2\theta<1/2$. Move the corresponding endpoint inward by
$(1-\theta^\beta)\mathcal N r_k^\beta$ and keep the other fixed.
This proves \eqref{eq:oscillation-envelopes} at level $k+1$.
Comparison of successive radii gives
\begin{equation}\label{eq:linear-oscillation-decay}
\operatorname*{ess\,osc}_{Q_r^\sigma}W\le C\mathcal N r^\beta,
 \qquad 0<r\le\frac12.
\end{equation}
At each $(x,t)\in Q_{1/2}^\sigma$, repeat the argument with radii
$r_b\theta^k$, $r_b=1/2$. The initial equation cylinder lies in
$Q_2^\sigma$, with all interactions in $B_6$. Starting with width
$\mathcal N$ gives \eqref{eq:linear-oscillation-decay} at $(x,t)$
with the factor $r_b^{-\beta}$ absorbed in $C$.

For two interior parabolic Lebesgue points take
$\rho=2\max\{|x-y|,|t-\tau|^{1/\sigma}\}$. If $0<\rho<r_b$, use
\eqref{eq:linear-oscillation-decay} at the later point with radius
$\rho$. Otherwise use boundedness. This proves
\eqref{eq:sector-holder-estimate} on a set of full measure. The
continuous extension to $t=0$ agrees with the strong local $L^2$ trace.
\end{proof}

\subsection*{Acknowledgments}
This work was supported by the National Natural Science Foundation of China
(No.~12471128).

\subsection*{Conflict of interest}
The authors declare no conflict of interest.

\subsection*{Data availability}
No datasets were generated or analysed in this study.

\subsection*{Use of generative AI}
The authors used ChatGPT (OpenAI) for language editing and assistance
in revising parts of the proofs. The authors take
responsibility for the content of the article.

\raggedbottom

\end{document}